\documentclass[10pt]{article}
\usepackage{graphicx}
\usepackage[english]{babel}
\usepackage{caption}
\usepackage{subcaption}
\usepackage{amsmath, amsfonts, amssymb, amsthm, bm}
\usepackage{mathrsfs}
\usepackage{url}
\usepackage[dvipsnames]{xcolor}
\usepackage[colorlinks=true,linkcolor=blue,citecolor=blue]{hyperref}
\usepackage{lineno}
\newcommand*\patchAmsMathEnvironmentForLineno[1]{%
  \expandafter\let\csname old#1\expandafter\endcsname\csname #1\endcsname
  \expandafter\let\csname oldend#1\expandafter\endcsname\csname end#1\endcsname
  \renewenvironment{#1}{\linenomath\csname old#1\endcsname}{\csname oldend#1\endcsname\endlinenomath}}
\newcommand*\patchBothAmsMathEnvironmentsForLineno[1]{%
  \patchAmsMathEnvironmentForLineno{#1}\patchAmsMathEnvironmentForLineno{#1*}}
\AtBeginDocument{%
  \patchBothAmsMathEnvironmentsForLineno{equation}%
  \patchBothAmsMathEnvironmentsForLineno{align}%
  \patchBothAmsMathEnvironmentsForLineno{flalign}%
  \patchBothAmsMathEnvironmentsForLineno{alignat}%
  \patchBothAmsMathEnvironmentsForLineno{gather}%
  \patchBothAmsMathEnvironmentsForLineno{multline}}

\makeatletter
\g@addto@macro\th@plain{\thm@notefont{\fontseries\bfdefault\upshape}}
\g@addto@macro\th@definition{\thm@notefont{\fontseries\bfdefault\upshape}}
\makeatother
\theoremstyle{plain}
\newtheorem{theorem}{Theorem}[section]
\newtheorem{proposition}[theorem]{Proposition}
\newtheorem{lemma}[theorem]{Lemma}
\newtheorem{corollary}[theorem]{Corollary}
\theoremstyle{definition}

\newtheorem{remark}[theorem]{Remark}

\newtheorem*{notabene}{Nota Bene}

\allowdisplaybreaks
\numberwithin{equation}{section}

\newcommand{\bydef}{\stackrel{\textnormal{\tiny def}}{=}}
\newcommand{\N}{\mathbb{N}}
\newcommand{\Z}{\mathbb{Z}}
\newcommand{\R}{\mathbb{R}}
\newcommand{\C}{\mathbb{C}}
\newcommand{\cK}{\mathcal{K}}
\newcommand{\cE}{\mathcal{E}}
\newcommand{\cL}{\mathcal{L}}
\newcommand{\cM}{\mathcal{M}}

\newcommand{\cF}{\mathcal{F}}

\newcommand{\cW}{\mathcal{W}}
\newcommand{\cA}{\mathcal{A}}
\newcommand{\bphi}{\bar{\phi}}
\newcommand{\tphi}{\tilde{\phi}}
\newcommand{\bb}{\bar{b}}
\newcommand{\tb}{\tilde{b}}
\newcommand{\Lip}{\operatorname{Lip}}
\newcommand{\Pile}[1]{\Pi_{\le #1}}
\newcommand{\Pigt}[1]{\Pi_{> #1}}

\begin{document}
\title{The Mackey--Glass equation is chaotic}
\author{
Olivier H\'{e}not
\thanks{National Taiwan University, Department of Mathematics, No.~1, Sec.~4, Roosevelt Road, Taipei 10617, Taiwan. {\tt olivierhenot@ntu.edu.tw}.
Supported by the National Science and Technology Council (NSTC), Taiwan, under grant No.~115-2115-M-002-001-MY2.}
\and Jean-Philippe Lessard
\thanks{McGill University, Department of Mathematics and Statistics, 805 Sherbrooke Street West, Montreal, QC, H3A 0B9, Canada. {\tt jp.lessard@mcgill.ca}.}
\and Jason D. Mireles James
\thanks{Florida Atlantic University, Department of Mathematical Sciences, Science Building, Room 234, 777
Glades Road, Boca Raton, Florida, 33431, USA. {\tt jmirelesjames@fau.edu}.
Partially supported by NSF grant DMS-2307987.}
}
\date{December 18, 2026}
\maketitle

\begin{abstract}
We prove that the Mackey--Glass equation, the scalar delay differential equation introduced by Mackey and Glass in 1977 as a model of blood cell production, is chaotic for specific parameter values.
For half a century, chaos in this equation has been supported only by numerical simulations.
We show that it has a hyperbolic periodic solution together with a transverse homoclinic orbit, which realizes the homoclinic scenario of Poincar\'e and, by the results of Hale--Lin and Steinlein--Walther, yields symbolic dynamics on two symbols.
The homoclinic orbit is obtained as a non-degenerate fixed point of a contraction mapping, whose hypotheses are verified with interval arithmetic, while the non-degeneracy yields transversality.
\end{abstract}

\begin{center}
\end{center}

\begin{center}
\end{center}

\section{Introduction}\label{sec:introduction}

\begin{figure}[htbp]
    \centering
    \includegraphics[width=0.45\textwidth]
        {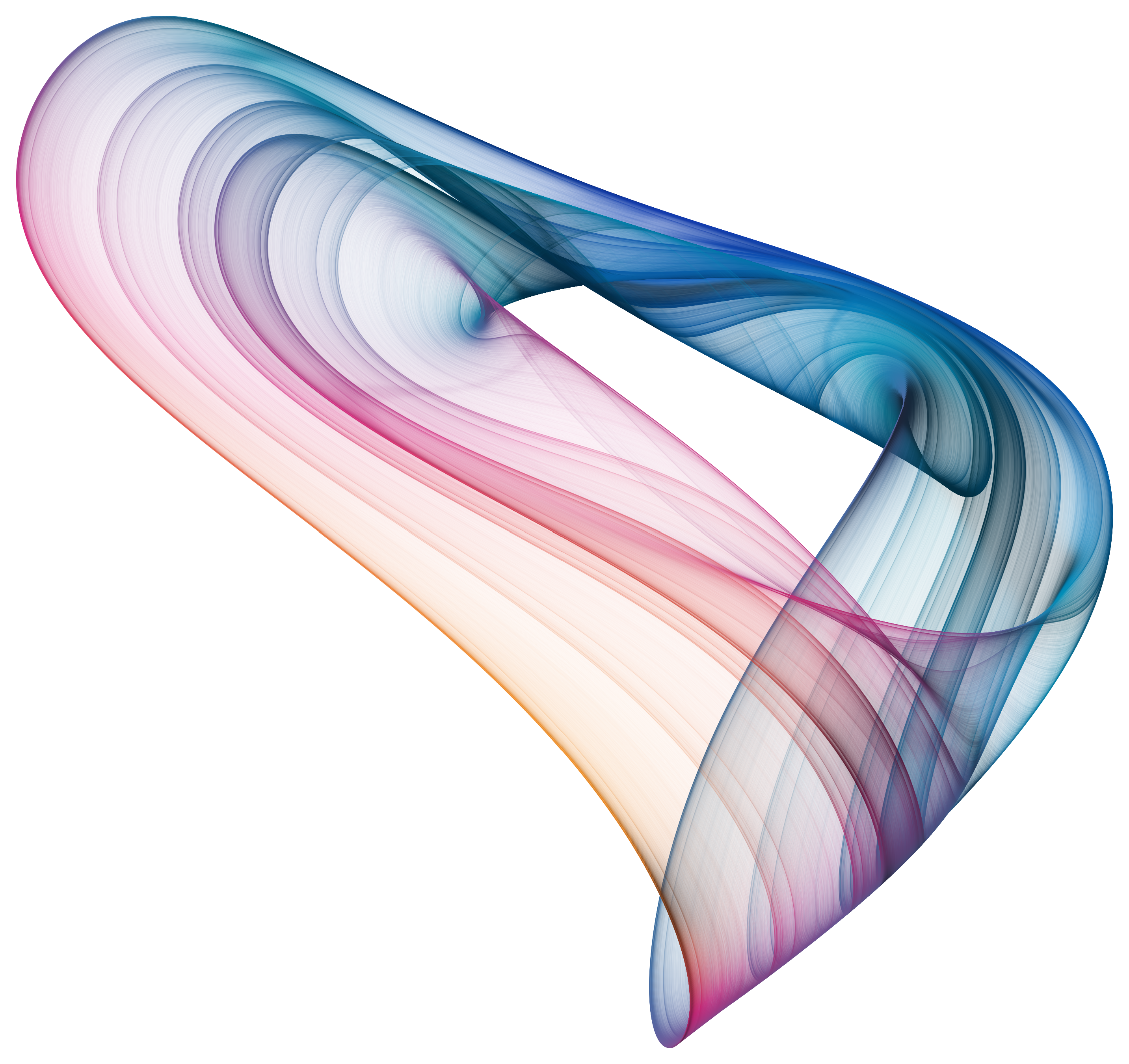}
    \caption{Numerical attractor, in the coordinates $(x(t),x(t-\tau/2),x(t-\tau))$, of Equation~\eqref{eq:mg}  with $a=1$, $b=2$, $\rho = 9.65$, and $\tau=1.827334865141$.}
    \label{fig:MG_attractor}
\end{figure}

In 1977, Mackey and Glass introduced the delay differential equation (DDE)
\begin{equation}\label{eq:mg}
x'(t) = -a\, x(t) + b\, \frac{x(t-\tau)}{1 + x(t-\tau)^\rho}, \qquad \tau, a, b, \rho > 0,
\end{equation}
as a model of delayed feedback in blood cell production (hematopoiesis)~\cite{MackeyGlass}.
Since then, the \emph{Mackey--Glass equation} has become the paragon of complex dynamics in scalar DDEs.
Indeed, numerical simulations of Equation~\eqref{eq:mg} strongly suggest the existence of chaotic motions (see, for example, Figure~\ref{fig:MG_attractor}).
Half a century later, the present work settles this question by proving the following.

\begin{theorem}[Chaos in Mackey--Glass] \label{thm:chaos}
Fix $a=1$, $\rho=9.65$ and $\tau=1.827334865141$.
There exists $b$ near $2$ such that Equation~\eqref{eq:mg} admits chaotic motions, in the sense that an iterate of a modified Poincar\'e map, restricted to a compact invariant set, is semiconjugate to the one-sided shift on two symbols.
By robustness of the transversality the chaotic dynamics hold for an open set of the parameters $(a, b, \rho, \tau)$.
\end{theorem}

Theorem~\ref{thm:chaos} is a consequence of the following result, through the homoclinic tangle theorem of Hale--Lin and Steinlein--Walther.

\begin{theorem}[Transverse homoclinic orbit]\label{thm:homoclinic}
Fix $a=1$, $\rho=9.65$ and $\tau=1.827334865141$.
There exists $b$ with $|b-2|\le2.27\times10^{-12}$ such that Equation~\eqref{eq:mg} has a periodic solution of period $6\tau$, which is hyperbolic with a single unstable Floquet multiplier $\mu<-1$, and a solution homoclinic to it, along which its stable and unstable manifolds intersect transversally.
\end{theorem}

\begin{figure}[htbp]
    \centering
    \includegraphics[width=0.45\textwidth]
        {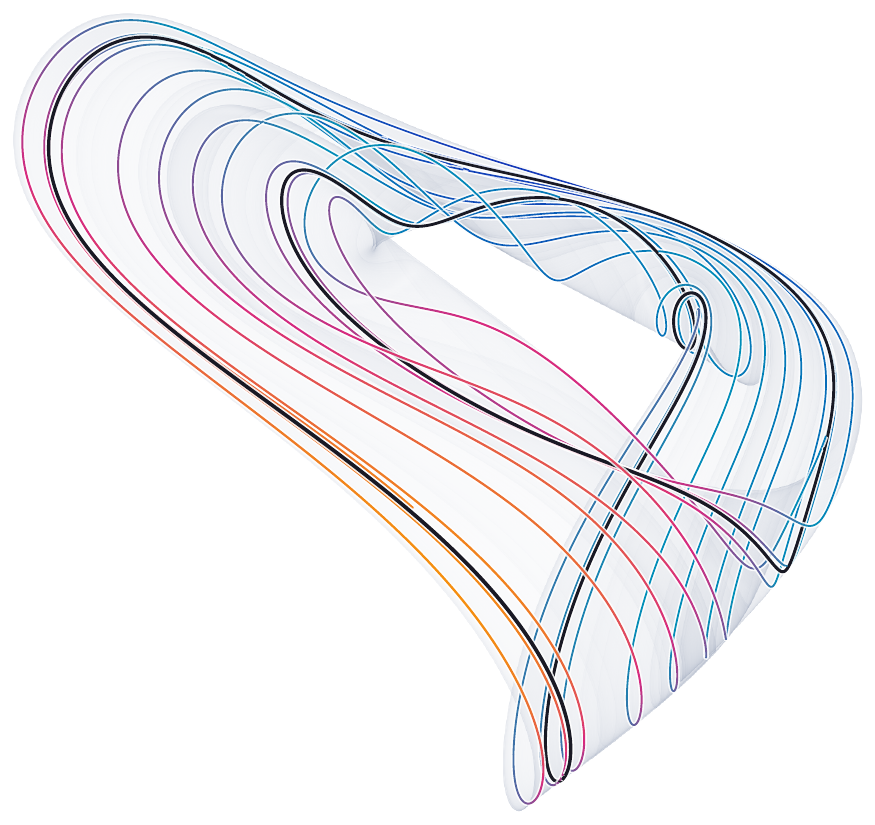}
    \caption{The periodic solution (black) and the homoclinic solution (colored by depth) of Theorem~\ref{thm:homoclinic}, in the coordinates $(x(t),x(t-\tau/2),x(t-\tau))$. The numerical attractor is in the background.}
    \label{fig:connection_3d}
\end{figure}

The periodic solution and the homoclinic solution of Theorem~\ref{thm:homoclinic} are shown in Figure~\ref{fig:connection_3d}.
The argument of the proof exploits the geometric mechanism of Poincar\'e~\cite{Poincare1890,Poincare1899,Poincare1993} (see also Smale~\cite{Smale1965}).
More precisely, we use validated numerical computations to show that the Mackey--Glass equation satisfies the hypotheses of the theorems of Hale and Lin~\cite{HaleLin1986} for semiflows, and of Steinlein and Walther~\cite{SteinleinWalther} for (not necessarily invertible) $C^1$ maps in Banach spaces.
These results then imply the existence of chaos.
We also note that this work follows the blueprint of our earlier work~\cite{HenotLessardMirelesJames2023}, where the possibility of such a proof was first explored with non-rigorous numerics.

\begin{notabene}
Our strategy requires one free parameter to make the period an integer multiple of the delay.
We chose $b$ because it enters the equation linearly, which simplifies the analysis and lightens the exposition, at the cost of being slightly off the value $b=2$.
But, for instance, the same strategy would apply with the parameters $a=1$, $b=2$ and $\rho=9.65$ fixed and $\tau$ free.
\end{notabene}

\subsection{Chaos in delay differential equations}\label{sec:intro_chaos}

The pioneering numerical work of Mackey and Glass~\cite{MackeyGlass} illustrates a striking difference between scalar DDEs and scalar ODEs.
Already in~\cite{MackeyGlass} the authors observe that increasing the delay produces a period-doubling cascade leading to aperiodic behavior.
This is in stark contrast to scalar ODEs, whose solutions are monotone, and even to planar ODEs, where the Poincar\'e--Bendixson theorem excludes chaotic motions.
Farmer~\cite{Farmer1982} studied the dimension and Lyapunov spectra of numerically observed Mackey--Glass attractors, while Ikeda and coauthors~\cite{Ikeda1979,IkedaDaidoAkimoto1980,IkedaMatsumoto1987} investigated chaotic dynamics in delayed optical systems.
Further numerical studies of the Mackey--Glass equation reveal peak-adding bifurcations and coexistence of attractors~\cite{HaleSternberg1988,JungesGallas2012,DuruisseauxHumphries2022}.
Non-rigorous computation of unstable manifolds of periodic orbits of DDEs via infinite-dimensional Poincar\'e maps was developed in~\cite{KrauskopfGreen2003}.
We refer to the survey of Walther~\cite{Walther2020}.

The initial condition for a DDE is a history function, and the solution operator generates only a semiflow on an infinite-dimensional phase space.
The functional analytic and geometric theory developed in~\cite{Hale1971,Hale1977,HaleVerduynLunel1993,DiekmannEtAl1995} provides spectral decompositions and invariant manifolds for these semiflows.
Compactness of the linearized solution operators after a delay interval implies finite dimensionality of the unstable and center spectral subspaces.
Of particular importance to the present work are the results of Hale and Lin~\cite{HaleLin1986} on symbolic dynamics near transverse homoclinic trajectories of semiflows, and of Steinlein and Walther~\cite{SteinleinWalther} on hyperbolic structures, shadowing and symbolic dynamics for $C^1$ maps in Banach spaces that need not be invertible.
See also~\cite{LaniWayda}.
For monotone feedback, a Poincar\'e--Bendixson theorem holds~\cite{MalletParetSell1996}, so that chaotic dynamics in scalar DDEs with a single delay requires non-monotone feedback, such as the unimodal nonlinearity of~\eqref{eq:mg}.
The global structure of slowly oscillating periodic solutions is studied in~\cite{MalletParetNussbaum1986}.

Analytic constructions of chaotic DDEs include early work on piecewise constant feedback functions and their smooth approximations~\cite{Walther1981,HeidenMackey1982,HeidenWalther1983,Peters1983,Siegberg1984}, the relation between hyperbolic periodic solutions and transverse homoclinic points developed by Walther~\cite{Walther1989}, and constructions of transverse homoclinic orbits, together with criteria for their transversality, for smooth feedback functions~\cite{LaniWaydaWalther1995,LaniWaydaWalther1996,LaniWayda1999,LaniWayda2001}.
Other approaches use generalized Lefschetz fixed point theory~\cite{LaniWaydaSrzednicki2002} or persistence of topological horseshoes under delayed perturbations of ODEs~\cite{WojcikZgliczynski2005}.

\subsection{A brief history of computer-assisted proofs in nonlinear dynamics}
\label{sec:CAPS}

The emergence of computer-assisted proofs as a powerful tool in nonlinear analysis can be traced back to Lanford's existence proof of a renormalization fixed point for the Feigenbaum--Cvitanovi\'c equation~\cite{Lanford1982}.
See~\cite{BabenkoPetrovich1984,EckmannKochWittwer1984,EckmannWittwer1985,EckmannWittwer1987} for further universality results.
The idea of combining finite-dimensional approximations with analytic tail estimates and a contraction mapping theorem underlies much subsequent work.
For surveys, we refer to~\cite{Tucker2011,vandenBergLessard2015,GomezSerrano2019,NakaoPlumWatanabe2019}.
An early effort toward a systematic classification of the phase portraits of nonlinear vector fields was undertaken by Guckenheimer and Malo using topological degree~\cite{Malo1993,Guckenheimer1995,GuckenheimerMalo1996}.
A higher-dimensional approach to this problem, based on polygonal approximations of flows and the Conley index, was developed by Boczko, Kalies, and Mischaikow~\cite{BoczkoKaliesMischaikow2007}.

In the 1990s the community began to develop computer-assisted arguments for establishing chaotic dynamics in explicit examples.
Many of these proofs exploit either topological methods or invariant manifold theory.
For example, proofs of chaos in the Lorenz, R\"ossler and H\'enon systems are based on either Conley index computations~\cite{MischaikowMrozek1995,MischaikowMrozek1998, MischaikowMrozekSzymczak2001,MrozekSrzednickiWanner2026}, or Brouwer degree and topological covering relations~\cite{GaliasZgliczynski1998,Zgliczynski1997,Wilczak2001, ArioliZgliczynski2001,Arioli2002,WilczakZgliczynski2003,Wilczak2003KS, ArioliZgliczynski2003,WilczakZgliczynski2005,GideaZgliczynski2004}.
Covering relations, when supplemented by cone conditions, yield hyperbolicity and the existence of (transverse) connecting orbits~\cite{Zgliczynski2009,Capinski2012}.
The Conley index, on the other hand, provides first-order information by passing to the tangent functor~\cite{AraiMischaikow2006}.

A different approach exploits rigorous approximation of smooth stable and unstable manifolds attached to a hyperbolic invariant set (equilibrium or periodic orbit).
For example, Neumaier and Rage combined validated bounds on invariant manifolds with a posteriori analysis of shooting problems to prove that the standard map satisfies the hypotheses of the homoclinic tangle theorem~\cite{NeumaierRage1993}.
A higher-order approach to the (un)stable manifolds was developed in~\cite{MirelesJamesMischaikow2013}.
Transversality can be obtained from shadowing~\cite{CoomesKocakPalmer2007}, or from non-degenerate solutions of projected boundary value problems~\cite{vandenBergMirelesJamesLessardMischaikow2011,LessardMirelesJamesReinhardt2014}.

For maps defined implicitly by differential equations, rigorous integration and its extensions to variational equations are essential~\cite{Lohner1987,Zgliczynski2002C1,WilczakZgliczynski2011Cn}.
See~\cite{KapelaMrozekWilczakZgliczynski2021} for the CAPD library.
Tucker's proof of the existence of the Lorenz attractor~\cite{Tucker1999,Tucker2002}, resolving Smale's fourteenth problem~\cite{Smale1998}, combines a rigorous normal form near the equilibrium with integration, box propagation and cone estimates away from it.
This establishes considerably more than the existence of a chaotic invariant subset.

Both the topological and invariant manifold approaches extend to infinite dimensions.
Computational Conley index and Krawczyk methods have been developed for integrodifference equations~\cite{Day2003Thesis,Day2003,DayJungeMischaikow2004, DayKalies2013,DayFrongillo2019,GaliasZgliczynski2007}.
For compact maps on Banach spaces, high-order unstable parameterizations and quantitative stable manifold and connecting orbit theorems are studied in~\cite{MirelesJames2017CompactMaps,delaLlaveMirelesJames2016}.

For dissipative PDEs, rigorous methods for equilibria, bifurcations, periodic solutions and invariant manifolds are developed in~\cite{ZgliczynskiMischaikow2001,Zgliczynski2002KS, DayLessardMischaikow2007,GameiroLessardMischaikow2008,Zgliczynski2015KS, Zgliczynski2004KS,FiguerasGameiroLessarddelaLlave2017, FiguerasdelaLlave2017,GameiroLessard2017,ReinhardtMirelesJames2019}.
Of particular relevance are the proofs of chaos and of connecting orbits for the Kuramoto--Sivashinsky equation~\cite{WilczakZgliczynski2020,WilczakZgliczynski2024}, as well as for the two-dimensional Navier--Stokes equations~\cite{Cadiot2026}.

\subsection{Computer-assisted proofs for delay differential equations}
\label{sec:CAPS_DDE}

Early computer-assisted proofs for periodic solutions of scalar DDEs use Fourier series and a posteriori estimates on the infinite-dimensional remainder in the tradition of Lanford~\cite{Lessard2007Thesis,Zalewski2009,Lessard2010Wright}.
Extensions to multiple delays and nonpolynomial nonlinearities are found in~\cite{KissLessard2012,vandenBergGrootheddeLessard2022}, the latter with applications to Mackey--Glass.
The program of validated continuation and exclusion of periodic solutions for Wright's equation $x'(t)=-\alpha x(t-1)(1+x(t))$ culminated in the resolution of Wright's and Jones' conjectures by computer-assisted methods~\cite{BanhelyiEtAl2014, JaquetteLessardMischaikow2017,vandenBergJaquette2018,Jaquette2019}.

The rigorous integrators \cite{Szczelina2015Thesis,SzczelinaZgliczynski2018,SzczelinaZgliczynski2024} generalize the Lohner algorithm to DDEs, with applications to periodic solutions of Mackey--Glass~\cite{SzczelinaZgliczynski2018,Szczelina2016}, symbolic dynamics in delayed perturbations of the R\"ossler equations~\cite{SzczelinaZgliczynski2024}, and a Sharkovskii-type theorem for infinite-dimensional systems~\cite{GierzkiewiczSzczelina2025}.
Other validated integrators for DDEs are developed in~\cite{RauhAuer2022,Church2022}.
Stable periodic orbits of the Mackey--Glass equation and of DDEs with unimodal feedback were obtained with computer assistance in~\cite{BarthaKrisztinVigh2021,BenedekKrisztinSzczelina2024}.
A complementary approach using Chebyshev series representations to enclose iterates of the step map and validate periodic solutions and spectral data was developed in~\cite{LessardMirelesJames2020,LessardMirelesJames2021}.

The parameterization method for unstable manifolds of DDEs was developed in~\cite{GrootheddeMirelesJames2017}, with rigorous a posteriori estimates given in~\cite{HenotLessardMirelesJames2022} and polynomial reformulations of nonpolynomial nonlinearities in~\cite{Henot2021}.
The present work builds on the numerical approach to transverse homoclinic orbits of periodic solutions developed in~\cite{HenotLessardMirelesJames2023}.

\subsection{Organization of the paper}\label{sec:roadmap}

The paper is organized in three parts.
Sections~\ref{sec:delay_map} to~\ref{sec:connection} detail how the transverse homoclinic solution of Theorem~\ref{thm:homoclinic} is constructed, in particular each step is reduced to checking finitely many inequalities; the remaining formulas and the numerical verification of these inequalities are postponed to Section~\ref{sec:proof}.
Section~\ref{sec:chaos} deduces Theorem~\ref{thm:chaos} from Theorem~\ref{thm:homoclinic}.

In more detail, Section~\ref{sec:delay_map} introduces the step map $\cK_b$, defined on functions represented by Chebyshev series whose coefficients lie in a weighted sequence space $\ell^1_\nu$.
It also provides two general tools, namely a Newton--Kantorovich theorem and the enclosure of compositions of the step map.

Section~\ref{sec:periodic_orbit} formulates the periodic orbit problem as a fixed-point problem for $\cK_b^m$ with a fixed integer $m$.
The two unknowns are the parameter $b$ and the history $\phi$; the time-translation invariance of the periodic orbit is removed by imposing a phase condition $\ell_{\rm po}(\phi)=\delta$, where $\delta$ is called the \emph{anchor value}.
Since the connecting orbit of Section~\ref{sec:connection} departs from a time shift of the periodic solution, we validate a family of periodic orbits parameterized by $\delta$.
By Lemma~\ref{lem:b_constant}, the family consists of time shifts of the same periodic orbit at the same value of $b$.

Section~\ref{sec:morse} shows, by a Gershgorin-type argument, that this periodic solution is hyperbolic with Morse index one, and encloses its unstable eigenvector.

Section~\ref{sec:stable_manifold} proves a quantitative strong stable manifold theorem by a graph transform, using coordinates built from the enclosed unstable eigenvector and the tangent vector to the periodic orbit.

Section~\ref{sec:connection} formulates the connecting orbit problem as a zero-finding problem.
The orbit leaves the periodic solution along its local unstable manifold, at an anchor value that is itself an unknown, and arrives on the strong stable graph of Section~\ref{sec:stable_manifold}.
Non-degeneracy of its zero implies transversality (modulo the flow direction).

Section~\ref{sec:chaos} extends transversality to the continuous-history space and applies the homoclinic tangle theorem.

Finally, Section~\ref{sec:proof} details further the formulas for the bounds of Sections~\ref{sec:periodic_orbit} to~\ref{sec:connection}, and reports the interval arithmetic computations performed to construct the objects in Sections~\ref{sec:periodic_orbit} to~\ref{sec:connection}.

\paragraph{Software resources.}
The computer-assisted part of the proof is implemented in Julia~\cite{Julia}.
Interval arithmetic is provided by the library IntervalArithmetic.jl~\cite{IntervalArithmetic.jl}, and the sequence spaces, operators and bounds entering the contraction arguments are handled with RadiiPolynomial.jl~\cite{RadiiPolynomial.jl}.
The code which carries out all the verifications is available at~\cite{MackeyGlassChaos.jl}.

\section{The step map and functional analytic setting}\label{sec:delay_map}

In this section, we introduce the discrete-time dynamical system on which the whole proof is based.
A solution of~\eqref{eq:mg} known on one delay interval is obtained on the next by variation of constants; this is the method of steps.
A change of variables allows us to obtain an explicit step map, whose iterates segment the dynamics of~\eqref{eq:mg} at integer multiples of the delay.
The map is smoothing, with compact derivative, and acts on sequences of Chebyshev coefficients.

Section~\ref{sec:Steps} derives the step map and its derivative, and establishes its analyticity on the weighted space $\ell^1_\nu$ of Chebyshev coefficients.
Section~\ref{sec:NK} states the Newton--Kantorovich theorem used for all the existence proofs, and Section~\ref{sec:enclosure} describes how compositions of the step map and their derivatives are enclosed on a ball.

\subsection{The step map and the sequence space}\label{sec:Steps}

We begin by deriving an explicit formula for the time-$\tau$ map of Equation~\eqref{eq:mg}.
Let $g(z)\bydef z/(1+z^\rho)$, so that~\eqref{eq:mg} reads $x'(t)=-a\,x(t)+b\,g(x(t-\tau))$.
Multiplying by the integrating factor $e^{at}$ gives
\begin{equation*}
\frac{\mathrm{d}}{\mathrm{d}t}\big(e^{at}x(t)\big)=b\,e^{at}g(x(t-\tau)).
\end{equation*}
Integrating from $0$ to $t$ yields the variation of constants formula
\begin{equation*}
x(t)=e^{-at}\,x(0)+b\int_{0}^{t}e^{-a(t-s)}\,g\big(x(s-\tau)\big)\,\mathrm{d}s,
\qquad t\in[0,\tau],
\end{equation*}
which gives $x$ on $[0,\tau]$ from $x$ on $[-\tau,0]$.
To remove the exponential term, and to work on the interval $[-1,1]$ of Chebyshev series, we represent $x$ on $[-\tau,0]$ by
\begin{equation}
\phi(t)\bydef\varsigma(t)^{-1}\,x\Big(\frac{\tau}{2}(t-1)\Big),
\qquad
\varsigma(t)\bydef e^{-a\tau(t+1)/2},
\qquad t\in[-1,1].
\end{equation}
Then $x$ on $[0,\tau]$ is represented, in the same way, by $\cK_b(\phi)$, where the \emph{step map} $\cK_b$ is defined by
\begin{equation}\label{eq:K}
\cK_b(\phi)\bydef e^{-a\tau}\cE\phi+\frac{b\tau}{2}\,\cL\big[g(\varsigma\phi)\,\varsigma^{-1}\big],
\qquad
\cE\phi\bydef\phi(1),\qquad (\cL h)(t)\bydef\int_{-1}^t h(s)\,\mathrm{d}s.
\end{equation}
Since Equation~\eqref{eq:mg} is autonomous, $\cK_b^j(\phi)$ represents $x$ on $[(j-1)\tau,j\tau]$.

The derivative of the step map with respect to $\phi$ reads
\begin{equation}\label{eq:DK}
D\cK_b(\phi)=e^{-a\tau}\cE+\frac{b\tau}{2}\,\cL\cM_{g'(\varsigma\phi)},\qquad
g'(z)=\frac{1-(\rho-1)z^\rho}{(1+z^\rho)^2},
\end{equation}
where $\cM_\psi$ denotes the multiplication by a function $\psi$, that is, $\cM_\psi h\bydef\psi h$.

The step map $\cK_b$ acts on continuous functions on $[-1,1]$, but the functions of interest are much more regular.
Chebyshev series
\begin{equation*}
\phi(t) = \phi_0+2\sum_{n\ge1}\phi_nT_n(t),
\end{equation*}
where $T_n$ denotes the $n$-th Chebyshev polynomial of the first kind,
are a natural choice to expand such functions~\cite{Trefethen2019}.
We consider the sequence of Chebyshev coefficients in the weighted-$\ell^1$ space, for $\nu \ge 1$,
\begin{equation*}
\ell^1_\nu\bydef\Big\{\phi=(\phi_n)_{n\ge0}:\ \|\phi\|_\nu\bydef|\phi_0|+2\sum_{n\ge1}|\phi_n|\nu^n<\infty\Big\}.
\end{equation*}
We denote by $e_n$ the canonical coefficient vector, corresponding to the function $2T_n$ for $n\ge1$ and to $1$ for $n=0$, so that $\|e_0\|_\nu=1$ and $\|e_n\|_\nu=2\nu^n$ for $n\ge1$.

\begin{notabene}
Throughout this paper, we identify a sequence $\phi \in \ell^1_\nu$ with the series $\phi(t)\bydef\phi_0+2\sum_{n\ge1}\phi_nT_n(t)$.
\end{notabene}

The space $\ell^1_\nu$ is closed under the product of Chebyshev series, which amounts to a discrete convolution of the coefficients, and forms a Banach algebra, that is,
\begin{equation}
(\phi\psi)_n=\sum_{k\in\Z}\phi_{|k|}\psi_{|n-k|},\qquad
\|\phi\psi\|_\nu\le\|\phi\|_\nu\|\psi\|_\nu.
\end{equation}

For Banach spaces $X_1$ and $X_2$, we denote by $\mathscr B(X_1,X_2)$ the space of bounded linear operators from $X_1$ to $X_2$, with the induced norm $\|\cdot\|_{\mathscr B(X_1,X_2)}$, and we write $\mathscr B(X_1)\bydef \mathscr B(X_1,X_1)$.
In particular, the multiplication operator satisfies $\|\cM_\psi\|_{\mathscr B(\ell^1_\nu)}=\|\psi\|_\nu$.
The other important operator involved in the step map is the integration operator $\cL$ which acts on $\ell^1_\nu$ as
\begin{equation}
(\cL\psi)_n=
\begin{cases}
\displaystyle\psi_0-\frac{\psi_1}{2}-2\sum_{k\ge2}\frac{(-1)^k}{k^2-1}\,\psi_k,&n=0,\\[2ex]
\displaystyle\frac{\psi_{n-1}-\psi_{n+1}}{2n},&n\ge1,
\end{cases}
\end{equation}
and is therefore bounded.

The forthcoming analysis decomposes $\ell^1_\nu$ into a finite-dimensional truncated space and an infinite-dimensional tail space.
To this end, we introduce the \emph{truncation operator} $\Pile{N}$ and its complement, the \emph{tail operator} $\Pigt{N}$, given by
\begin{equation}
(\Pile{N}\psi)_n\bydef
\begin{cases}
\psi_n,&n\le N,\\
0,&n>N,
\end{cases}
\qquad
\Pigt{N}\bydef I-\Pile{N}.
\end{equation}
Note that since $\cL$ divides the $n$-th coefficient by $n$, we have $\|\Pigt{N}\cL\|_{\mathscr B(\ell^1_\nu)}\to0$ as $N\to\infty$; the explicit norms are given in Section~\ref{sec:proof}.

It remains to specify the domain of the step map in $\ell^1_\nu$ which is constrained by the singularities of $g$.
Elements of $\ell^1_\nu$ are functions that are continuous on the Bernstein ellipse $\mathbb E_\nu\bydef\{\frac12(z+z^{-1}):1\le|z|\le\nu\}$ and analytic in its interior, with $\sup_{\mathbb E_\nu}|\phi|\le\|\phi\|_\nu$.
The nonlinearity $g$ is analytic on the open set $\Omega\bydef\{z\in\mathbb C\setminus(-\infty,0]:1+z^\rho\ne0\}$, where $z^\rho$ is the principal branch of the power.
The step map is therefore defined for the functions $\phi$ such that $\varsigma\phi$ maps $\mathbb E_\nu$ into $\Omega$.

\begin{lemma}[Analyticity of the step map]\label{lem:analyticity}
The set
\begin{equation}\label{eq:U_nu}
\mathcal U_\nu\bydef\{\phi\in\ell^1_\nu:(\varsigma\phi)(\mathbb E_\nu)\subset\Omega\}
\end{equation}
is open in $\ell^1_\nu$, the map $(b,\phi)\mapsto\cK_b(\phi)$ is analytic from $\R\times \mathcal U_\nu$ to $\ell^1_\nu$, and its derivative $D\cK_b(\phi)$, given by~\eqref{eq:DK}, is compact.
\end{lemma}

\begin{proof}
Since $\varsigma$ and $\varsigma^{-1}$ are entire, they belong to $\ell^1_\nu$.
Let $\phi\in \mathcal U_\nu$.
Since $(\varsigma\phi)(\mathbb E_\nu)$ is a compact subset of the open set $\Omega$, there exists $\delta>0$ such that the set $\Omega_{3\delta}$ of points at distance at most $3\delta$ from $(\varsigma\phi)(\mathbb E_\nu)$ is contained in $\Omega$.
For $\psi\in\ell^1_\nu$ such that $\|\psi-\phi\|_\nu<3\delta/\|\varsigma\|_\nu$, we have
\begin{equation*}
\sup_{\mathbb E_\nu}|\varsigma\psi-\varsigma\phi|
\le\|\varsigma\psi-\varsigma\phi\|_\nu
\le\|\varsigma\|_\nu\|\psi-\phi\|_\nu
<3\delta,
\end{equation*}
so that $(\varsigma\psi)(\mathbb E_\nu)\subset\Omega_{3\delta}\subset\Omega$, that is, $\psi\in \mathcal U_\nu$.
Hence $\mathcal U_\nu$ is open.

Let $p\bydef\Pile{N}(\varsigma\phi)$, with $N$ such that $\|\varsigma\phi-p\|_\nu<\delta$.
Then $p(\mathbb E_\nu)\subset\Omega_\delta$, and since $p$ is a polynomial, there exists $\nu'>\nu$ such that $p(\mathbb E_{\nu'})\subset\Omega_{2\delta}$.
By the Cauchy estimates, $|g^{(k)}|\le M\,k!\,\delta^{-k}$ on $\Omega_{2\delta}$, where $M\bydef\sup_{\Omega_{3\delta}}|g|$.
Thus $g^{(k)}\circ p$ is analytic and bounded by $M\,k!\,\delta^{-k}$ on $\mathbb E_{\nu'}$, so that its $n$-th Chebyshev coefficient is bounded by $M\,k!\,\delta^{-k}(\nu')^{-n}$, and
\begin{equation*}
\|g^{(k)}(p)\|_\nu\le\frac{\nu'+\nu}{\nu'-\nu}\,M\,k!\,\delta^{-k}.
\end{equation*}
Since $\ell^1_\nu$ is a Banach algebra, the series
\begin{equation*}
g(\varsigma\psi)=\sum_{k\ge0}\frac{1}{k!}\,g^{(k)}(p)\,(\varsigma\psi-p)^k
\end{equation*}
converges in $\ell^1_\nu$ for $\|\varsigma\psi-p\|_\nu<\delta$, and its sum is indeed $t \mapsto g(\varsigma(t)\psi(t))$.
This condition holds for all $\psi$ near $\phi$, since $\|\varsigma\psi-p\|_\nu\le\|\varsigma\|_\nu\|\psi-\phi\|_\nu+\|\varsigma\phi-p\|_\nu$ and $\|\varsigma\phi-p\|_\nu<\delta$.
Hence $\psi\mapsto g(\varsigma\psi)$ is analytic near $\phi$, with derivative $\cM_{g'(\varsigma\phi) \varsigma}$ at $\phi$, and therefore $(b,\phi)\mapsto\cK_b(\phi)$ is analytic on $\R\times \mathcal U_\nu$, with derivative~\eqref{eq:DK}.

Finally, $\cE$ has rank one, and $\cL$ is compact as the norm limit of the finite-rank operators $\Pile{N}\cL$.
Hence $D\cK_b(\phi)$ is compact.
\end{proof}

\subsection{Newton--Kantorovich theorem}\label{sec:NK}

The existence proofs in the sequel rely on the following local contraction argument.
Given a numerical approximation of a zero of a nonlinear mapping on a Banach space, we establish the existence of a nearby exact zero by proving that a quasi-Newton operator is a contraction on an explicit closed ball.
In addition to existence and local uniqueness, the theorem establishes the non-degeneracy of the zero.

\begin{theorem}[Newton--Kantorovich theorem]\label{thm:NK}
Let $X$ be a Banach space, $\bar x\in X$ and $r^\star\in[0,\infty]$, and denote
\begin{equation*}
B(\bar x,r)\bydef\{x\in X:\|x-\bar x\|_X\le r\}.
\end{equation*}
Let $\mathbf F$ be a $C^1$ map from an open neighborhood of $B(\bar x,r^\star)$ to $X$, and $\cA:X\to X$ a bounded injective linear operator.
Suppose there are nonnegative constants $Y$ and $Z=Z(r^\star)$ satisfying
\begin{align}
\|\cA\mathbf F(\bar x)\|_X&\le Y,
\label{eq:NK_Y}\\
\sup_{x\in B(\bar x,r^\star)}
\|I-\cA D\mathbf F(x)\|_{\mathscr B(X)}&\le Z.
\label{eq:NK_Z}
\end{align}
If there exists a radius $r\in[0,r^\star]$ such that
\begin{equation}\label{eq:NK_contraction}
Y+Zr\le r\qquad\text{and}\qquad Z<1,
\end{equation}
then $\mathbf F$ has a unique zero $\tilde x\in B(\bar x,r)$.
Moreover, $\tilde x$ is the unique zero of $\mathbf F$ in $B(\bar x,r^\star)$.
Furthermore, $D\mathbf F(x)$ is boundedly invertible for every $x\in B(\bar x,r^\star)$, with
\begin{equation}\label{eq:NK_inverse}
\|D\mathbf F(x)^{-1}\|_{\mathscr B(X)}
\le\frac{\|\cA\|_{\mathscr B(X)}}{1-Z}.
\end{equation}
In particular, the zero $\tilde x$ is non-degenerate.
\end{theorem}

\begin{proof}
Consider the quasi-Newton operator $\mathbf N(x)\bydef x-\cA\mathbf F(x)$.
Since $\cA$ is injective, the zeros of $\mathbf F$ are the fixed points of $\mathbf N$.
By~\eqref{eq:NK_Z} and the mean value inequality, $\mathbf N$ is a contraction on $B(\bar x,r^\star)$ with constant $Z<1$.
Moreover, for $x\in B(\bar x,r)$,
\begin{equation*}
\|\mathbf N(x)-\bar x\|_X
\le\|\mathbf N(x)-\mathbf N(\bar x)\|_X+\|\mathbf N(\bar x)-\bar x\|_X
\le Zr+Y\le r,
\end{equation*}
by~\eqref{eq:NK_Y} and~\eqref{eq:NK_contraction}.
Hence $\mathbf N$ maps $B(\bar x,r)$ into itself, and the Banach fixed point theorem gives a unique fixed point $\tilde x$ in this ball.
Since $\mathbf N$ is a contraction on $B(\bar x,r^\star)$, it has no other fixed point in this larger ball.

For every $x\in B(\bar x,r^\star)$ we have $\|I-\cA D\mathbf F(x)\|_{\mathscr B(X)}\le Z<1$, so that $\cA D\mathbf F(x)$ is invertible by the Neumann series, with
\begin{equation*}
\|(\cA D\mathbf F(x))^{-1}\|_{\mathscr B(X)}
\le\frac{1}{1-Z}.
\end{equation*}
In particular, $\cA$ is surjective and, being injective by hypothesis, is boundedly invertible.
Consequently, $D\mathbf F(x)$ is invertible, with $D\mathbf F(x)^{-1}=(\cA D\mathbf F(x))^{-1}\cA$, giving~\eqref{eq:NK_inverse}.
\end{proof}

\begin{notabene}
Throughout this paper, a ``bar'' denotes a numerical approximation, such as $\bar x$, and a ``tilde'' denotes the exact object whose existence is proved nearby, such as $\tilde x$.
\end{notabene}

\begin{remark}[Injectivity of the approximate inverse]
\label{rem:NK_injectivity}
In this paper, the Banach space $X$ always comes with a truncation operator $\Pile{}$, that is, a projection of finite rank, and its complement $\Pigt{}\bydef I-\Pile{}$.
The approximate inverse then has the form
\begin{equation}\label{eq:Aform}
\cA=\cA_{\le}\Pile{}+c\,\Pigt{},
\end{equation}
where $\cA_{\le}$ is a linear operator from the finite-dimensional range of $\Pile{}$ to itself and $c\ne0$ (in fact, in this paper $c=1$, except for the enclosure of the unstable eigenpair in Section~\ref{sec:morse_eigenpair} where $c=-1/\bar\mu_{\rm u}$).
For such an operator, the injectivity hypothesis of Theorem~\ref{thm:NK} does not need to be verified.
Indeed, if $Z<1$, a Neumann series argument shows that $\cA D\mathbf F(\bar x)$ is invertible, and so $\cA$ is surjective.
In turn, $\cA_{\le}$ is surjective, hence invertible, and therefore $\cA$ is injective.
\end{remark}

\subsection{Bounding compositions of the step map on a ball}\label{sec:enclosure}

The zero-finding problems of the next sections involve the $m$-fold composition $\cK_b^m$ of the step map and its derivatives with respect to $b$ and $\phi$.
We handle $b$ and $\phi$ together, on the Banach space
\begin{equation}\label{eq:X_nu}
X_\nu\bydef\R\times\ell^1_\nu,\qquad
\|(b,\phi)\|_{X_\nu}\bydef|b|+\|\phi\|_\nu,
\end{equation}
through the map $\mathbf K(b,\phi)\bydef(b,\cK_b(\phi))$.
For $b>0$ and $\phi\in\ell^1_\nu$, consider the iterates
\begin{equation}\label{eq:step_segments}
\phi_j\bydef \cK_b^{j-1} (\phi),\qquad 1\le j\le m,
\end{equation}
assuming that they belong to $\mathcal U_\nu$, and the derivatives
\begin{equation}\label{eq:po_step_derivatives}
\mathcal T_j\bydef D\mathbf K(b,\phi_j)=
\begin{pmatrix}
1&0\\
d_j&T_j
\end{pmatrix},
\qquad
\begin{aligned}
T_j&\bydef D\cK_b(\phi_j)=e^{-a\tau}\cE+\frac{b\tau}{2}\cL\cM_{g'(\varsigma\phi_j)},\\
d_j&\bydef\partial_b\cK_b(\phi_j)=\frac{\tau}{2}\cL[g(\varsigma\phi_j)\varsigma^{-1}].
\end{aligned}
\end{equation}

\begin{notabene}
Throughout, $A_j\cdots A_i$ denotes the product $A_jA_{j-1}\cdots A_{i+1}A_i$ of operators $A_i,\ldots,A_j$, with decreasing indices, and the identity when $i>j$.
\end{notabene}

By the chain rule,
\begin{equation}\label{eq:po_joint}
\mathcal T_m\cdots\mathcal T_1=
\begin{pmatrix}
1&0\\
\partial_b\cK_b^m(\phi)&D\cK_b^m(\phi)
\end{pmatrix},
\qquad
\mathcal T_j\cdots\mathcal T_i =
\begin{pmatrix}
1&0\\
\sum_{l=i}^{j}T_j\cdots T_{l+1}d_l&T_j\cdots T_i
\end{pmatrix}.
\end{equation}

Let $(\bb,\bphi)\in X_\nu$ be a numerical approximation and $r\ge0$.
Given computed approximations $\bar\phi_j$ of the iterates of $\bphi$ and $\bar{\mathcal T}_j$ of the derivatives, the goal is to bound accurately
\begin{equation}\label{eq:enclosure_goal}
C\big((b,\cK_b^m(\phi))-(\bb,\bar\phi_{m+1})\big)
\qquad\text{and}\qquad
C\big(\mathcal T_m\cdots\mathcal T_1-\bar{\mathcal T}_m\cdots\bar{\mathcal T}_1\big)B
\end{equation}
for all $(b,\phi)$ in the ball of radius $r$ centered at $(\bb,\bphi)$.
Here $B$ and $C$ are bounded linear operators; in the next sections, $C$ is an approximate inverse or the inverse of a change of basis, and $B$ is the identity or a change of basis.

Starting from $\bar\phi_1\bydef\bphi$, we rigorously enclose $\cK_{\bb}(\bar\phi_j)$, for $1\le j\le m$, in a ball whose center is a polynomial $\bar\phi_{j+1}$ and whose radius is $\epsilon^{\cK(\bar\phi_j)}$, that is,
\begin{equation}\label{eq:po_centre_error}
\|\cK_{\bb}(\bar\phi_j)-\bar\phi_{j+1}\|_\nu\le \epsilon^{\cK(\bar\phi_j)}.
\end{equation}
This relies on a rigorous enclosure of the nonlinearity, see Remark~\ref{rem:validated_DFT} and Section~\ref{sec:explicit_constants}.
In the same way, we also compute the approximate derivatives
\begin{equation}\label{eq:po_approximate_step_derivatives}
\bar{\mathcal T}_j\bydef
\begin{pmatrix}
1&0\\
\bar d_j&\bar T_j
\end{pmatrix},
\qquad
\bar T_j\bydef e^{-a\tau}\cE+\frac{\bb\tau}{2}\cL\cM_{\gamma_j},
\end{equation}
where the polynomials $\gamma_j$, of degree at most $N_{\gamma_j}$, and $\bar d_j$ approximate $g'(\varsigma\bar\phi_j)$ and $\partial_b\cK_{\bb}(\bar\phi_j)$, respectively, together with errors $\epsilon^{\mathcal T_j}_{r,\rho}$, for $\rho\ge0$, such that
\begin{equation}\label{eq:po_factor_sup}
\|D\mathbf K(b,\psi)-\bar{\mathcal T}_j\|_{\mathscr B(X_\nu)}\le\epsilon^{\mathcal T_j}_{r, \rho}
\qquad\text{whenever}\quad
|b-\bb|\le r,\quad \|\psi-\bar\phi_j\|_\nu\le\rho.
\end{equation}

It remains to combine the $m$ steps.
The following lemma allows us to bound the error on a product of operators in terms of norms of products, instead of products of norms, which would be much larger.

\begin{lemma}[Products]\label{lem:product_difference}
Let $X_0$, $X_1$ and $X_2$ be Banach spaces, $B\in\mathscr B(X_0,X_1)$ and $C\in \mathscr B(X_1,X_2)$.
For $A_l,\bar A_l\in \mathscr B(X_1)$ with $\|A_l-\bar A_l\|_{\mathscr B(X_1)}\le\epsilon_l$, $i\le l\le j$,
\begin{equation}\label{eq:product_difference}
\|C(A_j\cdots A_i-\bar A_j\cdots \bar A_i)B\|_{\mathscr B(X_0,X_2)}
\le\sum_{l=i}^j\|C\bar A_j\cdots \bar A_{l+1}\|_{\mathscr B(X_1,X_2)}\,\epsilon_l\,
\|A_{l-1}\cdots A_iB\|_{\mathscr B(X_0,X_1)}.
\end{equation}
Moreover, $\|A_j\cdots A_iB\|_{\mathscr B(X_0,X_1)}\le t_{i,j}^B$, where $t_{i,i-1}^B\bydef\|B\|_{\mathscr B(X_0,X_1)}$ and
\begin{equation}\label{eq:t_recursion}
t_{i,j}^B\bydef\|\bar A_j\cdots \bar A_iB\|_{\mathscr B(X_0,X_1)}
+\sum_{l=i}^{j}\|\bar A_j\cdots \bar A_{l+1}\|_{\mathscr B(X_1)}\,\epsilon_l\,t_{i,l-1}^B.
\end{equation}
We write $t_{i,j}\bydef t_{i,j}^I$ when $B$ is the identity.
\end{lemma}

\begin{proof}
Multiplying the telescoping identity
\begin{equation*}
A_j\cdots A_i-\bar A_j\cdots \bar A_i
=\sum_{l=i}^j \bar A_j\cdots \bar A_{l+1}(A_l-\bar A_l)A_{l-1}\cdots A_i
\end{equation*}
by $C$ on the left and by $B$ on the right, and taking norms, gives~\eqref{eq:product_difference}.
The second bound follows by induction on $j$, using~\eqref{eq:product_difference} with $C=I$.
\end{proof}

From now on, $t_{i,j}^B$ and $t_{i,j}$ denote the numbers of~\eqref{eq:t_recursion} for $\bar A_l=\bar{\mathcal T}_l$ and $\epsilon_l=\epsilon^{\mathcal T_l}_{r,\hat r_l}$, where the radii $\hat r_l$ are defined recursively by
\begin{equation}\label{eq:po_intermediate_enclosures}
\hat r_1\bydef r, \qquad
\hat r_{j+1}\bydef t_{1,j}\,r+\sum_{i=1}^{j}t_{i+1,j}\,\epsilon^{\cK(\bar\phi_i)},
\quad 1\le j<m.
\end{equation}
For a Banach space $X_2$ and $C\in\mathscr B(X_\nu,X_2)$, let also, for $0\le i\le m$,
\begin{equation}\label{eq:enclosure_sigma}
\sigma_i^C\bydef\|C\bar{\mathcal T}_m\cdots\bar{\mathcal T}_{i+1}\|_{\mathscr B(X_\nu,X_2)},
\qquad
s_i^C\bydef\sigma_i^C+\sum_{l=i+1}^{m}\sigma_l^C\,\epsilon^{\mathcal T_l}_{r,\hat{r}_l}\,t_{i+1,l-1}.
\end{equation}

The next lemma shows that $\hat r_j$ bounds the distance between the iterates $\phi_j$ and $\bar\phi_j$, and provides the bounds on~\eqref{eq:enclosure_goal}.

\begin{lemma}[Enclosure of compositions]\label{lem:enclosure}
Assume that, for $1\le j\le m$, every $\psi\in\ell^1_\nu$ such that $\|\psi-\bar\phi_j\|_\nu\le\hat r_j$ belongs to $\mathcal U_\nu$.
Then, for all $(b,\phi)\in X_\nu$ such that $|b-\bb|+\|\phi-\bphi\|_\nu\le r$, the iterates satisfy
\begin{equation}\label{eq:po_factor_errors}
|b-\bb|+\|\phi_j-\bar\phi_j\|_\nu\le\hat r_j,
\qquad 1\le j\le m.
\end{equation}
Moreover, for all Banach spaces $X_0$ and $X_2$, $B\in\mathscr B(X_0,X_\nu)$ and $C\in\mathscr B(X_\nu,X_2)$,
\begin{align}
\big\|C\big((b,\cK_b^m(\phi))-(\bb,\bar\phi_{m+1})\big)\big\|_{X_2}
&\le s_0^C\,\big(|b-\bb|+\|\phi-\bphi\|_\nu\big)+\sum_{i=1}^{m}s_i^C\,\epsilon^{\cK(\bar\phi_i)},\label{eq:enclosure_Y}\\
\big\|C\big(\mathcal T_m\cdots\mathcal T_1-\bar{\mathcal T}_m\cdots\bar{\mathcal T}_1\big)B\big\|_{\mathscr B(X_0,X_2)}
&\le\sum_{j=1}^{m}\sigma_j^C\,\epsilon^{\mathcal T_j}_{r,\hat{r}_j}\,t_{1,j-1}^B.\label{eq:enclosure_derivative}
\end{align}
\end{lemma}

\begin{proof}
Fix $(b,\phi)$ such that $|b-\bb|+\|\phi-\bphi\|_\nu\le r$, so that~\eqref{eq:po_factor_errors} holds for $j=1$.
Let $j\le m$, and assume that~\eqref{eq:po_factor_errors} holds for the indices $1\le l\le j$, so that $\phi_l\in\mathcal U_\nu$.
Let also $\phi_{m+1}\bydef\cK_b^m(\phi)$.
By the mean value theorem, with $(b_s,\psi_s)\bydef(\bb,\bar\phi_l)+s(b-\bb,\phi_l-\bar\phi_l)$ for $s\in[0,1]$,
\begin{equation*}
(b,\phi_{l+1})-(\bb,\bar\phi_{l+1})
=\hat{\mathcal T}_l\,(b-\bb,\phi_l-\bar\phi_l)+\big(0,\cK_{\bb}(\bar\phi_l)-\bar\phi_{l+1}\big),\qquad
\hat{\mathcal T}_l
\bydef\int_0^1D\mathbf K(b_s,\psi_s)\,\mathrm{d}s,
\end{equation*}
and $\|\hat{\mathcal T}_l-\bar{\mathcal T}_l\|_{\mathscr B(X_\nu)}\le\epsilon^{\mathcal T_l}_{r,\hat{r}_l}$ by~\eqref{eq:po_factor_sup}, since $|b_s-\bb|\le r$ and $\|\psi_s-\bar\phi_l\|_\nu\le\hat r_l$.
Applying this identity successively for $l=j,j-1,\ldots,1$ gives
\begin{equation*}
(b,\phi_{j+1})-(\bb,\bar\phi_{j+1})
=\hat{\mathcal T}_j\cdots\hat{\mathcal T}_1\,(b-\bb,\phi-\bphi)
+\sum_{i=1}^{j}\hat{\mathcal T}_j\cdots\hat{\mathcal T}_{i+1}\big(0,\cK_{\bb}(\bar\phi_i)-\bar\phi_{i+1}\big).
\end{equation*}
By Lemma~\ref{lem:product_difference}, $\|\hat{\mathcal T}_j\cdots\hat{\mathcal T}_{i+1}\|_{\mathscr B(X_\nu)}\le t_{i+1,j}$ and, when $j=m$, $\|C\hat{\mathcal T}_m\cdots\hat{\mathcal T}_{i+1}\|_{\mathscr B(X_\nu,X_2)}\le s_i^C$.

Hence, by~\eqref{eq:po_centre_error}, if $j<m$, the norm of the right-hand side is at most $\hat r_{j+1}$, which proves~\eqref{eq:po_factor_errors} by induction.
The bound~\eqref{eq:enclosure_Y} follows by applying $C$ to the above equality with $j=m$.

Finally, since the iterates $\phi_j$ stay within $\hat r_j$ of the centers $\bar\phi_j$, we have $\|\mathcal T_j-\bar{\mathcal T}_j\|_{\mathscr B(X_\nu)}\le\epsilon^{\mathcal T_j}_{r,\hat{r}_j}$, and Lemma~\ref{lem:product_difference} applied to the products $\mathcal T_m\cdots\mathcal T_1$ gives~\eqref{eq:enclosure_derivative}.
\end{proof}

When $b$ is fixed, only the vectors $(0,h)$ matter, on which $\mathcal T_j(0,h)=(0,T_jh)$ and $\bar{\mathcal T}_j(0,h)=(0,\bar T_jh)$.
The bound~\eqref{eq:enclosure_derivative} then reads, for $B\in\mathscr B(X_0,\ell^1_\nu)$ and $C\in\mathscr B(\ell^1_\nu,X_2)$,
\begin{equation}\label{eq:po_blocks}
\big\|C\big(T_m\cdots T_1-\bar T_m\cdots\bar T_1\big)B\big\|_{\mathscr B(X_0,X_2)}
\le\sum_{j=1}^{m}\|C\bar T_m\cdots\bar T_{j+1}\|_{\mathscr B(\ell^1_\nu,X_2)}\,\epsilon^{\mathcal T_j}_{r,\hat r_j}\,t_{1,j-1}^B,
\end{equation}
where $t_{i,j}^B$ is computed with $h\mapsto(0,Bh)$ in place of $B$.

\section{Periodic orbits}\label{sec:periodic_orbit}

In this section, we set up the proof of existence of periodic solutions of Equation~\eqref{eq:mg}.
We formulate a zero-finding problem involving a composition of the step map, and derive computable bounds for applying the Newton--Kantorovich theorem of Section~\ref{sec:NK} to it.
The verification itself is carried out in Section~\ref{sec:po_verification}.
We also identify the eigenvector of the trivial multiplier, associated with time translation, and show that the unknown $b$ does not depend on the anchor value of the phase condition.

\subsection{The zero-finding problem}\label{sec:po_zero}

Fix $m\ge2$.
A fixed point of the $m$-fold composition $\cK_b^m$ of the step map gives a periodic solution of Equation~\eqref{eq:mg} with period $m\tau$.
Conversely, any periodic solution of period $m\tau$ is a fixed point of $\cK_b^m$, provided the function representing it lies in $\ell^1_\nu$.

Since $b$ appears linearly in $\cK_b$, it is convenient to use it as an unknown and impose a phase condition.
We work on the Banach space $X_\nu=\R\times\ell^1_\nu$ of~\eqref{eq:X_nu}, on which $\Pile{N}$ acts as the identity on the scalar component and $\Pigt{N}$ annihilates it.
Consider the zero-finding problem
\begin{equation}\label{eq:F_po}
\mathbf F_{\rm po}(b,\phi;\delta)\bydef
\begin{pmatrix}
\ell_{\rm po}(\phi)-\delta\\
\phi-\cK_b^m(\phi)
\end{pmatrix},
\end{equation}
where $\ell_{\rm po}:\ell^1_\nu\to\R$ is a linear functional acting on the modes up to some order $N_{\rm po}$, that is, $\ell_{\rm po}=\ell_{\rm po}\Pile{N_{\rm po}}$, and $\delta\in\R$ is the \emph{anchor value}.
We call $\ell_{\rm po}(\phi)=\delta$ the \emph{phase condition}: it selects one member of the family of time translates of the periodic solution.

The domain of $\mathbf F_{\rm po}$ is the open subset of $X_\nu$ on which $b>0$ and all the iterates $\phi_1, \phi_2, \dots, \phi_m$ of~\eqref{eq:step_segments} belong to the set $\mathcal U_\nu$.
By Lemma~\ref{lem:analyticity}, $\mathbf F_{\rm po}$ is analytic on its domain.

The derivative with respect to $(b,\phi)$ is
\begin{equation}\label{eq:DF_po}
D\mathbf F_{\rm po}(b,\phi;\delta)=
\begin{pmatrix}
0&\ell_{\rm po}\\
-\partial_b\cK_b^m(\phi)&I-D\cK_b^m(\phi)
\end{pmatrix}.
\end{equation}
In particular, $D\cK_b^m(\phi)$ is compact on $\ell^1_\nu$ and it follows that $D\mathbf F_{\rm po}(b,\phi;\delta)$ is a compact perturbation of the identity on $X_\nu$.

\subsection{Time translation}\label{sec:neutral}

Equation~\eqref{eq:mg} is invariant under time translation.
This has two consequences for the periodic orbit problem, both used in the sequel.
First, $1$ is a Floquet multiplier, with an explicit eigenvector.
Second, changing the anchor value $\delta$ only translates the periodic solution in time, and does not change the unknown $b$.
The second fact is used in Section~\ref{sec:po_identification} to show that the periodic solutions at the two ends of the connecting orbit, which are computed with different anchor values, are the same.

For a function $\phi$ representing a sufficiently regular solution $x$ of~\eqref{eq:mg}, we denote
\begin{equation}\label{eq:dot}
\dot\phi\bydef\varsigma^{-1}\frac{\mathrm{d}}{\mathrm{d}t}(\varsigma\phi),
\qquad t\in[-1,1].
\end{equation}
Since $\varsigma(t)\phi(t)=x\big(\frac{\tau}{2}(t-1)\big)$, the function $\dot\phi$ represents $\frac{\tau}{2}x'$.

\begin{lemma}[Trivial multiplier]\label{lem:trivial_multiplier}
Let $(\tb,\tphi)$ be a zero of $\mathbf F_{\rm po}$ representing a nonconstant periodic solution, with iterates $\tphi_j\bydef\cK_{\tb}^{j-1}(\tphi)$,  for $j\ge1$, and $\tphi_0\bydef\tphi_m$.
Then the vectors
\begin{equation}\label{eq:neutral_vectors_explicit}
\xi_j\bydef\frac{\tau}{2}
\big[\tb g(\varsigma\tphi_{j-1})\varsigma^{-1}-a\tphi_j\big]\in\ell^1_\nu
\end{equation}
are nonzero and satisfy
\begin{equation}\label{eq:neutral_vectors}
\xi_j=\dot{\tphi}_j,
\qquad
D\cK_{\tb}(\tphi_j)\xi_j=\xi_{j+1}.
\end{equation}
In particular, $D\cK_{\tb}^m(\tphi)\xi_1=\xi_1$.
\end{lemma}

\begin{proof}
Differentiating~\eqref{eq:K}, and evaluating it at $-1$, we have $\frac{\mathrm{d}}{\mathrm{d}t}\tphi_j=\frac{\tb\tau}{2}g(\varsigma\tphi_{j-1})\varsigma^{-1}$ and $\tphi_j(-1)=e^{-a\tau}\tphi_{j-1}(1)$.
Since $\frac{\mathrm{d}}{\mathrm{d}t}\varsigma=-\frac{a\tau}{2}\varsigma$, the former is the first identity in~\eqref{eq:neutral_vectors}, and $\xi_j\in\ell^1_\nu$ by Lemma~\ref{lem:analyticity}.

For the second identity, we show that both sides have the same derivative and the same value at $-1$.
By~\eqref{eq:DK}, and by differentiating~\eqref{eq:neutral_vectors_explicit} with $\frac{\mathrm{d}}{\mathrm{d}t}(\varsigma\tphi_j)=\varsigma\dot{\tphi}_j=\varsigma\xi_j$,
\begin{equation*}
\frac{\mathrm{d}}{\mathrm{d}t}\big(D\cK_{\tb}(\tphi_j)\xi_j\big)
=\frac{\tb\tau}{2}\,g'(\varsigma\tphi_j)\,\xi_j
=\frac{\mathrm{d}}{\mathrm{d}t}\xi_{j+1}.
\end{equation*}
At $-1$, since $\varsigma(-1)=1$ and $\varsigma(1)=e^{-a\tau}$,
\begin{align*}
\big(D\cK_{\tb}(\tphi_j)\xi_j\big)(-1)
=e^{-a\tau}\xi_j(1)
&=\frac{\tau}{2}\big[\tb g\big(e^{-a\tau}\tphi_{j-1}(1)\big)-ae^{-a\tau}\tphi_j(1)\big]\\
&=\frac{\tau}{2}\big[\tb g\big(\tphi_j(-1)\big)-a\tphi_{j+1}(-1)\big]
=\xi_{j+1}(-1).
\end{align*}

Finally, if $\xi_j=0$ for some $j$, then all the $\xi_j$ vanish by the second identity.
Then every $\varsigma\tphi_j$ is constant by the first identity, and so is the periodic solution, a contradiction.
\end{proof}

\begin{lemma}[Independence of {\boldmath$b$} from the anchor value]
\label{lem:b_constant}
Let $J\subset\R$ be an interval and let $\delta\mapsto(b(\delta),\phi(\delta))\in X_\nu$ be a $C^1$ family on $J$ such that $\mathbf F_{\rm po}(b(\delta),\phi(\delta);\delta)=0$, with $D\mathbf F_{\rm po}(b(\delta),\phi(\delta);\delta)$ invertible and $\phi(\delta)$ representing a nonconstant periodic solution of Equation~\eqref{eq:mg}.
Then $b$ is constant on $J$, and the periodic solutions represented by $\phi(\delta)$, $\delta\in J$, are time translates of one another.
\end{lemma}

\begin{proof}
Let $\xi_j(\delta)$ denote the vectors of Lemma~\ref{lem:trivial_multiplier} at $(b(\delta),\phi(\delta))$.
Differentiating the zero-finding problem with respect to $\delta$, and using $D\cK_b^m(\phi)\xi_1=\xi_1$,
\begin{equation*}
D\mathbf F_{\rm po}(b,\phi;\delta)
\begin{pmatrix}\partial_\delta b\\\partial_\delta\phi\end{pmatrix}
=
\begin{pmatrix}1\\0\end{pmatrix},
\qquad
D\mathbf F_{\rm po}(b,\phi;\delta)
\begin{pmatrix}0\\\xi_1\end{pmatrix}
=
\begin{pmatrix}\ell_{\rm po}(\xi_1)\\0\end{pmatrix}.
\end{equation*}
Since $\xi_1\ne0$ and $D\mathbf F_{\rm po}$ is invertible, we get $\ell_{\rm po}(\xi_1)\ne0$ and
\begin{equation*}
\partial_\delta b(\delta)=0,\qquad
\partial_\delta\phi(\delta)=\frac{\xi_1(\delta)}{\ell_{\rm po}(\xi_1(\delta))}.
\end{equation*}
Hence $b$ is constant, and $\phi$ moves along the direction of time translation.
Applying $D\cK_b^{j-1}(\phi(\delta))$, and since $\xi_j=\dot\phi_j$ by Lemma~\ref{lem:trivial_multiplier}, every iterate of the periodic solution satisfies
\begin{equation*}
\partial_\delta\phi_j(\delta)=\frac{\dot\phi_j(\delta)}{\ell_{\rm po}(\xi_1(\delta))},
\end{equation*}
that is, its derivative with respect to $\delta$ is a multiple of its derivative in time, the same multiple for all the segments.
Hence varying $\delta$ translates the periodic solution in time.
\end{proof}

In the connecting orbit problem of Section~\ref{sec:connection}, the periodic solution on the departing side is represented with a different anchor value from the one on the receiving side, and the two are identified in Section~\ref{sec:po_identification}.
For this reason, the periodic orbit is validated for a whole interval of anchor values $\delta$ at once.
We nevertheless present the bounds of the next subsection pointwise, that is, for a single fixed $\delta$.
Indeed, one of the main results of~\cite{BredenHenot} is that the bounds of the pointwise problem are enough: the \emph{lift} to a parameterized family consists in expanding every unknown in $\delta$ and reading the very same estimates with a different norm and a different Banach algebra.
Precisely, after rescaling the interval $J$ of anchor values to $[-1,1]$, the unknowns $(b,\phi)$ become Chebyshev series in $\delta$, that is, elements of $\ell^1_\omega(\R\times\ell^1_\nu)$, and $\cA_{\rm po}$ the associated multiplication operator.
Since $\delta$ enters $\mathbf F_{\rm po}$ pointwise, $\mathbf F_{\rm po}$ is a superposition operator in the sense of~\cite[Definition~2.8]{BredenHenot}.
The bounds $Y_{\rm po}$ and $Z_{\rm po}$ are then obtained by the computations of the next subsection, with $\ell^1_\nu$ replaced by $\ell^1_\omega(\ell^1_\nu)$ and products replaced by Chebyshev convolutions in $\delta$.
By~\cite[Theorem~2.11]{BredenHenot}, these bounds hold for every $\delta\in J$ with the same constants.
Hence Theorem~\ref{thm:NK} applies at each $\delta\in J$ and yields a $C^1$ family $\delta\mapsto(\tilde b(\delta),\tilde\phi(\delta))$, by the implicit function theorem, with radii $r_{\rm po}\le r_{\rm po}^\star$ independent of $\delta$.

\subsection{Newton--Kantorovich bounds}\label{sec:po_NK}

Let $\bar x\bydef(\bb,\bphi)$ be a numerical approximation of a zero of $\mathbf F_{\rm po}$ for a fixed anchor value $\delta$, and let
\begin{equation*}
\cA_{\rm po}\bydef\cA_{\le N_{\rm po}}\Pile{N_{\rm po}}+\Pigt{N_{\rm po}}
\end{equation*}
be an approximate inverse of $D\mathbf F_{\rm po}(\bar x;\delta)$, where $\cA_{\le N_{\rm po}}$ is a numerical inverse of the finite-dimensional part of the derivative, of the same order $N_{\rm po}$ as the phase condition, and the projections act on $X_\nu$ as in Section~\ref{sec:po_zero}.

To apply Theorem~\ref{thm:NK}, we seek computable bounds $Y_{\rm po}$ and $Z_{\rm po}$ satisfying
\begin{align}
\|\cA_{\rm po}\mathbf F_{\rm po}(\bar x;\delta)\|_{X_\nu}
&\le Y_{\rm po},\label{eq:po_Y}\\
\sup_{x\in B(\bar x,r_{\rm po}^\star)}
\|I-\cA_{\rm po} D\mathbf F_{\rm po}(x;\delta)\|_{\mathscr B(X_\nu)}
&\le Z_{\rm po},\label{eq:po_Z}
\end{align}
where $B(\bar x,r_{\rm po}^\star)$ is contained in the domain of $\mathbf F_{\rm po}$.

The quantities of Section~\ref{sec:enclosure} are taken with $r=r_{\rm po}^\star$.
Let $\cA_{{\rm po},\phi}(h_b,h_\phi)\bydef\cA_{\rm po}(0,h_\phi)$ denote $\cA_{\rm po}$ without its first column, and let
\begin{equation*}
\bar{\mathbf F}_{\rm po}\bydef
\begin{pmatrix}
\ell_{\rm po}(\bphi)-\delta \\
\bphi-\bar\phi_{m+1}
\end{pmatrix},
\qquad
\cA_{\rm po}^\dagger\bydef
\begin{pmatrix}
0&\ell_{\rm po}\\
-\sum_{j=1}^m\bar T_m\cdots\bar T_{j+1}\bar d_j&I-\bar T_m\cdots\bar T_1
\end{pmatrix}
\end{equation*}
be the computed approximations of $\mathbf F_{\rm po}(\bar x;\delta)$ and $D\mathbf F_{\rm po}(\bar x;\delta)$.
Finally, let $N^+_{\rm po}\bydef N_{\rm po}+\sum_{j=1}^m(N_{\gamma_j}+1)$.

\begin{proposition}[Bounds for the periodic orbit]\label{prop:po_bounds}
The bounds~\eqref{eq:po_Y} and~\eqref{eq:po_Z} hold with
\begin{equation}\label{eq:po_Y_bound}
Y_{\rm po}\bydef\|\cA_{\rm po}\bar{\mathbf F}_{\rm po}\|_{X_\nu}+\sum_{i=1}^{m} s_i^{\cA_{{\rm po},\phi}}\,\epsilon^{\cK(\bar\phi_i)},
\end{equation}
and
\begin{equation}\label{eq:po_Z_final}
Z_{\rm po}\bydef\max\big\{
\|(I-\cA_{\rm po}\cA_{\rm po}^\dagger)\Pile{N^+_{\rm po}}\|_{\mathscr B(X_\nu)},\
\|\cA_{{\rm po},\phi}\bar{\mathcal T}_m\cdots\bar{\mathcal T}_1\Pigt{N^+_{\rm po}}\|_{\mathscr B(X_\nu)}
\big\}
+\sum_{j=1}^m \sigma_j^{\cA_{{\rm po},\phi}}\,\epsilon^{\mathcal T_j}_{r_{\rm po}^\star,\hat r_j}\,t_{1,j-1}.
\end{equation}
\end{proposition}

\begin{proof}
We have $\mathbf F_{\rm po}(\bar x;\delta)=\bar{\mathbf F}_{\rm po}-\big(0,\cK_{\bb}^m(\bphi)-\bar\phi_{m+1}\big)$, and the bound~\eqref{eq:po_Y} follows from~\eqref{eq:enclosure_Y} with $C=\cA_{{\rm po},\phi}$ at $(b,\phi)=(\bb,\bphi)$.

For~\eqref{eq:po_Z}, let $x\in B(\bar x,r_{\rm po}^\star)$ and write
\begin{equation*}
I-\cA_{\rm po}D\mathbf F_{\rm po}(x;\delta)
=\big(I-\cA_{\rm po}\cA_{\rm po}^\dagger\big)
+\cA_{\rm po}\big(\cA_{\rm po}^\dagger-D\mathbf F_{\rm po}(x;\delta)\big).
\end{equation*}
By~\eqref{eq:DF_po} and~\eqref{eq:po_joint}, the last term is $\cA_{{\rm po},\phi}\big(\mathcal T_m\cdots\mathcal T_1-\bar{\mathcal T}_m\cdots\bar{\mathcal T}_1\big)$, and its norm is bounded by the sum in~\eqref{eq:po_Z_final}, by~\eqref{eq:enclosure_derivative} with $B=I$.
For the first term, we have
\begin{align*}
\|I-\cA_{\rm po}\cA_{\rm po}^\dagger\|_{\mathscr B(X_\nu)}
&=\max\big\{\|(I-\cA_{\rm po}\cA_{\rm po}^\dagger)\Pile{N^+_{\rm po}}\|_{\mathscr B(X_\nu)},\ \|(I-\cA_{\rm po}\cA_{\rm po}^\dagger)\Pigt{N^+_{\rm po}}\|_{\mathscr B(X_\nu)}\big\}\\
&=\max\big\{\|(I-\cA_{\rm po}\cA_{\rm po}^\dagger)\Pile{N^+_{\rm po}}\|_{\mathscr B(X_\nu)},\ \|\cA_{{\rm po},\phi}\bar{\mathcal T}_m\cdots\bar{\mathcal T}_1\Pigt{N^+_{\rm po}}\|_{\mathscr B(X_\nu)}\big\},
\end{align*}
since $\cA_{\rm po}\Pigt{N^+_{\rm po}}=\Pigt{N^+_{\rm po}}$ and $\ell_{\rm po}\Pigt{N^+_{\rm po}}=0$.
\end{proof}

Theorem~\ref{thm:NK} applies whenever there exists $r_{\rm po}\in[0,r_{\rm po}^\star]$ such that
\begin{equation}\label{eq:po_contraction}
Y_{\rm po}+Z_{\rm po}r_{\rm po}\le r_{\rm po}\qquad\text{and}\qquad Z_{\rm po}<1.
\end{equation}
This yields a zero $(\tb,\tphi)$ of $\mathbf F_{\rm po}$ such that $D\mathbf F_{\rm po}(\tb,\tphi)$ is invertible and
\begin{equation}\label{eq:po_enclosure}
\|(\tb,\tphi)-(\bb,\bphi)\|_{X_\nu}\le r_{\rm po}.
\end{equation}

\section{Morse index}\label{sec:morse}

In this section, we study the Floquet multipliers of the periodic solution represented by a zero $(\tb,\tphi)$ of $\mathbf F_{\rm po}$, for a fixed anchor value $\delta$, whose existence is established in Section~\ref{sec:po_verification}.
By Lemma~\ref{lem:b_constant}, other anchor values give time translates of this solution, with the same multipliers.
In our setting, the role of the monodromy operator is played by
\begin{equation}\label{eq:T}
T\bydef D\cK_{\tb}^m(\tphi),
\end{equation}
which is compact on $\ell^1_\nu$.
Its nonzero spectrum, including algebraic multiplicities, agrees with that of the linearized solution operator on the space of continuous functions; this fact is established later, by Corollary~\ref{cor:floquet_transfer}.

Our objective is therefore to prove that the periodic solution is hyperbolic with \emph{Morse index} one, the Morse index being the number of multipliers outside the unit disk, counted with algebraic multiplicity.
To this end, we enclose a simple real multiplier $\tilde\mu_{\rm u}$ with $|\tilde\mu_{\rm u}|>1$, prove that $1$ is algebraically simple, and exclude any other multiplier of modulus at least one.
Section~\ref{sec:morse_gersh} counts the multipliers by comparing $T$, in a basis containing two approximate eigenvectors, with a diagonal operator.
Section~\ref{sec:morse_eigenpair} encloses the unstable eigenpair, which is needed for the strong stable manifold of Section~\ref{sec:stable_manifold}.
In both cases, we derive the bounds, while the verification is carried out in Section~\ref{sec:morse_verification}.

Recall that $(\tb,\tphi)$ lies in the ball of radius $r_{\rm po}$ around $(\bb,\bphi)$, with $r_{\rm po}$ satisfying~\eqref{eq:po_contraction}.
Throughout this section, the quantities of Section~\ref{sec:enclosure} are taken with $r=r_{\rm po}$.
We write
\begin{equation}\label{eq:T_factors}
T=T_m\cdots T_1,
\qquad
\bar T\bydef\bar T_m\cdots\bar T_1,
\end{equation}
where $T_j=D\cK_{\tb}(\tphi_j)$, with the iterates $\tphi_j$ of~\eqref{eq:step_segments}.

\subsection{Counting the multipliers}\label{sec:morse_gersh}

Let $\bar\mu_{\rm u}\in\R$ with $|\bar\mu_{\rm u}|>1$, $\bar v_{\rm u}$ and $\bar v_{\rm trv}$ be numerical approximations of the unstable multiplier, of its eigenvector, and of the eigenvector $\xi_1$ of the trivial multiplier.
Let also $\bar v_{\rm u}^*=\bar v_{\rm u}^*\Pile{N_V}$ and $\bar v_{\rm trv}^*=\bar v_{\rm trv}^*\Pile{N_V}$ be numerical approximations of the corresponding eigenfunctionals, that is, of the left eigenvectors, normalized so that $\bar v_{\rm u}^*(\bar v_{\rm u})\approx1$, $\bar v_{\rm trv}^*(\bar v_{\rm trv})\approx1$, $\bar v_{\rm u}^*(\bar v_{\rm trv})\approx0$ and $\bar v_{\rm trv}^*(\bar v_{\rm u})\approx0$.
The vectors $\bar v_{\rm u}$ and $\bar v_{\rm trv}$ are polynomials of degree $N_V$.
The operator
\begin{equation*}
\mathcal{Q}\bydef\bar v_{\rm u}\,\bar v_{\rm u}^*+\bar v_{\rm trv}\,\bar v_{\rm trv}^*
\end{equation*}
approximates the spectral projection of $T$ associated with the unstable and trivial multipliers, so that
\begin{equation*}
\mathcal{Q}^2\approx \mathcal{Q},
\qquad
T\mathcal{Q}\approx\mathcal{Q}T.
\end{equation*}
In other words, the ranges of $\mathcal{Q}$ and $I-\mathcal{Q}$ are approximately invariant under $T$.
Let
\begin{equation}\label{eq:morse_V}
V\bydef
\begin{pmatrix}
V_{\le N_V}&0\\
0&I
\end{pmatrix},
\qquad
V_{\le N_V}\bydef
\Big(\,
\underbrace{\bar v_{\rm u}\ \ \ \bar v_{\rm trv}}_{\text{basis of the range of }\mathcal{Q}}
\ \Big|\
\underbrace{(I-\mathcal{Q})e_2\ \ \cdots\ \ (I-\mathcal{Q})e_{N_V}}_{\text{in the range of }I-\mathcal{Q}}
\,\Big),
\end{equation}
where the blocks of $V$ correspond to the modes $k\le N_V$ and $k>N_V$.
Beyond $N_V$, $(I-\mathcal{Q})e_k=e_k$ since the functionals act on the modes $k\le N_V$ only, and the canonical vectors are retained.
Whenever the matrix $V_{\le N_V}$ is invertible, $V$ is an isomorphism of $\ell^1_\nu$, and $V^{-1}$ has the same block form with $V_{\le N_V}^{-1}$.
The invertibility is proved, and the norms involving $V^{-1}$ are computed, as described in Remark~\ref{rem:V_inverse}.
Set
\begin{equation}
\Psi\bydef V^{-1}TV
\approx
\left(\begin{array}{cc|c}
\bar\mu_{\rm u}&0&\\
0&1&0\\
\hline
\multicolumn{2}{c|}{0}&\Psi_{\rm s}
\end{array}\right),
\qquad
\bar\Lambda\bydef
\left(\begin{array}{cc|c}
\bar\mu_{\rm u}&0&\\
0&1&0\\
\hline
\multicolumn{2}{c|}{0}&0
\end{array}\right),
\end{equation}
where the blocks correspond to the columns $k\le1$ and $k\ge2$, and $\Psi_{\rm s}$ represents $T$ on the complementary spectral subspace.
The operator $\Psi$ has the same spectrum as $T$.
The difference $\Psi-\bar\Lambda$ consists of the block $\Psi_{\rm s}$ and of the defects of the three other blocks, which are small but not zero since $\mathcal{Q}$ is only an approximate spectral projection.

By Gershgorin's theorem the eigenvalues of $T$ lie in disks centered at the diagonal entries of $\bar\Lambda$, whose radii are the norms of the corresponding columns of $\Psi-\bar\Lambda$,
\begin{equation}
\Big\{|z-\bar\mu_{\rm u}|\le\|(\Psi-\bar\Lambda)e_0\|_\nu\Big\}
\cup
\Big\{|z-1|\le\frac{\|(\Psi-\bar\Lambda)e_1\|_\nu}{2\nu}\Big\}
\cup
\Big\{|z|\le\|(\Psi-\bar\Lambda)\Pigt{1}\|_{\mathscr B(\ell^1_\nu)}\Big\}.
\end{equation}
In our application the contraction on the stable part is sufficiently strong that the three disks remain disjoint when each radius is replaced by the largest one, $\|\Psi-\bar\Lambda\|_{\mathscr B(\ell^1_\nu)}$.

\begin{lemma}[Morse index]\label{lem:count}
Suppose that
\begin{equation}\label{eq:morse_condition}
\|\Psi-\bar\Lambda\|_{\mathscr B(\ell^1_\nu)}<\min\Big\{\frac12,\,|\bar\mu_{\rm u}|-1,\,\frac{|\bar\mu_{\rm u}-1|}{2}\Big\}.
\end{equation}
Then $T$ has a real algebraically simple eigenvalue $\tilde\mu_{\rm u}$ such that $|\tilde\mu_{\rm u}-\bar\mu_{\rm u}|\le\|\Psi-\bar\Lambda\|_{\mathscr B(\ell^1_\nu)}$, so that $|\tilde\mu_{\rm u}|>1$ and $\tilde\mu_{\rm u}$ has the sign of $\bar\mu_{\rm u}$, the eigenvalue $1$ of $T$ is algebraically simple, and the rest of the spectrum of $T$ is contained in the disk $\{z\in\C:|z|\le\|\Psi-\bar\Lambda\|_{\mathscr B(\ell^1_\nu)}\}$, of radius less than one half.
In particular, the Morse index is one.
\end{lemma}

\begin{proof}
Consider the closed disks centered at $\bar\mu_{\rm u}$, $1$ and $0$, all of the same radius $\|\Psi-\bar\Lambda\|_{\mathscr B(\ell^1_\nu)}$.
Each term of the minimum in~\eqref{eq:morse_condition} separates two of them:
\begin{align*}
\|\Psi-\bar\Lambda\|_{\mathscr B(\ell^1_\nu)}&<|\bar\mu_{\rm u}|-1
&&\Longrightarrow&&\text{the disk centered at $\bar\mu_{\rm u}$ lies in $\{|z|>1\}$,}\\
\|\Psi-\bar\Lambda\|_{\mathscr B(\ell^1_\nu)}&<\frac{|\bar\mu_{\rm u}-1|}{2}
&&\Longrightarrow&&\text{the disks centered at $\bar\mu_{\rm u}$ and at $1$ are disjoint,}\\
\|\Psi-\bar\Lambda\|_{\mathscr B(\ell^1_\nu)}&<\frac12
&&\Longrightarrow&&\text{the disks centered at $1$ and at $0$ are disjoint.}
\end{align*}
Thus the three disks are pairwise disjoint, and the one centered at $0$ is contained in the open unit disk.
Since $\bar\Lambda$ is diagonal, for $t\in[0,1]$ and $z\in\C$ outside these disks,
\begin{align*}
zI-\bar\Lambda-t(\Psi-\bar\Lambda)&=\big[I-t(\Psi-\bar\Lambda)(zI-\bar\Lambda)^{-1}\big](zI-\bar\Lambda),\\
\|t(\Psi-\bar\Lambda)(zI-\bar\Lambda)^{-1}\|_{\mathscr B(\ell^1_\nu)}&\le\frac{\|\Psi-\bar\Lambda\|_{\mathscr B(\ell^1_\nu)}}{\min\{|z-\bar\mu_{\rm u}|,|z-1|,|z|\}}<1,
\end{align*}
so that $zI-\bar\Lambda-t(\Psi-\bar\Lambda)$ is invertible by a Neumann series.
Hence the spectrum of $\bar\Lambda+t(\Psi-\bar\Lambda)$ is contained in the union of the disks for every $t\in[0,1]$.
Consequently, the Riesz projection of $\bar\Lambda+t(\Psi-\bar\Lambda)$ associated with the disk centered at $\bar\mu_{\rm u}$ depends continuously on $t$, and so its rank does not depend on $t$.
This rank is one at $t=0$, hence at $t=1$: the operator $\Psi$, and therefore $T$, has exactly one eigenvalue in this disk, counted with algebraic multiplicity.
The same holds for the disk centered at $1$.
By Lemma~\ref{lem:trivial_multiplier}, $1$ is an eigenvalue of $T$.
It does not belong to the other disks, so it is the eigenvalue in the disk centered at $1$.
Finally, $T$ is real, so its nonreal eigenvalues come in conjugate pairs, and the eigenvalue in the disk centered at $\bar\mu_{\rm u}$ is real.
\end{proof}

\begin{remark}[More approximate eigenvectors]\label{rem:n_eig}
The left block of $V_{\le N_V}$ may contain $n_{\rm eig}>2$ approximate eigenvectors, adding those of the stable multipliers closest to the unit circle.
Their approximations $\bar\mu_2,\ldots,\bar\mu_{n_{\rm eig}-1}$ then move from $\Psi_{\rm s}$ to the diagonal of $\bar\Lambda$, which reduces $\|\Psi-\bar\Lambda\|_{\mathscr B(\ell^1_\nu)}$, and Lemma~\ref{lem:count} holds with $\frac12$ replaced by $\frac12(1-\max_k|\bar\mu_k|)$.
That being said, the gain is limited by the resolution of the eigenvectors.
Since $T$ is compact, its multipliers accumulate at $0$, and the numerical eigenvectors associated with small multipliers are poorly resolved and almost linearly dependent, so that $V$ becomes ill-conditioned.
\end{remark}

It remains to bound $\|\Psi-\bar\Lambda\|_{\mathscr B(\ell^1_\nu)}$.
Let $N^+_V\bydef N_V+\sum_{j=1}^m(N_{\gamma_j}+1)$.

\begin{proposition}[Bound for the Morse index]\label{prop:morse_bound}
We have
\begin{equation}\label{eq:morse_bound}
\begin{aligned}
\|\Psi-\bar\Lambda\|_{\mathscr B(\ell^1_\nu)}
&\le\max\big\{\|(V^{-1}\bar TV-\bar\Lambda)\Pile{N^+_V}\|_{\mathscr B(\ell^1_\nu)},\ \|V^{-1}\bar T_m\cdots\bar T_1\Pigt{N^+_V}\|_{\mathscr B(\ell^1_\nu)}\big\}\\
&\quad+\sum_{j=1}^m\|V^{-1}\bar T_m\cdots\bar T_{j+1}\|_{\mathscr B(\ell^1_\nu)}\,\epsilon^{\mathcal T_j}_{r_{\rm po},\hat r_j}\,t_{1,j-1}^V.
\end{aligned}
\end{equation}
\end{proposition}

\begin{proof}
We have $\Psi-\bar\Lambda=\big(V^{-1}\bar TV-\bar\Lambda\big)+V^{-1}(T-\bar T)V$, and the norm of the last term is bounded by the sum in~\eqref{eq:morse_bound}, by~\eqref{eq:po_blocks} with $C=V^{-1}$ and $B=V$.
For the first term, we have
\begin{align*}
\|V^{-1}\bar TV-\bar\Lambda\|_{\mathscr B(\ell^1_\nu)}
&=\max\big\{\|(V^{-1}\bar TV-\bar\Lambda)\Pile{N^+_V}\|_{\mathscr B(\ell^1_\nu)},\ \|(V^{-1}\bar TV-\bar\Lambda)\Pigt{N^+_V}\|_{\mathscr B(\ell^1_\nu)}\big\}\\
&=\max\big\{\|(V^{-1}\bar TV-\bar\Lambda)\Pile{N^+_V}\|_{\mathscr B(\ell^1_\nu)},\ \|V^{-1}\bar T_m\cdots\bar T_1\Pigt{N^+_V}\|_{\mathscr B(\ell^1_\nu)}\big\},
\end{align*}
since $V\Pigt{N^+_V}=\Pigt{N^+_V}$ and $\bar\Lambda\Pigt{N^+_V}=0$.
\end{proof}

\subsection{Enclosure of the unstable eigenpair}
\label{sec:morse_eigenpair}

The construction of the strong stable manifold in Section~\ref{sec:stable_manifold} requires not only a count of the unstable multipliers, but also a rigorous enclosure of the unstable eigenvector.
We apply Theorem~\ref{thm:NK} to the zero-finding problem
\begin{equation}\label{eq:F_eigenpair}
\mathbf F_{\rm u}(\mu,v)\bydef
\begin{pmatrix}
\ell_{\rm u}(v)-1\\
Tv-\mu v
\end{pmatrix}
\end{equation}
on the space $X_\nu$ defined in~\eqref{eq:X_nu}, where $\ell_{\rm u}=\ell_{\rm u}\Pile{N_{\rm u}}$ is a bounded linear functional normalizing the eigenvector.
Let $\bar x_{\rm u}\bydef(\bar\mu_{\rm u},\bar v_{\rm u})$, with $\bar\mu_{\rm u}$ and $\bar v_{\rm u}$ as in Section~\ref{sec:morse_gersh}, and
\begin{equation*}
\cA_{\rm u}\bydef\cA_{\le N_{\rm u}}\Pile{N_{\rm u}}-\frac{1}{\bar\mu_{\rm u}}\Pigt{N_{\rm u}},
\qquad
\cA_{\rm u}^\dagger\bydef
\begin{pmatrix}
0&\ell_{\rm u}\\
-\bar v_{\rm u}&\bar T-\bar\mu_{\rm u}I
\end{pmatrix},
\end{equation*}
where $\cA_{\le N_{\rm u}}$ is a numerical inverse of the finite-dimensional part of $\cA_{\rm u}^\dagger$.
The tail of $\cA_{\rm u}$ inverts the tail of $-\bar\mu_{\rm u}I$, the operator $\bar T$ being compact.
Let $\cA_{{\rm u},\phi}h\bydef\cA_{\rm u}(0,h)$.

The operator $T$ is only known through $\bar T$.
By~\eqref{eq:po_blocks} with $B=C=I$,
\begin{equation}\label{eq:morse_T_error}
\|T-\bar T\|_{\mathscr B(\ell^1_\nu)}\le\epsilon^T\bydef\sum_{j=1}^m \|\bar T_m\cdots\bar T_{j+1}\|_{\mathscr B(\ell^1_\nu)}\,\epsilon^{\mathcal T_j}_{r_{\rm po},\hat r_j}\,t_{1,j-1}.
\end{equation}

Let $\bar{\mathbf F}_{\rm u}\bydef(\ell_{\rm u}(\bar v_{\rm u})-1,\bar T\bar v_{\rm u}-\bar\mu_{\rm u}\bar v_{\rm u})$ and $N^+_{\rm u}\bydef N_{\rm u}+\sum_{j=1}^m(N_{\gamma_j}+1)$.

\begin{proposition}[Bounds for the eigenpair]\label{prop:eigenpair_bounds}
For every $r_{\rm u}^\star\ge0$,
\begin{equation*}
\|\cA_{\rm u}\mathbf F_{\rm u}(\bar x_{\rm u})\|_{X_\nu}\le Y_{\rm u},
\qquad
\sup_{(\mu,v)\in B(\bar x_{\rm u},r_{\rm u}^\star)}\|I-\cA_{\rm u}D\mathbf F_{\rm u}(\mu,v)\|_{\mathscr B(X_\nu)}\le Z_{\rm u},
\end{equation*}
with
\begin{equation}\label{eq:eigenpair_Y}
Y_{\rm u}\bydef\|\cA_{\rm u}\bar{\mathbf F}_{\rm u}\|_{X_\nu}+\|\cA_{\rm u}\|_{\mathscr B(X_\nu)}\,\epsilon^T\,\|\bar v_{\rm u}\|_\nu
\end{equation}
and
\begin{equation}\label{eq:eigenpair_Z}
Z_{\rm u}\bydef\max\big\{
\|(I-\cA_{\rm u}\cA_{\rm u}^\dagger)\Pile{N^+_{\rm u}}\|_{\mathscr B(X_\nu)},\
\|\cA_{{\rm u},\phi}\bar T_m\cdots\bar T_1\Pigt{N^+_{\rm u}}\|_{\mathscr B(\ell^1_\nu,X_\nu)}
\big\}
+\|\cA_{\rm u}\|_{\mathscr B(X_\nu)}(\epsilon^T+r_{\rm u}^\star).
\end{equation}
\end{proposition}

\begin{proof}
Since $\mathbf F_{\rm u}(\bar x_{\rm u})=\bar{\mathbf F}_{\rm u}+\big(0,(T-\bar T)\bar v_{\rm u}\big)$, the first bound follows from~\eqref{eq:morse_T_error}.
For the second one, let $(\mu,v)\in B(\bar x_{\rm u},r_{\rm u}^\star)$ and write
\begin{equation*}
I-\cA_{\rm u}D\mathbf F_{\rm u}(\mu,v)
=\big(I-\cA_{\rm u}\cA_{\rm u}^\dagger\big)
+\cA_{\rm u}
\begin{pmatrix}
0&0\\
v-\bar v_{\rm u}&\bar T-T+(\mu-\bar\mu_{\rm u})I
\end{pmatrix}.
\end{equation*}
The norm of the last matrix is at most $\max\big\{\|v-\bar v_{\rm u}\|_\nu,\ \epsilon^T+|\mu-\bar\mu_{\rm u}|\big\}\le\epsilon^T+r_{\rm u}^\star$.
For the first term, we have
\begin{align*}
\|I-\cA_{\rm u}\cA_{\rm u}^\dagger\|_{\mathscr B(X_\nu)}
&=\max\big\{\|(I-\cA_{\rm u}\cA_{\rm u}^\dagger)\Pile{N^+_{\rm u}}\|_{\mathscr B(X_\nu)},\ \|(I-\cA_{\rm u}\cA_{\rm u}^\dagger)\Pigt{N^+_{\rm u}}\|_{\mathscr B(X_\nu)}\big\}\\
&=\max\big\{\|(I-\cA_{\rm u}\cA_{\rm u}^\dagger)\Pile{N^+_{\rm u}}\|_{\mathscr B(X_\nu)},\ \|\cA_{{\rm u},\phi}\bar T_m\cdots\bar T_1\Pigt{N^+_{\rm u}}\|_{\mathscr B(\ell^1_\nu,X_\nu)}\big\},
\end{align*}
since $\cA_{\rm u}\Pigt{N^+_{\rm u}}=-\bar\mu_{\rm u}^{-1}\Pigt{N^+_{\rm u}}$ and $\ell_{\rm u}\Pigt{N^+_{\rm u}}=0$.
\end{proof}

If there exists $r_{\rm u}\in[0,r_{\rm u}^\star]$ such that
\begin{equation}\label{eq:eigenpair_contraction}
Y_{\rm u}+Z_{\rm u}r_{\rm u}\le r_{\rm u}\qquad\text{and}\qquad Z_{\rm u}<1,
\end{equation}
then Theorem~\ref{thm:NK} gives an eigenpair $(\tilde\mu_{\rm u},\tilde v_{\rm u})$ of $T$ satisfying
\begin{equation}\label{eq:eigenpair_enclosure}
|\tilde\mu_{\rm u}-\bar\mu_{\rm u}|+
\|\tilde v_{\rm u}-\bar v_{\rm u}\|_\nu\le r_{\rm u}.
\end{equation}
When $r_{\rm u}<|\bar\mu_{\rm u}|-1$, we have $|\tilde\mu_{\rm u}|>1$, and by Lemma~\ref{lem:count} this is the unstable multiplier, with $\tilde v_{\rm u}$ its eigenvector normalized by $\ell_{\rm u}(\tilde v_{\rm u})=1$.

\section{The local strong stable manifold}
\label{sec:stable_manifold}

The spectral computations of Section~\ref{sec:morse} establish that the periodic solution has a two-dimensional center-unstable spectral subspace, with the remaining spectrum strictly inside the unit disk.
While the existence of a local strong stable manifold follows from classical invariant manifold theory, the connecting orbit validation of Section~\ref{sec:connection} requires quantitative bounds on this manifold and its derivative.
Our strategy is to construct coordinates in which the strong stable manifold is well approximated by the zero graph, rather than to compute a higher-order approximation of the manifold.

Using a graph transform as in~\cite{delaLlaveMirelesJames2016}, we first establish a quantitative strong stable manifold theorem allowing center directions.
We then construct coordinates adapted to the spectral information obtained in Section~\ref{sec:morse} and use the estimates of Section~\ref{sec:enclosure} to obtain computable bounds for the hypotheses of the theorem for the composition map $\cK_{\tb}^m$.
They are verified in Section~\ref{sec:sm_verification}.

\subsection{Strong stable manifold theorem}
\label{sec:sm_abstract}

Let $X_{\rm s}$ be a real Banach space and $n_{\rm c}\ge1$, and fix a norm $\|\cdot\|$ on $X_{\rm c}\bydef\R^{n_{\rm c}}$.
We set $X_{\rm cs}\bydef X_{\rm c}\times X_{\rm s}$, with the norm
\begin{equation*}
\|(c,s)\|_{X_{\rm cs}}\bydef\|c\|+\|s\|_{X_{\rm s}}.
\end{equation*}
Here $c$ and $s$ denote the center-unstable and stable coordinates, respectively.
Fix $\varrho>0$ and suppose that $\cF$ is a $C^2$ map defined on a neighborhood of the closed ball $B_{X_{\rm cs}}(0,\varrho)$, with bounded second derivative on this ball, and of the form
\begin{equation}\label{eq:sm_block}
\cF(c,s)=
\begin{pmatrix}
\Lambda c+E_{\rm c}s+H_{\rm c}(c,s)\\
As+H_{\rm s}(c,s)
\end{pmatrix},
\end{equation}
where $\Lambda:\R^{n_{\rm c}}\to\R^{n_{\rm c}}$ is invertible, $E_{\rm c}:X_{\rm s}\to\R^{n_{\rm c}}$ and $A:X_{\rm s}\to X_{\rm s}$ are bounded, and
\begin{equation}\label{eq:sm_linear}
\|\Lambda^{-1}\|_{\mathscr B(\R^{n_{\rm c}})}\le1,\qquad
\|A\|_{\mathscr B(X_{\rm s})}\le\alpha<1,\qquad
\|E_{\rm c}\|_{\mathscr B(X_{\rm s},\R^{n_{\rm c}})}\le\epsilon_{\rm c}.
\end{equation}
Suppose that
\begin{equation}\label{eq:sm_vanishing}
H_{\rm c}(0)=H_{\rm s}(0)=0,\qquad
DH_{\rm c}(0)=DH_{\rm s}(0)=0,
\end{equation}
and that
\begin{equation}\label{eq:sm_nonlinear}
\sup_{z\in B_{X_{\rm cs}}(0,\varrho)}\|DH_\bullet(z)\|_{\mathscr B(X_{\rm cs},X_\bullet)}
\le\widehat C_\bullet,\qquad \bullet\in\{{\rm c},{\rm s}\}.
\end{equation}
The boundedness of the second derivative is used only in the regularity argument below.
No explicit bound on it is required.

We seek a local forward invariant graph
\begin{equation*}
W\bydef\{(\omega(s),s):s\in B_R\},
\qquad
B_R\bydef B_{X_{\rm s}}(0,R),
\end{equation*}
with $\omega(0)=0$.
Defining
\begin{equation}\label{eq:sm_Gamma}
\Gamma_\omega(s)\bydef As+H_{\rm s}(\omega(s),s),
\end{equation}
and assuming that the graph is contained in the domain of $\cF$ and that $\Gamma_\omega(B_R)\subset B_R$, forward invariance is equivalent to the fixed point equation $\omega=\Phi[\omega]$, where
\begin{equation}\label{eq:sm_graph_transform}
\Phi[\omega](s)\bydef
\Lambda^{-1}\big[
\omega(\Gamma_\omega(s))-E_{\rm c}s-H_{\rm c}(\omega(s),s)
\big].
\end{equation}
For continuous $\omega:B_R\to\R^{n_{\rm c}}$ with $\omega(0)=0$, define
\begin{equation*}
\|\omega\|_{\cW_R}\bydef
\sup_{0<\|s\|_{X_{\rm s}}\le R}
\frac{\|\omega(s)\|}{\|s\|_{X_{\rm s}}},
\end{equation*}
and consider the spaces
\begin{equation*}
\cW_R\bydef
\left\{
\omega\in C(B_R,\R^{n_{\rm c}}):
\omega(0)=0,\ \|\omega\|_{\cW_R}<\infty
\right\},
\end{equation*}
\begin{equation*}
\cW_{R,\vartheta}\bydef
\left\{
\omega\in\cW_R:\Lip(\omega)\le\vartheta
\right\}.
\end{equation*}
The space $\cW_R$ is complete in $\|\cdot\|_{\cW_R}$, and the Lipschitz bound passes to the limit, so $\cW_{R,\vartheta}$ is closed.

For $\omega\in\cW_{R,\vartheta}$ we have
\begin{equation}\label{eq:sm_graph_lip}
\|(\omega(s_1),s_1)-(\omega(s_2),s_2)\|_{X_{\rm cs}}
\le(\vartheta+1)\|s_1-s_2\|_{X_{\rm s}}.
\end{equation}
In particular, the graph is contained in $B_{X_{\rm cs}}(0,\varrho)$ provided that
\begin{equation}\label{eq:sm_radius}
(\vartheta+1)R<\varrho.
\end{equation}

\begin{lemma}[Composition bounds]\label{lem:sm_composition}
Suppose that~\eqref{eq:sm_radius} holds and that
\begin{equation*}
q\bydef\alpha+\widehat C_{\rm s}(\vartheta+1)<1.
\end{equation*}
Then, for every $\omega\in\cW_{R,\vartheta}$,
\begin{equation*}
\Gamma_\omega(B_R)\subset B_R,\qquad
\|\Gamma_\omega(s)\|_{X_{\rm s}}\le q\|s\|_{X_{\rm s}},
\qquad
\Lip(\Gamma_\omega)\le q.
\end{equation*}
Moreover, for $u\in\cW_R$,
\begin{equation*}
\|u\circ\Gamma_\omega\|_{\cW_R}\le q\|u\|_{\cW_R},
\end{equation*}
and, for $\omega_1,\omega_2,u\in\cW_{R,\vartheta}$,
\begin{equation*}
\|u\circ\Gamma_{\omega_1}-u\circ\Gamma_{\omega_2}\|_{\cW_R}
\le\vartheta\widehat C_{\rm s}\|\omega_1-\omega_2\|_{\cW_R}.
\end{equation*}
\end{lemma}

\begin{proof}
By the mean value inequality and~\eqref{eq:sm_graph_lip},
\begin{equation*}
\Lip(\Gamma_\omega)
\le\|A\|_{\mathscr B(X_{\rm s})}+\widehat C_{\rm s}(\vartheta+1)\le q.
\end{equation*}
Since $\Gamma_\omega(0)=0$, this gives the first assertions.
The first composition estimate follows from
\begin{equation*}
\|u(\Gamma_\omega(s))\|
\le\|u\|_{\cW_R}\|\Gamma_\omega(s)\|_{X_{\rm s}}
\le q\|u\|_{\cW_R}\|s\|_{X_{\rm s}}.
\end{equation*}
Similarly, by the Lipschitz bound on $u$ and the mean value inequality applied to $H_{\rm s}$,
\begin{equation*}
\|u(\Gamma_{\omega_1}(s))-u(\Gamma_{\omega_2}(s))\|
\le\vartheta\widehat C_{\rm s}
\|\omega_1(s)-\omega_2(s)\|.
\end{equation*}
Dividing by $\|s\|_{X_{\rm s}}$ and taking the supremum gives the remaining estimate.
\end{proof}

\begin{theorem}[Local strong stable manifold]\label{thm:sm}
Let $\cF$ satisfy the hypotheses above, and suppose that $R,\vartheta>0$ satisfy~\eqref{eq:sm_radius} and, with $q\bydef\alpha+\widehat C_{\rm s}(\vartheta+1)$,
\begin{align}
\vartheta q+\epsilon_{\rm c}+\widehat C_{\rm c}(\vartheta+1)
&\le\vartheta,
\label{eq:sm_cond_selfmap}\\
q+\vartheta\widehat C_{\rm s}+\widehat C_{\rm c}&<1.
\label{eq:sm_cond_contraction}
\end{align}
Then $\Phi$ has a unique fixed point $\widehat\omega\in\cW_{R,\vartheta}$.
Its graph
\begin{equation*}
W^{\rm s}_{\rm loc}=
\{(\widehat\omega(s),s):s\in B_R\}
\end{equation*}
is forward invariant and satisfies
\begin{equation}\label{eq:sm_decay}
\|\cF^n(\widehat\omega(s),s)\|_{X_{\rm cs}}
\le(\vartheta+1)q^n\|s\|_{X_{\rm s}},
\qquad s\in B_R,\quad n\ge0.
\end{equation}
Moreover, $\widehat\omega$ is $C^{1,1}$ on the interior of $B_R$, with
\begin{equation}\label{eq:sm_graph_bounds}
\|\widehat\omega(s)\|\le\vartheta\|s\|_{X_{\rm s}},
\qquad
\|D\widehat\omega(s)\|_{\mathscr B(X_{\rm s},\R^{n_{\rm c}})}\le\vartheta,
\qquad \|s\|_{X_{\rm s}}<R.
\end{equation}
The tangent space of $W^{\rm s}_{\rm loc}$ at the origin is the stable spectral subspace of $D\cF(0)$.
\end{theorem}

\begin{proof}
\emph{Existence and invariance.}
Let $\kappa\bydef q+\vartheta\widehat C_{\rm s}+\widehat C_{\rm c}$, so that $q\le\kappa<1$ by~\eqref{eq:sm_cond_contraction}.
By Lemma~\ref{lem:sm_composition}, $\Phi[\omega]$ is well defined for $\omega\in\cW_{R,\vartheta}$.
Moreover, $\Phi[\omega](0)=0$ and
\begin{equation*}
\Lip(\Phi[\omega])
\le\vartheta q+\epsilon_{\rm c}+\widehat C_{\rm c}(\vartheta+1)
\le\vartheta
\end{equation*}
by~\eqref{eq:sm_cond_selfmap}.
Hence $\Phi$ maps $\cW_{R,\vartheta}$ into itself.
Adding and subtracting $\omega_2\circ\Gamma_{\omega_1}$ and using Lemma~\ref{lem:sm_composition}, we obtain
\begin{equation*}
\|\omega_1\circ\Gamma_{\omega_1}
-\omega_2\circ\Gamma_{\omega_2}\|_{\cW_R}
\le(q+\vartheta\widehat C_{\rm s})\|\omega_1-\omega_2\|_{\cW_R}.
\end{equation*}
Similarly, by the mean value inequality,
\begin{equation*}
\|H_{\rm c}(\omega_1(\cdot),\cdot)
-H_{\rm c}(\omega_2(\cdot),\cdot)\|_{\cW_R}
\le\widehat C_{\rm c}\|\omega_1-\omega_2\|_{\cW_R}.
\end{equation*}
It follows that
\begin{equation*}
\|\Phi[\omega_1]-\Phi[\omega_2]\|_{\cW_R}
\le\kappa\|\omega_1-\omega_2\|_{\cW_R}.
\end{equation*}
The Banach fixed point theorem gives a unique fixed point $\widehat\omega\in\cW_{R,\vartheta}$.
The invariance equation
\begin{equation*}
\cF(\widehat\omega(s),s)=
\big(\widehat\omega(\Gamma_{\widehat\omega}(s)),
\Gamma_{\widehat\omega}(s)\big)
\end{equation*}
gives forward invariance of the graph, and~\eqref{eq:sm_decay} follows from $\|\Gamma_{\widehat\omega}^{\,n}(s)\|_{X_{\rm s}} \le q^n\|s\|_{X_{\rm s}}$.

\medskip
\noindent
\emph{Regularity.}
Consider the sequence $\omega_0\bydef0$, $\omega_{n+1}\bydef\Phi[\omega_n]$, which converges to $\widehat\omega$ in $\|\cdot\|_{\cW_R}$ and hence uniformly.
Each $\omega_n$ is $C^2$ on the interior of $B_R$, since $\Gamma_{\omega_n}(B_R)$ is contained in the interior of $B_R$.
Moreover, $\|D\omega_n\|_{\mathscr B(X_{\rm s},\R^{n_{\rm c}})}\le\vartheta$ for every $n$.

To establish uniform boundedness of the second derivatives, let $M_{\rm c}$ and $M_{\rm s}$ be finite upper bounds on the norms of $D^2H_{\rm c}$ and $D^2H_{\rm s}$, respectively, on $B_{X_{\rm cs}}(0,\varrho)$.
For a $C^2$ graph $\omega\in\cW_{R,\vartheta}$ with bounded second derivative, the chain rule gives
\begin{equation*}
\|D\Gamma_\omega\|\le q,\qquad
\|D^2\Gamma_\omega\|
\le M_{\rm s}(\vartheta+1)^2+\widehat C_{\rm s}\|D^2\omega\|.
\end{equation*}
Differentiating~\eqref{eq:sm_graph_transform} twice gives
\begin{equation*}
\begin{split}
\|D^2\Phi[\omega]\|\le{}&
(q^2+\vartheta\widehat C_{\rm s}+\widehat C_{\rm c})
\|D^2\omega\|+(\vartheta M_{\rm s}+M_{\rm c})(\vartheta+1)^2.
\end{split}
\end{equation*}
Since $q^2+\vartheta\widehat C_{\rm s}+\widehat C_{\rm c}\le\kappa<1$, it follows by induction that the sequence $\|D^2\omega_n\|$ is uniformly bounded.
Denote a common upper bound by $M$.

Fix $r<R$ and $0<h_0<R-r$.
For $\|s\|_{X_{\rm s}}\le r$ and $\|h\|_{X_{\rm s}}=1$, Taylor's formula gives
\begin{equation*}
\|[D\omega_n(s)-D\omega_k(s)]h\|
\le\frac{2}{h_0}\|\omega_n-\omega_k\|_{C^0}
+Mh_0.
\end{equation*}
Since $\omega_n$ converges uniformly, choosing $h_0$ sufficiently small and then taking $n,k$ sufficiently large shows that $D\omega_n$ converges uniformly on every smaller ball.
Consequently, $\widehat\omega$ is $C^1$ on the interior of $B_R$, and the uniform derivative bounds imply
\begin{equation*}
\|D\widehat\omega\|_{\mathscr B(X_{\rm s},\R^{n_{\rm c}})}\le\vartheta,\qquad
\Lip(D\widehat\omega)\le M.
\end{equation*}
Together with $\widehat\omega(0)=0$, this establishes~\eqref{eq:sm_graph_bounds} and the asserted $C^{1,1}$ regularity.
The value of $M$ need not be computed.

\medskip
\noindent
\emph{Tangency.}
Let $\Omega_0\bydef D\widehat\omega(0)$.
Differentiating the invariance equation at the origin and using~\eqref{eq:sm_vanishing} gives
\begin{equation}\label{eq:sm_tangent}
\Omega_0A=\Lambda\Omega_0+E_{\rm c}.
\end{equation}
The bounded linear transformation $S(c,s)\bydef(c+\Omega_0s,s)$ therefore satisfies
\begin{equation*}
S^{-1}D\cF(0)S=
\begin{pmatrix}
\Lambda&0\\
0&A
\end{pmatrix}.
\end{equation*}
Since $\|\Lambda^{-1}\|_{\mathscr B(\R^{n_{\rm c}})}\le1$ and $\|A\|_{\mathscr B(X_{\rm s})}<1$, the stable spectral subspace of $D\cF(0)$ is
\begin{equation*}
S(\{0\}\times X_{\rm s})
=\{(\Omega_0s,s):s\in X_{\rm s}\},
\end{equation*}
which is precisely the tangent space of $W^{\rm s}_{\rm loc}$ at the origin.
\end{proof}

\begin{remark}[The conditions of Theorem~\ref{thm:sm}]\label{rem:sm_single}
Substituting $q$, the conditions~\eqref{eq:sm_cond_selfmap} and~\eqref{eq:sm_cond_contraction} read
\begin{equation*}
\widehat C_{\rm s}\vartheta^2-\big(1-\alpha-\widehat C_{\rm s}-\widehat C_{\rm c}\big)\vartheta+\epsilon_{\rm c}+\widehat C_{\rm c}\le0,
\qquad
\vartheta<\frac{1-\alpha-\widehat C_{\rm s}-\widehat C_{\rm c}}{2\widehat C_{\rm s}}.
\end{equation*}
The bound on the right is the midpoint of the two roots of the quadratic polynomial on the left.
Hence there is $\vartheta>0$ satisfying both conditions if and only if the roots are real and distinct, that is,
\begin{equation}\label{eq:sm_cond_single}
1-\alpha-\widehat C_{\rm s}-\widehat C_{\rm c}>2\sqrt{\widehat C_{\rm s}\big(\epsilon_{\rm c}+\widehat C_{\rm c}\big)},
\end{equation}
and then every $\vartheta$ between the smallest root and the midpoint is admissible.
\end{remark}

\begin{remark}[Strong stable manifold]\label{rem:strong}
In the presence of center directions, the set of points converging to the origin can be larger than $W^{\rm s}_{\rm loc}$.
The graph constructed above is characterized locally by exponential convergence at an appropriate rate.

Introduce the normal coordinate $d\bydef c-\widehat\omega(s)$ and set
\begin{equation*}
q_*\bydef1-\widehat C_{\rm c}-\vartheta\widehat C_{\rm s}.
\end{equation*}
By~\eqref{eq:sm_cond_contraction}, $q<q_*\le1$.
For an orbit $(c_n,s_n)$ remaining in $B_{X_{\rm cs}}(0,\varrho)$, with $s_n\in B_R$ for all $n$, invariance of the graph gives
\begin{equation*}
\begin{split}
d_{n+1}-\Lambda d_n={}&
H_{\rm c}(c_n,s_n)-H_{\rm c}(\widehat\omega(s_n),s_n)+\widehat\omega(\Gamma_{\widehat\omega}(s_n))
-\widehat\omega(s_{n+1}).
\end{split}
\end{equation*}
Hence
\begin{equation*}
\|d_{n+1}-\Lambda d_n\|
\le(\widehat C_{\rm c}+\vartheta\widehat C_{\rm s})\|d_n\|,
\end{equation*}
and, since $\|\Lambda^{-1}\|_{\mathscr B(\R^{n_{\rm c}})}\le1$, we have
\begin{equation*}
\|d_{n+1}\|\ge q_*\|d_n\|.
\end{equation*}
Consequently, if $\|(c_n,s_n)\|_{X_{\rm cs}}=O(\gamma^n)$ for some $0<\gamma<q_*$, then $d_0=0$ and the orbit lies on the graph.
\end{remark}

\begin{remark}[Exact center-unstable coordinates]
\label{rem:approx}
The hypotheses~\eqref{eq:sm_block} and~\eqref{eq:sm_vanishing} require that $D\cF(0)$ be exactly block upper triangular, so that the $c$-coordinates span an invariant center-unstable subspace.
The complementary coordinate space need not be invariant: the coupling into the center-unstable equation is accounted for by the block $E_{\rm c}$.
Thus we use exact center-unstable eigenvectors, known through rigorous enclosures, while the remaining coordinates can be chosen for numerical convenience.
In particular, using numerical approximations of stable eigenvectors can help reduce the norms of $A$ and $E_{\rm c}$.
\end{remark}

\subsection{Spectral setting for the composition map}
\label{sec:sm_spectral}

Let $(\tb,\tphi)$ be the zero of the periodic orbit problem whose existence is established in Section~\ref{sec:po_verification}.
Throughout the remainder of this section, we work with the composition map $\cK_{\tb}^m$, which fixes $\tphi$, and its derivative $T$ at $\tphi$, recall~\eqref{eq:T}.

By compactness of $T$, the Riesz projections associated with the spectral values inside and outside the open unit disk give the invariant splitting
\begin{equation*}
\ell^1_\nu=E^{\rm cu}\oplus E^{\rm s},
\end{equation*}
where $E^{\rm cu}$ is finite dimensional.
For $r(T|_{E^{\rm s}})<\alpha<1$, the equivalent norm
\begin{equation*}
\|s\|_*\bydef\sup_{n\ge0}\alpha^{-n}\|T^ns\|_\nu
\end{equation*}
satisfies $\|Ts\|_*\le\alpha\|s\|_*$.
Similarly, when the eigenvalues of modulus one are semisimple, a norm on $E^{\rm cu}$ can be chosen so that $\|(T|_{E^{\rm cu}})^{-1}\|\le1$.
In these exact spectral coordinates the composition map has the form~\eqref{eq:sm_block}, with $E_{\rm c}=0$.
Thus Theorem~\ref{thm:sm} recovers the classical qualitative existence result for strong stable manifolds in this setting.

\begin{corollary}[Qualitative strong stable manifold]\label{cor:sm_qualitative}
Suppose that $(\tb,\tphi)$ represents a positive periodic solution of Equation~\eqref{eq:mg}, that $\cK_{\tb}^m$ is $C^2$ on a neighborhood of $\tphi$ in $\ell^1_\nu$, and that the Floquet multiplier $1$ is semisimple and is the only multiplier on the unit circle.
Then $\cK_{\tb}^m$ has a local $C^{1,1}$ strong stable manifold at $\tphi$, tangent to the stable spectral subspace of $T$.
\end{corollary}

\begin{proof}
In the spectral coordinates described above, we have $\epsilon_{\rm c}=0$ and $\alpha<1$.
Fixing $\vartheta>0$ and taking $\varrho$ sufficiently small, the constants $\widehat C_{\rm c}$ and $\widehat C_{\rm s}$ can be made arbitrarily small, while the second derivative is bounded by continuity at the origin.
Thus~\eqref{eq:sm_cond_selfmap} and~\eqref{eq:sm_cond_contraction} hold.
Choosing $R>0$ satisfying~\eqref{eq:sm_radius}, we apply Theorem~\ref{thm:sm}.
\end{proof}

In our application, $E^{\rm cu}$ is two dimensional by Section~\ref{sec:morse}, and rigorous enclosures of its two eigenvectors are available.
The issue is to replace the qualitative spectral coordinates and equivalent norm by computable ones, and to obtain explicit constants in the hypotheses of Theorem~\ref{thm:sm}.

\subsection{Computable coordinates}
\label{sec:sm_coordinates}

We apply Theorem~\ref{thm:sm} with $n_{\rm c}=2$ to the map $\cK_{\tb}^m$ near $\tphi$, in coordinates obtained from the basis $V$ of Section~\ref{sec:morse_gersh}.
Recall that the first two columns of $V$ are the approximate eigenvectors $\bar v_{\rm u}$ and $\bar v_{\rm trv}$.
Let $\tilde v_{\rm u}$ be the unstable eigenvector of Section~\ref{sec:morse_eigenpair}, and let $\tilde v_{\rm trv}$ be a multiple of the eigenvector $\xi_1$ of the trivial multiplier given by Lemma~\ref{lem:trivial_multiplier}.

Let $U$ be the operator obtained from $V$ by replacing its first two columns by the exact eigenvectors,
\begin{equation}\label{eq:sm_U}
V=
\Big(\,
\bar v_{\rm u}\ \ \ \bar v_{\rm trv}
\ \Big|\
Ve_2\ \ \ Ve_3\ \ \cdots
\,\Big),
\qquad
U\bydef
\Big(\,
\tilde v_{\rm u}\ \ \ \tilde v_{\rm trv}
\ \Big|\
Ve_2\ \ \ Ve_3\ \ \cdots
\,\Big).
\end{equation}
Since $\|e_0\|_\nu=1$ and $\|e_1\|_\nu=2\nu$,
\begin{equation}\label{eq:sm_eta}
\|U-V\|_{\mathscr B(\ell^1_\nu)}\le\epsilon^U\bydef\max\Big\{\|\tilde v_{\rm u}-\bar v_{\rm u}\|_\nu,\ \frac{\|\tilde v_{\rm trv}-\bar v_{\rm trv}\|_\nu}{2\nu}\Big\},
\end{equation}
where $\|\tilde v_{\rm u}-\bar v_{\rm u}\|_\nu\le r_{\rm u}$ by~\eqref{eq:eigenpair_enclosure}, and $\xi_1$ is enclosed by~\eqref{eq:neutral_vectors_explicit}.
If $\|V^{-1}\|_{\mathscr B(\ell^1_\nu)}\,\epsilon^U<1$, then, using the Neumann series, $U=V\big(I+V^{-1}(U-V)\big)$ is an isomorphism of $\ell^1_\nu$ and
\begin{equation}\label{eq:sm_U_inverse}
U^{-1}=(I+\mathcal N)V^{-1},
\qquad
\|\mathcal N\|_{\mathscr B(\ell^1_\nu)}\le\frac{\|V^{-1}\|_{\mathscr B(\ell^1_\nu)}\,\epsilon^U}{1-\|V^{-1}\|_{\mathscr B(\ell^1_\nu)}\,\epsilon^U},
\qquad
\|U\|_{\mathscr B(\ell^1_\nu)}\le\|V\|_{\mathscr B(\ell^1_\nu)}+\epsilon^U.
\end{equation}
The coordinates are $y=U^{-1}(\phi-\tphi)\in\ell^1_\nu$, with the norm of $\ell^1_\nu$.
We split them into the center-unstable coordinates $c\bydef\Pi_{\rm c}y$ and the remaining coordinates $s\bydef\Pi_{\rm s}y$, where
\begin{equation}
\Pi_{\rm c}\bydef\Pile{1},
\qquad
\Pi_{\rm s}\bydef\Pigt{1},
\qquad
\|c\|\bydef|y_0|+2\nu|y_1|,
\qquad
\|s\|_{X_{\rm s}}\bydef\sum_{k\ge2}2\nu^k|y_k|.
\end{equation}
Thus, in the notation of Section~\ref{sec:sm_abstract}, $X_{\rm cs}=\ell^1_\nu$, $X_{\rm s}=\Pi_{\rm s}\ell^1_\nu$ and $\|y\|_{X_{\rm cs}}=\|c\|+\|s\|_{X_{\rm s}}=\|y\|_\nu$.

The map in these coordinates reads
\begin{equation}\label{eq:sm_adapted_map}
\cF(y)\bydef U^{-1}
\big(\cK_{\tb}^m(\tphi+Uy)-\tphi\big).
\end{equation}
By Lemma~\ref{lem:analyticity}, $\cF$ satisfies the regularity hypothesis of Theorem~\ref{thm:sm} as soon as the iterates of $\tphi+Uy$ remain in $\mathcal U_\nu$ for $\|y\|_\nu\le\varrho$.
Since $\cK_{\tb}^m(\tphi)=\tphi$, we have $\cF(0)=0$.
Since the first two columns of $U$ are exact eigenvectors of $T$,
\begin{equation*}
D\cF(0)=U^{-1}TU=
\begin{pmatrix}
\Lambda&E_{\rm c}\\
0&A
\end{pmatrix},
\qquad
\Lambda\bydef
\begin{pmatrix}
\tilde\mu_{\rm u}&0\\
0&1
\end{pmatrix},
\qquad
E_{\rm c}\bydef\Pi_{\rm c}U^{-1}TU\Pi_{\rm s},
\qquad
A\bydef\Pi_{\rm s}U^{-1}TU\Pi_{\rm s},
\end{equation*}
and $\|\Lambda^{-1}\|_{\mathscr B(\R^2)}=\max\{|\tilde\mu_{\rm u}|^{-1},1\}=1$.
Setting $H(y)\bydef\cF(y)-D\cF(0)y$, $H_{\rm c}\bydef\Pi_{\rm c}H$ and $H_{\rm s}\bydef\Pi_{\rm s}H$, we obtain the form~\eqref{eq:sm_block}, with $H(0)=0$ and $DH(0)=0$.
To apply Theorem~\ref{thm:sm}, it remains to find constants such that
\begin{align}
\|A\|_{\mathscr B(X_{\rm s})}&\le\alpha,
&
\|E_{\rm c}\|_{\mathscr B(X_{\rm s},\R^2)}&\le\epsilon_{\rm c},
\label{eq:sm_computational_linear}\\
\sup_{\|y\|_\nu\le\varrho}
\|\Pi_\bullet DH(y)\|_{\mathscr B(\ell^1_\nu)}
&\le\widehat C_\bullet,
&
\bullet&\in\{{\rm c},{\rm s}\}.
\label{eq:sm_computational_DH}
\end{align}

For $\|y\|_\nu\le\varrho$, the point $(\tb,\tphi+Uy)$ lies in the ball around $(\bb,\bphi)$ of radius
\begin{equation}\label{eq:sm_enlarged_radius}
r_{\rm sm}\bydef r_{\rm po}+\big(\|V\|_{\mathscr B(\ell^1_\nu)}+\epsilon^U\big)\varrho.
\end{equation}

\begin{proposition}[Bounds for the strong stable manifold]\label{prop:sm_bounds}
Suppose that the assumptions of Lemma~\ref{lem:enclosure} hold with $r=r_{\rm sm}$, and let $\hat r_l$, $t_{1,l-1}$ and $t_{1,l-1}^V$ be the numbers of Section~\ref{sec:enclosure} for this radius.
Then~\eqref{eq:sm_computational_linear} and~\eqref{eq:sm_computational_DH} hold with
\begin{align*}
\alpha&\bydef\|\Pi_{\rm s}(\Psi-\bar\Lambda)\|_{\mathscr B(\ell^1_\nu)}+\|\mathcal N\|_{\mathscr B(\ell^1_\nu)}\,\|\Psi-\bar\Lambda\|_{\mathscr B(\ell^1_\nu)},\\
\epsilon_{\rm c}&\bydef\|\Pi_{\rm c}(\Psi-\bar\Lambda)\|_{\mathscr B(\ell^1_\nu)}+\|\mathcal N\|_{\mathscr B(\ell^1_\nu)}\,\|\Psi-\bar\Lambda\|_{\mathscr B(\ell^1_\nu)},\\
\widehat C_\bullet&\bydef2\sum_{l=1}^m\Big(\|\Pi_\bullet V^{-1}\bar T_m\cdots\bar T_{l+1}\|_{\mathscr B(\ell^1_\nu)}+\|\mathcal N\|_{\mathscr B(\ell^1_\nu)}\,\|V^{-1}\bar T_m\cdots\bar T_{l+1}\|_{\mathscr B(\ell^1_\nu)}\Big)\,\epsilon^{\mathcal T_l}_{r_{\rm sm},\hat r_l}\,\big(t_{1,l-1}^V+\epsilon^U\,t_{1,l-1}\big).
\end{align*}
In practice, $\|\mathcal N\|_{\mathscr B(\ell^1_\nu)}$ is replaced by its bound~\eqref{eq:sm_U_inverse}, $\|\Psi-\bar\Lambda\|_{\mathscr B(\ell^1_\nu)}$ by its bound~\eqref{eq:morse_bound}, and $\|\Pi_\bullet(\Psi-\bar\Lambda)\|_{\mathscr B(\ell^1_\nu)}$ by the same bound with $\Pi_\bullet$ in front.
\end{proposition}

\begin{proof}
Since $U\Pi_{\rm s}=V\Pi_{\rm s}$, $U^{-1}=(I+\mathcal N)V^{-1}$ and $\bar\Lambda\Pi_{\rm s}=0$, we have
\begin{equation*}
\Pi_\bullet U^{-1}TU\Pi_{\rm s}=\Pi_\bullet(I+\mathcal N)(\Psi-\bar\Lambda)\Pi_{\rm s},
\end{equation*}
which is $E_{\rm c}$ for $\bullet={\rm c}$ and $A$ for $\bullet={\rm s}$.
Taking norms gives~\eqref{eq:sm_computational_linear}.

For the nonlinear part, we compare both derivatives to $\bar T$,
\begin{equation*}
DH(y)=U^{-1}\big(D\cK_{\tb}^m(\tphi+Uy)-\bar T\big)U-U^{-1}\big(T-\bar T\big)U.
\end{equation*}
Let $S$ be either $D\cK_{\tb}^m(\tphi+Uy)$ or $T=D\cK_{\tb}^m(\tphi)$.
Since $U^{-1}=(I+\mathcal N)V^{-1}$,
\begin{equation*}
\|\Pi_\bullet U^{-1}(S-\bar T)U\|_{\mathscr B(\ell^1_\nu)}
\le\|\Pi_\bullet V^{-1}(S-\bar T)U\|_{\mathscr B(\ell^1_\nu)}+\|\mathcal N\|_{\mathscr B(\ell^1_\nu)}\,\|V^{-1}(S-\bar T)U\|_{\mathscr B(\ell^1_\nu)}.
\end{equation*}
Both points $\tphi+Uy$ and $\tphi$ lie in the ball of radius $r_{\rm sm}$, so that the two norms on the right are bounded by~\eqref{eq:po_blocks} with $B=U$, and with $C=\Pi_\bullet V^{-1}$ and $C=V^{-1}$, respectively.
Writing $U=V+(U-V)$ in~\eqref{eq:t_recursion}, with $\|U-V\|_{\mathscr B(\ell^1_\nu)}\le\epsilon^U$, gives $t_{1,l-1}^U\le t_{1,l-1}^V+\epsilon^U\,t_{1,l-1}$.
Adding the bounds for the two choices of $S$ gives~\eqref{eq:sm_computational_DH}.
\end{proof}

With these constants, Theorem~\ref{thm:sm} applies as soon as the inequality~\eqref{eq:sm_cond_single} of Remark~\ref{rem:sm_single} holds.
The numerical values are reported in Section~\ref{sec:proof}.

\section{Transverse homoclinic connections}
\label{sec:connection}

In this section, we set up the proof of a transverse homoclinic orbit to the periodic solution studied in Sections~\ref{sec:periodic_orbit} and~\ref{sec:morse}.
Such an orbit leaves the periodic solution along its one-dimensional unstable manifold and returns to it along its strong stable manifold.
We describe the local unstable manifold by a parameterization $P$, and we follow the orbit with compositions of the step map until it reaches a neighborhood of the periodic solution.
There we require it to lie on the strong stable graph of Section~\ref{sec:stable_manifold}.
This zero-finding problem is the one computed numerically in~\cite{HenotLessardMirelesJames2023}, adapted to the step map, with the quantitative strong stable graph as terminal condition.

Although the strong stable manifold is approximated numerically by the zero graph, the problem is formulated with the exact invariant graph.
This is what allows us, in Section~\ref{sec:co_transversality}, to deduce the transversality of the intersection, modulo the flow direction, from the non-degeneracy of a zero.
In Section~\ref{sec:co_NK}, the Newton--Kantorovich theorem reduces the validation of a non-degenerate zero to finitely many computations, which are carried out in Section~\ref{sec:connection_verification}.
The departing and receiving periodic solutions are also identified there, up to time translation.
These results provide the input for the proof of chaos in Section~\ref{sec:chaos}.

\subsection{The connecting orbit problem}
\label{sec:co_problem}

Let $(\tb,\tphi)$ be the zero of the periodic orbit problem, whose existence is established in Section~\ref{sec:po_verification}.
By Section~\ref{sec:morse}, it has a single unstable multiplier $\tilde\mu_{\rm u}$, the trivial multiplier is algebraically simple, and all the other multipliers lie strictly inside the unit disk.
Following~\cite{HenotLessardMirelesJames2023}, we fix the receiving side of the connection, and solve simultaneously for the departing periodic solution, its unstable manifold and the connecting trajectory.

For the departing side, we use the parameterization method for delay maps of Section~4 of~\cite{HenotLessardMirelesJames2023}, see also~\cite{CabreFontichdelaLlave2003a,CabreFontichdelaLlave2003b,CabreFontichdelaLlave2005}.
We look for
\begin{equation*}
P(\eta)=\sum_{k\ge0}p_k\eta^k,
\qquad p_k\in\ell^1_\nu,
\end{equation*}
satisfying the invariance equation
\begin{equation}\label{eq:co_invariance}
P(\eta)=\cK_b^m(P(\eta/\mu)),
\qquad |\mu|>1.
\end{equation}
At orders zero and one in $\eta$, this equation reads
\begin{equation*}
\cK_b^m(p_0)=p_0,\qquad
D\cK_b^m(p_0)p_1=\mu p_1,
\end{equation*}
so that $p_0$ is a fixed point of $\cK_b^m$ and $(\mu,p_1)$ is an eigenpair, which we normalize by $\ell_{\rm co}(p_1)=1$ for a bounded linear functional $\ell_{\rm co}:\ell^1_\nu\to\R$.
For $\sigma$ in the domain of $P$, the sequence $\big(P(\mu^{-n}\sigma)\big)_{n\ge0}$ is a backward trajectory of $\cK_b^m$ converging exponentially to $p_0$.
Thus the image of $P$ is the local strong unstable manifold of $p_0$, which is one-dimensional.
Moreover, the non-resonance condition of the parameterization method holds since $\tilde\mu_{\rm u}$ is the only multiplier outside the unit disk, so that $\tilde\mu_{\rm u}^k$ is not a multiplier for $k\ge2$.

We take $P$ in the Taylor-Chebyshev space
\begin{equation*}
\ell^1(\ell^1_\nu)\bydef
\Big\{
P=(p_k)_{k\ge0}:
\|P\|_{\ell^1(\ell^1_\nu)}\bydef
\sum_{k\ge0}\|p_k\|_\nu<\infty
\Big\},
\end{equation*}
identifying its elements with the functions they define for $|\eta|\le1$.

\begin{remark}
The normalization of the eigenvector $p_1$ scales the domain of $P$, hence the radius of convergence of the Taylor series can always be made to be $1$ and no weight is needed in the Taylor variable.
\end{remark}

This space is a Banach algebra, and the argument of Lemma~\ref{lem:analyticity} applies to it, with $\mathbb E_\nu$ replaced by the product of the closed unit disk and $\mathbb E_\nu$.
As for the family of periodic solutions in Section~\ref{sec:periodic_orbit}, the estimates of Section~\ref{sec:enclosure} extend to this setting by replacing the norm of $\ell^1_\nu$ by that of $\ell^1(\ell^1_\nu)$, see Remark~\ref{rem:validated_DFT}.

For the receiving side, let $U$ and $\widehat\omega:B_R\to\R^2$ be the coordinates and the strong stable graph of Section~\ref{sec:stable_manifold}.
In the Chebyshev coordinates, the strong stable manifold of $\tphi$ is
\begin{equation*}
W^{\rm ss}_{\rm loc}(\tphi)\bydef\big\{\tphi+U(\widehat\omega(s),s):s\in B_R\big\}.
\end{equation*}
Since it has codimension two, two scalars are left free on the departing side: the unstable coordinate $\sigma$ of the point of departure $P(\sigma)$, and the anchor value $\delta$ of the departing periodic solution $p_0$.

The connecting trajectory is represented by $n_{\rm co}\ge1$ functions $z_1,\ldots,z_{n_{\rm co}}$, where $z_1$ is the image of $P(\sigma)$ under $\cK_b^m$, and each of the others is the image of the previous one.
The last one is mapped onto the strong stable manifold by $m-1$ further steps of the step map.
Consider the unknown
\begin{equation*}
x\bydef
(b,\mu,\delta,\sigma,P,z_1,\ldots,z_{n_{\rm co}})
\end{equation*}
and the zero-finding problem
\begin{equation}\label{eq:F_connection}
\mathbf F_{\rm co}(x)\bydef
\begin{pmatrix}
\ell_{\rm po}(P(0))-\delta\\
\ell_{\rm co}(\partial_\eta P(0))-1\\
\Pi_{\rm c} y-\widehat\omega(\Pi_{\rm s} y)\\
P-\cK_b^m(P\circ\mu^{-1})\\
z_1-\cK_b^m(P(\sigma))\\
z_2-\cK_b^m(z_1)\\
\vdots\\
z_{n_{\rm co}}-\cK_b^m(z_{n_{\rm co}-1})
\end{pmatrix},
\qquad
y\bydef U^{-1}
\big(\cK_b^{m-1}(z_{n_{\rm co}})-\tphi\big),
\end{equation}
where $P\circ\mu^{-1}$ denotes the function $\eta\mapsto P(\eta/\mu)$.
The equations are, in order:
\begin{itemize}
\item the phase condition of the departing periodic solution, with the functional $\ell_{\rm po}$ of the periodic orbit problem~\eqref{eq:F_po};
\item the normalization of the unstable eigenvector;
\item the terminal condition: the last iterate $\cK_b^{m-1}(z_{n_{\rm co}})$ belongs to the exact strong stable manifold;
\item the invariance equation~\eqref{eq:co_invariance};
\item the equations of the trajectory from $P(\sigma)$ to $z_{n_{\rm co}}$.
\end{itemize}

We regard $\mathbf F_{\rm co}$ as a mapping from an open subset of the Banach space
\begin{equation}
X_{\rm co}\bydef
\R^4\times\ell^1(\ell^1_\nu)
\times(\ell^1_\nu)^{n_{\rm co}},
\qquad
\|x\|_{X_{\rm co}}\bydef
|b|+|\mu|+|\delta|+|\sigma|+\|P\|_{\ell^1(\ell^1_\nu)}
+\sum_{j=1}^{n_{\rm co}}\|z_j\|_\nu,
\end{equation}
into itself, the first three components of~\eqref{eq:F_connection} forming the four scalar components.
Its domain is the open subset of $X_{\rm co}$ on which the nonlinear compositions are analytic, $b>0$, all real functions to which the step map is applied are positive, including those along the parameterization for real $|\eta|\le1$, and
\begin{equation*}
|\mu|>1,\qquad |\sigma|<1,\qquad
\|\Pi_{\rm s} y\|_{X_{\rm s}}<R.
\end{equation*}
The evaluation $P\mapsto P(\sigma)$ and the rescaling $P\mapsto P\circ\mu^{-1}$ are analytic for $|\sigma|<1$ and $|\mu|>1$, respectively.
Together with Theorem~\ref{thm:sm}, this implies that $\mathbf F_{\rm co}$ is $C^1$ on its domain.

A zero of $\mathbf F_{\rm co}$ gives a fixed point $P(0)$ of $\cK_b^m$ at the parameter $b$, and a trajectory from its unstable manifold to the strong stable manifold of $\tphi$.
It does not by itself establish that $b=\tb$, nor that $P(0)$ and $\tphi$ represent the same periodic solution up to time translation.
This is verified in Section~\ref{sec:po_identification}.

\subsection{Non-degeneracy and transversality}
\label{sec:co_transversality}

We adapt Theorem~5.2 of~\cite{HenotLessardMirelesJames2023}, where transversality follows from the injectivity of the derivative: a tangent vector common to the two manifolds gives an element of its kernel.
One point is specific to the present setting.
The strong stable manifold has codimension two, so that a complement of its tangent space contains the direction of time translation.
The corresponding element of the kernel is the time translation of the unstable parameterization, and we must show that it belongs to the Taylor-Chebyshev space, since differentiation is unbounded there.

Recall the dot of~\eqref{eq:dot}, for which $\dot{\tphi}_j=\xi_j$ by Lemma~\ref{lem:trivial_multiplier}, with $\tphi_j=\cK_{\tb}^{j-1}(\tphi)$.
For the unstable parameterization $P(\eta)=\sum_{k\ge0}p_k\eta^k$, we distinguish
\begin{equation*}
\dot P(\eta)=\sum_{k\ge0}\dot p_k\eta^k,
\qquad
\eta\partial_\eta P(\eta)=\sum_{k\ge1}kp_k\eta^k,
\end{equation*}
which are the derivatives of $P$ in the direction of time translation and, up to the factor $\eta$, along the unstable manifold.

\begin{lemma}[Linearized invariance]\label{lem:infinitesimal_phase}
Suppose that $P\in\ell^1(\ell^1_\nu)$ satisfies
\begin{equation*}
P=\cK_{\tb}^m(P\circ\mu^{-1}),\qquad |\mu|>1,
\end{equation*}
with the nonlinear compositions analytic in $\ell^1(\ell^1_\nu)$ and positive real functions.
Suppose also that $P(0)$ represents a nonconstant periodic solution and $\partial_\eta P(0)\ne0$.
Then $\dot P$ and $\eta\partial_\eta P$ are nonzero elements of $\ell^1(\ell^1_\nu)$, and each of them is a solution $G$ of the linearized invariance equation
\begin{equation}\label{eq:linearized_invariance}
G(\eta)=D\cK_{\tb}^m(P(\eta/\mu))G(\eta/\mu).
\end{equation}
\end{lemma}

\begin{proof}
By the invariance equation, $P(\eta)=\cK_{\tb}\big(\cK_{\tb}^{m-1}(P(\eta/\mu))\big)$.
Differentiating~\eqref{eq:K} with respect to $t$ gives
\begin{equation*}
\dot P(\eta)=\frac{\tau}{2}\Big[\tb g\big(\varsigma\cK_{\tb}^{m-1}(P(\eta/\mu))\big)\varsigma^{-1}-aP(\eta)\Big],
\end{equation*}
which belongs to $\ell^1(\ell^1_\nu)$ by the hypotheses on the nonlinear compositions.

The function $\eta\mapsto(\eta/\mu)\partial_\eta P(\eta/\mu)$ belongs to $\ell^1(\ell^1_\nu)$ since $\sup_{k\ge0}k|\mu|^{-k}<\infty$.
Differentiating the invariance equation with respect to $\eta$ and multiplying by $\eta$ gives
\begin{equation*}
\eta\partial_\eta P(\eta)=D\cK_{\tb}^m(P(\eta/\mu))\,(\eta/\mu)\partial_\eta P(\eta/\mu).
\end{equation*}
The right-hand side belongs to $\ell^1(\ell^1_\nu)$ by analyticity of the lifted composition operator.
Equality of Taylor coefficients establishes that $\eta\partial_\eta P\in\ell^1(\ell^1_\nu)$ and that it satisfies~\eqref{eq:linearized_invariance}.

Next, the backward trajectories provided by the invariance equation determine solutions of the DDE defined for all past times and extending through the functions $P(\eta)$.
By autonomy, time translation along these solutions commutes with the fixed-time solution operator.
Differentiating this identity in the space of continuous functions gives
\begin{equation*}
\dot P(\eta)=D\cK_{\tb}^m(P(\eta/\mu))\dot P(\eta/\mu).
\end{equation*}
The derivatives of the solution operator on the space of continuous functions and on the Chebyshev space agree on $\ell^1_\nu$.
Since both sides belong to $\ell^1(\ell^1_\nu)$, equality for real $|\eta|<1$ establishes~\eqref{eq:linearized_invariance} for $\dot P$.

Finally, both functions are nonzero: $\dot P(0)\ne0$ by the argument of Lemma~\ref{lem:trivial_multiplier}, and the first Taylor coefficient of $\eta\partial_\eta P$ is $\partial_\eta P(0)\ne0$.
\end{proof}

Suppose that $x$ is a zero of $\mathbf F_{\rm co}$ with $b=\tb$.
For $\eta$ near $\sigma$, the point $P(\eta)$ of the unstable manifold is mapped to
\begin{equation*}
\zeta(\eta)\bydef\cK_{\tb}^{m(n_{\rm co}+1)-1}(P(\eta)),
\end{equation*}
such that the last iterate of the trajectory is $\zeta(\sigma)$.
Its derivatives along the unstable manifold and along time are
\begin{equation*}
\partial_\eta\zeta(\sigma)=D\cK_{\tb}^{m(n_{\rm co}+1)-1}(P(\sigma))\partial_\eta P(\sigma)
\qquad\text{and}\qquad
\dot\zeta(\sigma).
\end{equation*}
Write $\zeta(\sigma)=\tphi+U(\widehat\omega(s_0),s_0)$ with $s_0\in B_R$.
The tangent space of the strong stable manifold at $\zeta(\sigma)$ is
\begin{equation*}
T_{\zeta(\sigma)}W^{\rm ss}_{\rm loc}(\tphi)
=\big\{U(D\widehat\omega(s_0)s,s):s\in X_{\rm s}\big\},
\end{equation*}
a closed subspace of codimension two, with complement $\{U(c,0):c\in\R^2\}$.

\begin{proposition}[Transversality from non-degeneracy]\label{prop:connection_transversality}
Let $(\tb,\tphi)$ represent a positive nonconstant periodic solution of Equation~\eqref{eq:mg}.
Suppose that:
\begin{enumerate}
\item The periodic solution has Morse index one, the trivial multiplier is algebraically simple, and there are no other multipliers on the unit circle.

\item The hypotheses of Theorem~\ref{thm:sm} hold for $\cK_{\tb}^m$ at $\tphi$, in the coordinates of Section~\ref{sec:sm_coordinates}, with $n_{\rm c}=2$.

\item The shooting map $\mathbf F_{\rm co}$ of Equation~\eqref{eq:F_connection}, involving the exact strong stable graph, has a real zero $\tilde x=(\tilde b_{\rm co},\tilde\mu_{\rm co},\tilde\delta,\tilde\sigma,\tilde P,\tilde z_1,\ldots,\tilde z_{n_{\rm co}})$ in its domain, and $D\mathbf F_{\rm co}(\tilde x)$ is injective.

\item The periodic solution determined by $\tilde P(0)$ is a time translation of the periodic solution represented by $\tphi$, and $\tilde b_{\rm co}=\tb$.

\item We have $\tilde\sigma\ne0$.
\end{enumerate}
Then there exists a nontrivial complete trajectory of the step map, homoclinic to the periodic solution represented by $\tphi$.
Moreover,
\begin{equation}\label{eq:connection_transversality}
\ell^1_\nu=
\operatorname{span}\{\partial_\eta\zeta(\sigma),\dot\zeta(\sigma)\}
\oplus
T_{\zeta(\sigma)}W^{\rm ss}_{\rm loc}(\tphi),
\end{equation}
with $\partial_\eta\zeta(\sigma)$ and $\dot\zeta(\sigma)$ linearly independent.
\end{proposition}

\begin{proof}
We omit the tildes and the subscripts from the components of the exact zero.

\medskip
\noindent
\emph{Existence of the homoclinic trajectory.}
The invariance equation for $P$ provides the backward trajectory $(P(\mu^{-n}\sigma))_{n\ge0}$, converging exponentially to $P(0)$, while the strong stable graph provides the forward trajectory $\big(\cK_{\tb}^{mn}(\zeta(\sigma))\big)_{n\ge0}$, converging exponentially to $\tphi$.
Inserting the intermediate delay segments and the finite connecting orbit gives a complete trajectory of the step map.
By the fourth hypothesis, the limiting periodic solutions are the same geometric periodic orbit.

The trajectory is nontrivial, that is, it is not contained in the periodic orbit.
Otherwise, all the functions $P(\mu^{-n}\sigma)$ would be fixed points of $\cK_{\tb}^m$, and the invariance equation would give
\begin{equation*}
P(\mu^{-n}\sigma)=P(\mu^{-(n+1)}\sigma).
\end{equation*}
For sufficiently large $n$, this contradicts local injectivity of $P$ near the origin, since $\sigma\ne0$, $|\mu|>1$, and $\ell_{\rm co}(\partial_\eta P(0))=1$.

\medskip
\noindent
\emph{Non-degeneracy implies transversality.}
Let $a_{\rm u},a_{\rm c}\in\R$ be such that
\begin{equation*}
a_{\rm u}\partial_\eta\zeta(\sigma)+a_{\rm c}\dot\zeta(\sigma)\in T_{\zeta(\sigma)}W^{\rm ss}_{\rm loc}(\tphi).
\end{equation*}
We construct an element $h=(h_b,h_\mu,h_\delta,h_\sigma,h_P,h_1,\ldots,h_{n_{\rm co}})$ of the kernel of $D\mathbf F_{\rm co}(x)$.
With $z_0\bydef P(\sigma)$, let
\begin{align*}
h_b&\bydef0,
&
h_P&\bydef a_{\rm c}\big(\dot P-\ell_{\rm co}(\dot p_1)\,\eta\partial_\eta P\big),
&
h_0&\bydef h_P(\sigma)+\partial_\eta P(\sigma)h_\sigma,\\
h_\mu&\bydef0,
&
h_\delta&\bydef a_{\rm c}\ell_{\rm po}(\dot P(0)),
&
h_{j+1}&\bydef D\cK_{\tb}^m(z_j)h_j,\quad 0\le j<n_{\rm co},\\
&&
h_\sigma&\bydef a_{\rm u}+a_{\rm c}\ell_{\rm co}(\dot p_1)\sigma.
\end{align*}
By Lemma~\ref{lem:infinitesimal_phase}, $h\in X_{\rm co}$.
We claim that $D\mathbf F_{\rm co}(x)h=0$.
The component of the phase condition is $\ell_{\rm po}(h_P(0))-h_\delta=0$, since $\eta\partial_\eta P$ vanishes at $\eta=0$.
The component of the normalization is $\ell_{\rm co}(\partial_\eta h_P(0))=a_{\rm c}\ell_{\rm co}(\dot p_1)\big(1-\ell_{\rm co}(p_1)\big)=0$, since $\ell_{\rm co}(p_1)=1$.
The component of the invariance equation vanishes by Lemma~\ref{lem:infinitesimal_phase}, since $h_b=h_\mu=0$.
The components of the remaining equations are $h_{j+1}-D\cK_{\tb}^m(z_j)h_j=0$, where $h_0$ is the derivative of $P(\sigma)$ in the direction $h$.
Lastly, the choice of $h_\sigma$ gives $h_0=a_{\rm u}\partial_\eta P(\sigma)+a_{\rm c}\dot P(\sigma)$, so that the derivative of the last iterate in the direction $h$ is
\begin{equation*}
D\cK_{\tb}^{m-1}(z_{n_{\rm co}})h_{n_{\rm co}}
=D\cK_{\tb}^{m(n_{\rm co}+1)-1}(P(\sigma))h_0
=a_{\rm u}\partial_\eta\zeta(\sigma)+a_{\rm c}\dot\zeta(\sigma)
=U(D\widehat\omega(s_0)s,s)
\end{equation*}
for some $s\in X_{\rm s}$.
Here we used the identity $D\cK_{\tb}^{m(n_{\rm co}+1)-1}(P(\sigma))\dot P(\sigma)=\dot\zeta(\sigma)$, which follows from autonomy of the DDE.
Hence the derivative of $y$ in the direction $h$ is $(D\widehat\omega(s_0)s,s)$, and the component of the terminal condition is $D\widehat\omega(s_0)s-D\widehat\omega(s_0)s=0$.

Since $D\mathbf F_{\rm co}(x)$ is injective, $h=0$.
In particular, $0=h_P(0)=a_{\rm c}\dot P(0)$, and $\dot P(0)\ne0$ since $P(0)$ represents a nonconstant periodic solution, so that $a_{\rm c}=0$.
Then $h_\sigma=0$ gives $a_{\rm u}=0$.
Hence $\partial_\eta\zeta(\sigma)$ and $\dot\zeta(\sigma)$ are linearly independent, and their span intersects $T_{\zeta(\sigma)}W^{\rm ss}_{\rm loc}(\tphi)$ only at the origin.
Since this tangent space has codimension two, we conclude that
\begin{equation*}
\ell^1_\nu=
\operatorname{span}\{\partial_\eta\zeta(\sigma),\dot\zeta(\sigma)\}\oplus T_{\zeta(\sigma)}W^{\rm ss}_{\rm loc}(\tphi),
\end{equation*}
which is~\eqref{eq:connection_transversality}.
\end{proof}

The hypotheses of Proposition~\ref{prop:connection_transversality} are verified as follows.
The first is the result of Section~\ref{sec:morse}, and the second that of Section~\ref{sec:stable_manifold}.
The third and the fifth follow from Theorem~\ref{thm:NK}, applied to $\mathbf F_{\rm co}$ in Section~\ref{sec:co_NK}.
The fourth is not a consequence of $\mathbf F_{\rm co}(\tilde x)=0$: it is established in Section~\ref{sec:po_identification}, by the uniqueness of the periodic solutions within the family of Section~\ref{sec:periodic_orbit}.

\subsection{Newton--Kantorovich bounds}
\label{sec:co_NK}

We apply Theorem~\ref{thm:NK} to $\mathbf F_{\rm co}$.

Let $\bar x\bydef(\bar b_{\rm co},\bar\mu_{\rm co},\bar\delta,\bar\sigma,\bar P,\bar z_1,\ldots,\bar z_{n_{\rm co}})$ be a numerical approximation of a zero of $\mathbf F_{\rm co}$, where $\bar P(\eta)=\sum_{k=0}^{N_{\rm Tay}}\bar p_k\eta^k$.
For $x=(b,\mu,\delta,\sigma,P,z_1,\ldots,z_{n_{\rm co}}) \in X_{\rm co}$, let
\begin{equation}\label{eq:co_projection}
\Pile{N_{\rm co}}x\bydef\big(b,\mu,\delta,\sigma,\Pile{N_{\rm co}}P,\Pile{N_{\rm co}}z_1,\ldots,\Pile{N_{\rm co}}z_{n_{\rm co}}\big),
\qquad
\Pigt{N_{\rm co}}\bydef I-\Pile{N_{\rm co}},
\end{equation}
with
\begin{equation*}
(\Pile{N_{\rm co}}P)_{k,n}\bydef
\begin{cases}
(p_k)_n,&k\le N_{\rm Tay}, \ n\le N_{\rm co},\\
0,&\text{otherwise}.
\end{cases}
\end{equation*}
As in Section~\ref{sec:po_NK}, we take
\begin{equation*}
\cA_{\rm co}\bydef
\cA_{\le N_{\rm co}}\Pile{N_{\rm co}}+\Pigt{N_{\rm co}},
\end{equation*}
where $\cA_{\le N_{\rm co}}$ is a numerical inverse of the finite-dimensional part of the derivative at $\bar x$.
We seek computable bounds $Y_{\rm co}$ and $Z_{\rm co}$ satisfying
\begin{align}
\|\cA_{\rm co}\mathbf F_{\rm co}(\bar x)\|_{X_{\rm co}}
&\le Y_{\rm co},\label{eq:co_Y}\\
\sup_{x\in B(\bar x,r_{\rm co}^\star)}
\|I-\cA_{\rm co}D\mathbf F_{\rm co}(x)\|_{\mathscr B(X_{\rm co})}
&\le Z_{\rm co},\label{eq:co_Z}
\end{align}
where $B(\bar x,r_{\rm co}^\star)$ is contained in the domain of $\mathbf F_{\rm co}$.

Except for the first two, each equation of $\mathbf F_{\rm co}$ involves the map $\mathbf K(b,\phi)=(b,\cK_b(\phi))$ of Section~\ref{sec:enclosure}, iterated from one of the points
\begin{equation}\label{eq:co_starting}
u_P(x)\bydef(b,P\circ\mu^{-1}),
\qquad
u_0(x)\bydef(b,P(\sigma)),
\qquad
u_j(x)\bydef(b,z_j),\quad 1\le j\le n_{\rm co},
\end{equation}
with $m_\bullet\bydef m$ iterations for $\bullet\in\{P,0,\ldots,n_{\rm co}-1\}$, and $m_{n_{\rm co}}\bydef m-1$.
We also write $u_\bullet(x)\in X_\nu^{(\bullet)}$, where
\begin{equation*}
X_\nu^{(P)}\bydef\R\times\ell^1(\ell^1_\nu),
\qquad
X_\nu^{(j)}\bydef X_\nu,\quad 0\le j\le n_{\rm co}.
\end{equation*}
Let $\cA_{{\rm co},{\rm c}}$, $\cA_{{\rm co},P}$ and $\cA_{{\rm co},j}$ be the restrictions of $\cA_{\rm co}$ to the components of the terminal condition, of the invariance equation and of the equation of $z_j$, where we use the norm $|c_0|+2\nu|c_1|$ of the coordinates $c$ of Section~\ref{sec:sm_coordinates} for the terminal condition.
We apply Lemma~\ref{lem:enclosure} from each $u_\bullet(x)$, $\bullet\in\{P,0,\ldots,n_{\rm co}\}$, with the operators
\begin{equation*}
C_P\bydef\cA_{{\rm co},P},
\qquad
C_j\bydef\cA_{{\rm co},j+1},\quad 0\le j<n_{\rm co},
\qquad
C_{n_{\rm co}}\bydef\cA_{{\rm co},{\rm c}}\Pi_{\rm c}V^{-1},
\end{equation*}
acting on the second component, and with radii $r_\bullet$ such that $\|u_\bullet(x)-u_\bullet(\bar x)\|_{X_\nu^{(\bullet)}}\le r_\bullet$ for every $x\in B(\bar x,r_{\rm co}^\star)$, namely $r_j\bydef r_{\rm co}^\star$ for $1\le j\le n_{\rm co}$ and
\begin{equation*}
r_P\bydef r_{\rm co}^\star\max\Big\{1,\ \sum_{l=1}^{N_{\rm Tay}}\frac{l\,\|\bar p_l\|_\nu}{(|\bar\mu_{\rm co}|-r_{\rm co}^\star)^{l+1}}\Big\},
\qquad
r_0\bydef r_{\rm co}^\star\max\Big\{1,\ \sum_{l=1}^{N_{\rm Tay}}l\,\|\bar p_l\|_\nu(|\bar\sigma|+r_{\rm co}^\star)^{l-1}\Big\}.
\end{equation*}
The quantities of Section~\ref{sec:enclosure} obtained from $u_\bullet$ are denoted with the superscript $(\bullet)$.

Notably, the terminal condition involves the exact strong stable graph $\widehat\omega$, which is not known explicitly.
As in the numerical computations, we replace it by the zero graph, and $U^{-1}$ and $\tphi$ by $V^{-1}$ and $\bphi$.
Thus, let
\begin{equation*}
\bar{\mathbf F}_{\rm co}\bydef
\begin{pmatrix}
\ell_{\rm po}(\bar p_0)-\bar\delta\\
\ell_{\rm co}(\bar p_1)-1\\
\Pi_{\rm c}V^{-1}\big(\bar\phi_m^{(n_{\rm co})}-\bphi\big)\\
\bar P-\bar\phi_{m+1}^{(P)}\\
\bar z_1-\bar\phi_{m+1}^{(0)}\\
\vdots\\
\bar z_{n_{\rm co}}-\bar\phi_{m+1}^{(n_{\rm co}-1)}
\end{pmatrix},
\qquad
\begin{aligned}
\bar T^{(\bullet)}&\bydef\bar T_{m_\bullet}^{(\bullet)}\cdots\bar T_1^{(\bullet)},\\
\bar d^{(\bullet)}&\bydef\sum_{i=1}^{m_\bullet}\bar T_{m_\bullet}^{(\bullet)}\cdots\bar T_{i+1}^{(\bullet)}\bar d_i^{(\bullet)},
\end{aligned}
\end{equation*}
and
\begin{equation*}
\setlength{\arraycolsep}{1.7pt}
\cA_{\rm co}^\dagger\bydef
\begin{pmatrix}
0&0&-1&0&\ell_{\rm po}(\,\cdot\,(0))&0&\cdots&0\\
0&0&0&0&\ell_{\rm co}(\partial_\eta\,\cdot\,(0))&0&\cdots&0\\
\Pi_{\rm c}V^{-1}\bar d^{(n_{\rm co})}&0&0&0&0&0&\cdots&\Pi_{\rm c}V^{-1}\bar T^{(n_{\rm co})}\\
-\bar d^{(P)}&-\bar T^{(P)}\partial_\mu(\bar P\circ\bar\mu_{\rm co}^{-1})&0&0&I-\bar T^{(P)}(\,\cdot\circ\bar\mu_{\rm co}^{-1})&0&\cdots&0\\
-\bar d^{(0)}&0&0&-\bar T^{(0)}\,\partial_\eta\bar P(\bar\sigma)&-\bar T^{(0)}(\,\cdot\,(\bar\sigma))&I&&\\
-\bar d^{(1)}&0&0&0&0&-\bar T^{(1)}&\ddots&\\
\vdots&\vdots&\vdots&\vdots&\vdots&&\ddots&I
\end{pmatrix},
\end{equation*}
be the computed approximations of $\mathbf F_{\rm co}(\bar x)$ and $D\mathbf F_{\rm co}(\bar x)$, where the columns are ordered as the components of $x$ and the rows as the equations of~\eqref{eq:F_connection}.
The error made in the terminal condition is controlled by $\|\tphi-\bphi\|_\nu\le r_{\rm po}$ and by the numbers
\begin{equation}\label{eq:co_terminal}
\begin{aligned}
\Theta&\bydef\|\mathcal N\|_{\mathscr B(\ell^1_\nu)}+\vartheta\big(1+\|\mathcal N\|_{\mathscr B(\ell^1_\nu)}\big),\\
\epsilon_0^{\rm co}&\bydef\|V^{-1}(\bar\phi_m^{(n_{\rm co})}-\bphi)\|_\nu+\|V^{-1}\|_{\mathscr B(\ell^1_\nu)}\,r_{\rm po}+\sum_{i=1}^{m-1}s_i^{V^{-1}}\,\epsilon^{\cK(\bar\phi_i^{(n_{\rm co})})},
\qquad
\epsilon_1^{\rm co}\bydef s_0^{V^{-1}},
\end{aligned}
\end{equation}
where $\mathcal N$ is the operator of~\eqref{eq:sm_U_inverse}, $\vartheta$ is the Lipschitz constant of $\widehat\omega$ in~\eqref{eq:sm_graph_bounds}, and the numbers $s_i^{V^{-1}}$ are those obtained from $u_{n_{\rm co}}$.

Since the norm of $X_{\rm co}$ is the sum of the norms of the components, operator norms are computed by block columns: with $\Pi_\iota$ the projection onto the component $\iota\in\{b,\mu,\delta,\sigma,P,z_1,\ldots,z_{n_{\rm co}}\}$,
\begin{equation*}
\|I-\cA_{\rm co}D\mathbf F_{\rm co}(x)\|_{\mathscr B(X_{\rm co})}
=\max_\iota\big\|\big(I-\cA_{\rm co}D\mathbf F_{\rm co}(x)\big)\Pi_\iota\big\|_{\mathscr B(X_{\rm co})}.
\end{equation*}
We also denote
\begin{align*}
\|Du_\bullet\|_\iota&\bydef\sup_{x\in B(\bar x,r_{\rm co}^\star)}\|Du_\bullet(x)\Pi_\iota\|_{\mathscr B(X_{\rm co},X_\nu^{(\bullet)})},\\
\|Du_\bullet-Du_\bullet(\bar x)\|_\iota&\bydef\sup_{x\in B(\bar x,r_{\rm co}^\star)}\|(Du_\bullet(x)-Du_\bullet(\bar x))\Pi_\iota\|_{\mathscr B(X_{\rm co},X_\nu^{(\bullet)})}.
\end{align*}

\begin{proposition}[Bounds for the connecting orbit]\label{prop:co_bounds}
The bounds~\eqref{eq:co_Y} and~\eqref{eq:co_Z} hold with
\begin{equation}\label{eq:co_Y_bound}
Y_{\rm co}\bydef\|\cA_{\rm co}\bar{\mathbf F}_{\rm co}\|_{X_{\rm co}}
+\sum_{\bullet}\sum_{i=1}^{m_\bullet}s_i^{C_\bullet}\,\epsilon^{\cK(\bar\phi_i^{(\bullet)})}
+\|\cA_{{\rm co},{\rm c}}\|_{\mathscr B(\R^2,X_{\rm co})}\big(\|\Pi_{\rm c}V^{-1}\|_{\mathscr B(\ell^1_\nu)}\,r_{\rm po}+\Theta\,\epsilon_0^{\rm co}\big)
\end{equation}
and
\begin{equation}\label{eq:co_Z_bound}
\begin{aligned}
Z_{\rm co}\bydef\max_\iota\Big\{&\|(I-\cA_{\rm co}\cA_{\rm co}^\dagger)\Pi_\iota\|_{\mathscr B(X_{\rm co})}
+\sum_\bullet\Big(\sum_{i=1}^{m_\bullet}\sigma_i^{C_\bullet}\,\epsilon^{\mathcal T_i^{(\bullet)}}_{r_\bullet,\hat r_i^{(\bullet)}}\,t_{1,i-1}^{(\bullet)}\Big)\|Du_\bullet\|_\iota\\
&+\sum_\bullet\sigma_0^{C_\bullet}\,\|Du_\bullet-Du_\bullet(\bar x)\|_\iota
+\|\cA_{{\rm co},{\rm c}}\|_{\mathscr B(\R^2,X_{\rm co})}\,\Theta\,\epsilon_1^{\rm co}\,\|Du_{n_{\rm co}}\|_\iota\Big\}.
\end{aligned}
\end{equation}
\end{proposition}

\begin{proof}
Let $w\bydef\cK_b^{m-1}(z_{n_{\rm co}})-\tphi$, so that $y=U^{-1}w=(I+\mathcal N)V^{-1}w$ by~\eqref{eq:sm_U_inverse}.
The terminal condition is
\begin{equation*}
\Pi_{\rm c}y-\widehat\omega(\Pi_{\rm s}y)
=\Pi_{\rm c}V^{-1}\big(\cK_b^{m-1}(z_{n_{\rm co}})-\bphi\big)
-\Pi_{\rm c}V^{-1}(\tphi-\bphi)
+\Pi_{\rm c}\mathcal NV^{-1}w-\widehat\omega\big(\Pi_{\rm s}(I+\mathcal N)V^{-1}w\big).
\end{equation*}
The first term is approximated in $\bar{\mathbf F}_{\rm co}$ and $\cA_{\rm co}^\dagger$, like the other equations.
The norm of the second one is at most $\|\Pi_{\rm c}V^{-1}\|_{\mathscr B(\ell^1_\nu)}\,r_{\rm po}$, and it does not depend on $x$.
Since $\widehat\omega(0)=0$ and $\widehat\omega$ has Lipschitz constant $\vartheta$, the norm of the last two is at most $\Theta\,\|V^{-1}w\|_\nu$, and that of their derivative in the direction $h$ at most $\Theta\,\|V^{-1}D_x[\cK_b^{m-1}(z_{n_{\rm co}})]h\|_\nu$.
By Lemmas~\ref{lem:product_difference} and~\ref{lem:enclosure} with $C=V^{-1}$,
\begin{equation*}
\|V^{-1}w\|_\nu\le\epsilon_0^{\rm co}\quad\text{at }x=\bar x,
\qquad
\|V^{-1}D_x[\cK_b^{m-1}(z_{n_{\rm co}})]h\|_\nu\le\epsilon_1^{\rm co}\,\|Du_{n_{\rm co}}(x)h\|_{X_\nu}.
\end{equation*}
This gives the last term of $Y_{\rm co}$ and of $Z_{\rm co}$.

The other terms are obtained as in the proof of Proposition~\ref{prop:po_bounds}.
Those of $Y_{\rm co}$ follow from~\eqref{eq:enclosure_Y} with $C=C_\bullet$ at $x=\bar x$.
For $Z_{\rm co}$, we write
\begin{equation*}
I-\cA_{\rm co}D\mathbf F_{\rm co}(x)
=\big(I-\cA_{\rm co}\cA_{\rm co}^\dagger\big)
+\cA_{\rm co}\big(\cA_{\rm co}^\dagger-D\mathbf F_{\rm co}(x)\big),
\end{equation*}
and, by~\eqref{eq:enclosure_derivative} with $C=C_\bullet$ and $B=I$, the contribution of each $u_\bullet$ to the last term satisfies
\begin{multline*}
\big\|C_\bullet\big(\mathcal T_{m_\bullet}^{(\bullet)}\cdots\mathcal T_1^{(\bullet)}Du_\bullet(x)h-\bar{\mathcal T}_{m_\bullet}^{(\bullet)}\cdots\bar{\mathcal T}_1^{(\bullet)}Du_\bullet(\bar x)h\big)\big\|_{X_{\rm co}}\\
\le\Big(\sum_{i=1}^{m_\bullet}\sigma_i^{C_\bullet}\,\epsilon^{\mathcal T_i^{(\bullet)}}_{r_\bullet,\hat r_i^{(\bullet)}}\,t_{1,i-1}^{(\bullet)}\Big)\|Du_\bullet(x)h\|_{X_\nu^{(\bullet)}}
+\sigma_0^{C_\bullet}\,\|(Du_\bullet(x)-Du_\bullet(\bar x))h\|_{X_\nu^{(\bullet)}}.
\end{multline*}
Taking $h$ in each block column gives $Z_{\rm co}$.
\end{proof}

Theorem~\ref{thm:NK} applies whenever there exists $r_{\rm co}\in[0,r_{\rm co}^\star]$ such that
\begin{equation}\label{eq:co_contraction}
Y_{\rm co}+Z_{\rm co}r_{\rm co}\le r_{\rm co}
\qquad\text{and}\qquad
Z_{\rm co}<1.
\end{equation}
This yields a zero
\begin{equation*}
\tilde x=(\tilde b_{\rm co},\tilde\mu_{\rm co},\tilde\delta,\tilde\sigma,
\tilde P,\tilde z_1,\ldots,\tilde z_{n_{\rm co}})
\end{equation*}
of $\mathbf F_{\rm co}$ such that $D\mathbf F_{\rm co}(\tilde x)$ is invertible and
\begin{equation}\label{eq:co_enclosure}
\|\tilde x-\bar x\|_{X_{\rm co}}\le r_{\rm co}.
\end{equation}
This is the third hypothesis of Proposition~\ref{prop:connection_transversality}.
The fifth one, $\tilde\sigma\ne0$, holds as soon as $|\bar\sigma|>r_{\rm co}$.

\section{Chaotic dynamics}\label{sec:chaos}

In this section, we deduce the existence of chaotic dynamics from the transverse homoclinic orbit of Section~\ref{sec:connection}.
The deduction relies on the homoclinic tangle theorem for semiflows of Hale and Lin~\cite{HaleLin1986} and Steinlein and Walther~\cite{SteinleinWalther}, which we recall in Section~\ref{sec:chaos_tangle}.
Its hypotheses are formulated in the space of continuous histories, and they concern the stable and unstable manifolds of the periodic orbit of the semiflow.
The results of the preceding sections, in contrast, are formulated in $\ell^1_\nu$, and they concern the strong stable and unstable manifolds of the iterated step map.
Section~\ref{sec:spectral_transfer} relates the Floquet multipliers in the two spaces, and Section~\ref{sec:chaos_verification} transfers the transversality condition.
Section~\ref{sec:chaos_proof} combines these results in Proposition~\ref{prop:connection_chaos}, which shows that the hypotheses of Proposition~\ref{prop:connection_transversality} imply the conclusion of Theorem~\ref{thm:chaos}.
These hypotheses are verified in Section~\ref{sec:proof}, which completes the proof.

\subsection{A homoclinic tangle theorem for semiflows}
\label{sec:chaos_tangle}

We collect the results from the literature needed in the sequel into the following theorem.

\begin{theorem}[Hale--Lin; Steinlein--Walther]
\label{thm:semiflow_horseshoe}
Let $X$ be a real Banach space and let $S_t:X\to X$, $t\ge0$, be a continuous semiflow such that $(t,x)\mapsto S_t(x)$ is jointly $C^1$ for $t>\alpha$, for some $\alpha>0$.
Suppose that $\Gamma$ is a hyperbolic periodic orbit with finite-dimensional unstable manifold, and that $p:\R\to X$ is a nontrivial complete trajectory homoclinic to $\Gamma$.
Denote by $W^{\rm u}_{\rm loc}(\Gamma)$ and $W^{\rm s}_{\rm loc}(\Gamma)$ the local unstable and stable manifolds of the periodic orbit, respectively.

Suppose that for all sufficiently large $s,t>0$:
\begin{enumerate}
\item The restriction of $DS_{s+t}(p(-s))$ to $T_{p(-s)}W^{\rm u}_{\rm loc}(\Gamma)$ is injective.

\item The transversality condition
\begin{equation}\label{eq:HL_transversality}
X=DS_{s+t}(p(-s))T_{p(-s)}W^{\rm u}_{\rm loc}(\Gamma)
+T_{p(t)}W^{\rm s}_{\rm loc}(\Gamma)
\end{equation}
holds.
\end{enumerate}
Then there exist a modified Poincar\'e map $\mathcal R$, defined on an open subset of a Poincar\'e section of $\Gamma$ as on pages~254--255 of~\cite{HaleLin1986}, a positive integer $k$ and a compact set $\mathscr H$ contained in the domain of $\mathcal R$, with $\mathcal R^k(\mathscr H)=\mathscr H$, such that the following hold.
\begin{enumerate}
    \item The restriction of $\mathcal R^k$ to $\mathscr H$ is semiconjugate to the one-sided binary shift.
    That is, there exists a continuous surjection
    \begin{equation*}
    \chi:\mathscr H\to\{0,1\}^{\mathbb N_0}
    \end{equation*}
    satisfying
    \begin{equation*}
    \chi\circ\mathcal R^k=\mathfrak S_+\circ\chi,
    \end{equation*}
    where $\mathfrak S_+$ denotes the one-sided binary shift.

    \item The restriction of $\mathcal R^k$ to $\mathscr H$ has periodic points of every positive integer least period, and its periodic points are dense in $\mathscr H$.
    In particular, $\mathcal R$ has infinitely many distinct periodic orbits of arbitrarily large least period.

    \item The restriction of $\mathcal R^k$ to $\mathscr H$ is topologically mixing.
    In particular, there exists $x\in\mathscr H$ such that
    \begin{equation*}
    \overline{\{\mathcal R^{kn}(x):n\ge0\}}
    =\mathscr H.
    \end{equation*}
\end{enumerate}
\end{theorem}

\begin{proof}
The proof proceeds in three stages.
First, using the results of Hale and Lin~\cite{HaleLin1986}, we pass from the transverse homoclinic orbit of the semiflow to a transverse homoclinic trajectory of a modified Poincar\'e map.
Next, applying the results of Steinlein and Walther~\cite{SteinleinWalther}, we obtain a conjugacy between an iterate of the shift on the trajectory space of the Poincar\'e map and the full two-sided Bernoulli shift.
Finally, using the evaluation map, we return to the original phase space and establish the three conclusions of the theorem.

By Theorem~8.3 of~\cite{HaleLin1986}, the local stable and unstable manifolds of $\Gamma$ are $C^1$ submanifolds of $X$.
Injectivity of the derivative on the finite-dimensional unstable tangent space implies that $S_{s+t}$ maps a sufficiently small unstable disk containing $p(-s)$ diffeomorphically onto its image.
Together with~\eqref{eq:HL_transversality}, this gives the transversality condition of Definition~8.2 of~\cite{HaleLin1986}.

The construction on pages~254--255 of~\cite{HaleLin1986} gives a modified Poincar\'e map $\mathcal R$, defined on an open subset of a Poincar\'e section $\Sigma$, with a hyperbolic fixed point and a transverse homoclinic trajectory $(x_n)_{n\in\Z}$.
In particular, for all $i\le-i_0$ and $j\ge j_0$, with $i_0,j_0>0$ sufficiently large, we have
\begin{equation*}
T_{x_j}\Sigma =
D\mathcal R^{j-i}(x_i)T_{x_i}W^{\rm u}_{\rm loc}
\oplus T_{x_j}W^{\rm s}_{\rm loc},
\end{equation*}
where $W^{\rm u}_{\rm loc}$ and $W^{\rm s}_{\rm loc}$ are the local invariant manifolds of the fixed point of $\mathcal R$.
The propagated unstable tangent space is finite dimensional and hence closed, and the derivative is injective on the unstable tangent space.
Moreover, $\mathcal R$ is locally injective on its unstable manifold near the fixed point.
Thus the hypotheses of Theorem~4.2 of~\cite{SteinleinWalther} are satisfied.
The boundedness assumptions on $\mathcal R$ and $D\mathcal R$ in their Theorem~5.1 are satisfied by restricting $\mathcal R$ to an appropriate neighborhood of the compact set consisting of the homoclinic trajectory and the fixed point.

We introduce the trajectory space
\begin{equation*}
\mathscr T\bydef
\left\{
(x_n)_{n\in\Z}\in\operatorname{dom}(\mathcal R)^{\Z}:
x_{n+1}=\mathcal R(x_n),\ n\in\Z
\right\},
\end{equation*}
endowed with the product topology, and define the trajectory shift $\mathscr S\colon\mathscr T\to\mathscr T$ by
\begin{equation*}
\mathscr S((x_n)_{n\in\Z})\bydef(x_{n+1})_{n\in\Z}.
\end{equation*}
Consider also the two-sided and one-sided binary shift spaces $\{0,1\}^{\Z}$ and $\{0,1\}^{\N_0}$, respectively, where $\N_0\bydef\{0,1,2,\ldots\}$, and denote the corresponding Bernoulli shifts by $\mathfrak S$ and $\mathfrak S_+$.
We refer to an element $a=(a_n)_{n\in\Z}$ of the two-sided binary shift space as a symbolic itinerary, and to its restriction $(a_n)_{n\ge0}$ as its future itinerary.

By Theorem~5.1 and Corollary~5.1 of~\cite{SteinleinWalther}, there exist an integer $k>0$, a compact subset $\mathscr T_*\subset\mathscr T$ invariant under $\mathscr S^k$, and a homeomorphism $\beta\colon\{0,1\}^{\Z}\to\mathscr T_*$ satisfying
\begin{equation*}
\beta\circ\mathfrak S=\mathscr S^k\circ\beta.
\end{equation*}
To return to the original phase space, consider the evaluation map
\begin{equation*}
\operatorname{ev}_0\colon\mathscr T\to\Sigma,\qquad
\operatorname{ev}_0((x_n)_{n\in\Z})\bydef x_0,
\end{equation*}
and define
\begin{equation*}
\mathscr H\bydef\operatorname{ev}_0(\mathscr T_*),
\qquad
\pi\bydef\operatorname{ev}_0\circ\beta.
\end{equation*}
By Remark~5.3 of~\cite{SteinleinWalther}, the continuous surjection $\pi\colon\{0,1\}^{\Z}\to\mathscr H$ satisfies
\begin{equation*}
\pi\circ\mathfrak S=\mathcal R^k\circ\pi,
\end{equation*}
and has the additional property that
\begin{equation*}
\pi(a)=\pi(b)
\quad\Longrightarrow\quad
a_n=b_n\quad\mbox{for all }n\ge0.
\end{equation*}
That is, distinct future itineraries have distinct images under $\pi$.

Consequently, $\mathscr H\subset\Sigma$ is compact, $\mathcal R^k(\mathscr H)=\mathscr H$, and the map
\begin{equation*}
\chi\colon\mathscr H\to\{0,1\}^{\N_0},
\qquad
\chi(\pi(a))\bydef(a_n)_{n\ge0},
\end{equation*}
is well defined and surjective.
Since $\pi$ is a quotient map and $\chi\circ\pi$ is continuous, $\chi$ is continuous.
Moreover, the equivariance relation for $\pi$ gives
\begin{equation*}
\chi\circ\mathcal R^k=\mathfrak S_+\circ\chi.
\end{equation*}
This establishes the first conclusion of the theorem.

The remaining conclusions follow from standard properties of the full Bernoulli shift (see, for example,~\cite{KatokHasselblatt1995}).
Since the dynamics of $\mathcal R^k$ on $\mathscr H$ is a topological factor of the two-sided Bernoulli shift, it is topologically mixing and has dense periodic points.
Furthermore, since $\pi$ separates future itineraries, a symbolic itinerary of least period $q$ projects under $\pi$ to a periodic point of $\mathcal R^k$ of the same least period.
Hence $\mathcal R^k$ has periodic points of every positive integer least period in $\mathscr H$, and $\mathcal R$ has infinitely many distinct periodic orbits of arbitrarily large least period.
\end{proof}

\begin{remark}[Semiconjugacy in phase space]\label{rem:horseshoe_factor}
Even when $\mathcal R$ is not invertible, the trajectory shift $\mathscr S$ is a homeomorphism.
The evaluation map $\operatorname{ev}_0$, however, need not be injective, as distinct trajectories may have the same present state but different pasts.
This explains why the two-sided conjugacy in trajectory space need not give a two-sided conjugacy in phase space.
Nevertheless, the separation property established in Remark~5.3 of~\cite{SteinleinWalther} ensures that the dynamics in phase space is semiconjugate to the one-sided Bernoulli shift.
\end{remark}

\subsection{The spectrum in the continuous-history space}
\label{sec:spectral_transfer}

The spectral computations in this paper are carried out in the Chebyshev space $\ell^1_\nu$.
In order to apply the homoclinic tangle theorem (Theorem~\ref{thm:semiflow_horseshoe}), we relate this spectral information to the spectrum of the linearized solution operator in the space $\mathcal C\bydef C([-1,1],\R)$ of continuous histories, endowed with the supremum norm.

\begin{lemma}[Spectral transfer]\label{lem:spectral_transfer}
Let $X$ and $V$ be Banach spaces, with $X$ continuously and densely embedded in $V$.
Suppose that $T:V\to V$ is a compact linear operator, that $T(X)\subset X$, and that its restriction $T_X:X\to X$ is also compact.
Then
\begin{equation*}
\operatorname{spec}(T)\setminus\{0\}
=\operatorname{spec}(T_X)\setminus\{0\},
\end{equation*}
including algebraic multiplicities.
Moreover, the corresponding generalized eigenspaces coincide under the inclusion of $X$ in $V$.
\end{lemma}

\begin{proof}
Working on the complexifications of the spaces if necessary, compactness implies that the nonzero spectral values of both operators are isolated eigenvalues of finite algebraic multiplicity.
Since an eigenvector of $T_X$ is an eigenvector of $T$, we have
\begin{equation*}
\operatorname{spec}(T_X)\setminus\{0\}
\subset\operatorname{spec}(T)\setminus\{0\}.
\end{equation*}
Let $\lambda\ne0$ belong to $\operatorname{spec}(T)$, and choose a positively oriented simple closed contour $\gamma$ enclosing $\lambda$, but neither zero nor any other spectral value of $T$.
For $z\in\gamma$, the resolvents satisfy
\begin{equation*}
(zI-T)^{-1}|_X=(zI-T_X)^{-1}.
\end{equation*}
Hence the Riesz projection
\begin{equation*}
\mathcal P\bydef\frac{1}{2\pi i}
\int_\gamma(zI-T)^{-1}\,\mathrm{d}z
\end{equation*}
restricts on $X$ to the corresponding Riesz projection for $T_X$.
By density of $X$ in $V$, $\mathcal P(X)$ is dense in $\mathcal P(V)$.
Since $\mathcal P(V)$ is finite dimensional, we have $\mathcal P(X)=\mathcal P(V)$.
In particular, the restriction of $\mathcal P$ to $X$ is nonzero, so that $\lambda$ belongs to $\operatorname{spec}(T_X)$.
Equality of the ranges of the Riesz projections gives equality of the generalized eigenspaces, and hence of the algebraic multiplicities.
\end{proof}

\begin{corollary}[Floquet multipliers in the continuous-history space]\label{cor:floquet_transfer}
Let $\phi$ be a positive periodic history satisfying $\cK_b^m(\phi)=\phi$, and assume that the step map is analytic in $\ell^1_\nu$ near the corresponding periodic segments.
Then the nonzero spectra of the linearized composition map $D\cK_b^m(\phi)$ acting on $\ell^1_\nu$ and on $\mathcal C$ agree, including algebraic multiplicities.
\end{corollary}

\begin{proof}
The inclusion $\ell^1_\nu\hookrightarrow\mathcal C$ is continuous and dense, and the two realizations of the derivative agree on $\ell^1_\nu$.
By~\eqref{eq:DK}, each factor $D\cK_b(\phi_j)$ of the derivative is the sum of the rank-one operator $e^{-a\tau}\cE$ and of $\cL$ composed with a bounded multiplication.
On $\ell^1_\nu$, the operator $\cL$ is compact by Lemma~\ref{lem:analyticity}.
On $\mathcal C$, it maps bounded sets to bounded sets of $C^1([-1,1],\R)$, hence is compact by the Arzel\`a--Ascoli theorem.
Thus the derivative is compact on both spaces, and Lemma~\ref{lem:spectral_transfer} applies.
\end{proof}

\subsection{Verifying the transversality hypotheses of Theorem~\ref{thm:semiflow_horseshoe}}
\label{sec:chaos_verification}

In this subsection, we verify the hypotheses of Theorem~\ref{thm:semiflow_horseshoe} using the results of the preceding sections.
We first verify the regularity and hyperbolicity hypotheses, using standard results from the theory of delay differential equations.
We then transfer transversality from $\ell^1_\nu$ to $\mathcal C$, and from the iterated step map to the semiflow.
The arguments exploit the density of $\ell^1_\nu$ in $\mathcal C$, the invariance equations of the validated manifolds, and the autonomy of the semiflow.

Let $(\tb,\tphi)$ be the zero of the periodic orbit problem whose existence is established in Section~\ref{sec:po_verification}.
Throughout this subsection, we assume that the hypotheses of Proposition~\ref{prop:connection_transversality} are satisfied.
Denote by $\Gamma$ the corresponding geometric periodic orbit and by $p:\R\to\mathcal C$ the complete homoclinic trajectory.
The period $m\tau$ used in the validation need not be the minimal period of $\Gamma$.

By positivity of the periodic and homoclinic solutions, and convergence of the latter to the periodic orbit at both ends, their ranges are contained in a compact subinterval of $(0,\infty)$.
Using a standard smooth cutoff function (see, for example, Proposition~2.25 of~\cite{Lee2013}), we extend $g$ to a smooth, globally Lipschitz function on $\R$ which agrees with $g$ on an open interval containing these ranges.
This modification leaves the periodic and homoclinic trajectories, as well as their variational equations, unchanged.
By the classical existence, continuation, and differentiability theory for retarded functional differential equations (Chapters~2 and~3 of~\cite{HaleVerduynLunel1993}), the modified equation generates a continuous semiflow $S_t$ on $\mathcal C$, jointly $C^1$ in time and initial history for $t>\tau$.
Thus the regularity hypothesis of Theorem~\ref{thm:semiflow_horseshoe} holds with $\alpha=\tau$.
All subsequent arguments are localized to neighborhoods of the periodic and homoclinic trajectories where the modified and original nonlinearities agree.

Recall that, in a neighborhood of $\tphi$,
\begin{equation*}
S_\tau=\cK_{\tb},\qquad S_{m\tau}=\cK_{\tb}^m.
\end{equation*}
Here the semiflow is written for the weighted histories $\phi=\varsigma^{-1}\psi$ of Section~\ref{sec:Steps}, where $\psi$ is a history of~\eqref{eq:mg} rescaled to $[-1,1]$: multiplication by $\varsigma$ is an isomorphism of $\mathcal C$, so that this conjugacy changes neither the spectra nor the invariant manifolds.
By Corollary~\ref{cor:floquet_transfer}, the nonzero spectrum of $DS_{m\tau}(\tphi)$ acting on $\mathcal C$ agrees, including algebraic multiplicities, with that of $D\cK_{\tb}^m(\tphi)$ acting on $\ell^1_\nu$.
The spectral validation of Section~\ref{sec:morse} therefore establishes that the monodromy operator $DS_{m\tau}(\tphi)$ has a simple unstable multiplier $\tilde\mu_{\rm u}<-1$, a simple trivial multiplier $1$, and all remaining spectrum strictly inside the unit disk.
By the classical characterization of hyperbolic periodic orbits in terms of their Floquet multipliers (see Chapters~10 and~11 of~\cite{HaleVerduynLunel1993}), $\Gamma$ is hyperbolic with Morse index one.

By Theorem~8.3 of~\cite{HaleLin1986} and the invariant manifold theory of~\cite{HaleVerduynLunel1993}, the local stable and unstable manifolds of $\Gamma$ are $C^1$ submanifolds of $\mathcal C$, with
\begin{equation}\label{eq:ambient_dimensions}
\dim W^{\rm u}_{\rm loc}(\Gamma)=2,\qquad
\operatorname{codim}_{\mathcal C}W^{\rm s}_{\rm loc}(\Gamma)=1.
\end{equation}
These are the invariant manifolds of the geometric periodic orbit, and hence include the flow direction.
In contrast, the strong unstable manifold parameterized in Section~\ref{sec:connection} has dimension one, and the strong stable manifold constructed in Section~\ref{sec:stable_manifold} has codimension two.

Proposition~\ref{prop:connection_transversality} gives the splitting~\eqref{eq:connection_transversality} at the last iterate $\zeta(\sigma)$.
We first carry it along the forward trajectory, toward $\tphi$.
For $n\ge0$, let $\zeta_n(\eta)\bydef\cK_{\tb}^{mn}(\zeta(\eta))$, so that $\zeta_0=\zeta$.
By the chain rule and by autonomy,
\begin{equation*}
\partial_\eta\zeta_n(\sigma)=D\cK_{\tb}^{mn}(\zeta(\sigma))\partial_\eta\zeta(\sigma),\qquad
\dot\zeta_n(\sigma)=D\cK_{\tb}^{mn}(\zeta(\sigma))\dot\zeta(\sigma).
\end{equation*}
By Theorem~\ref{thm:sm}, we have $\zeta_n(\sigma)=\tphi+U(\widehat\omega(s_n),s_n)$ with $s_n\in B_R$, and $\zeta_n(\sigma)\to\tphi$ exponentially.

\begin{lemma}[Forward transversality]\label{lem:forward_transversality}
For every $n\ge0$,
\begin{equation}\label{eq:forward_transversality}
\ell^1_\nu=
\operatorname{span}\{\partial_\eta\zeta_n(\sigma),\dot\zeta_n(\sigma)\}
\oplus T_{\zeta_n(\sigma)}W^{\rm ss}_{\rm loc}(\tphi),
\end{equation}
with $\partial_\eta\zeta_n(\sigma)$ and $\dot\zeta_n(\sigma)$ linearly independent.
\end{lemma}

\begin{proof}
Let $\Xi_n\bydef\big(\Pi_{\rm c}-D\widehat\omega(s_n)\Pi_{\rm s}\big)U^{-1}$, so that $T_{\zeta_n(\sigma)}W^{\rm ss}_{\rm loc}(\tphi)=\ker \Xi_n$, and $\Xi_n:\ell^1_\nu\to\R^2$ is surjective since $\Xi_nU(c,0)=c$.
In the coordinates of~\eqref{eq:sm_block}, introduce the normal coordinate $d=c-\widehat\omega(s)$, as in Remark~\ref{rem:strong}.
The derivative of the normal component with respect to $d$, evaluated on the invariant graph, is
\begin{equation*}
B(s)\bydef\Lambda+D_cH_{\rm c}(\widehat\omega(s),s)
-D\widehat\omega(\Gamma_{\widehat\omega}(s))
D_cH_{\rm s}(\widehat\omega(s),s).
\end{equation*}
By the hypotheses of Theorem~\ref{thm:sm} and~\eqref{eq:sm_cond_contraction},
\begin{equation*}
\|\Lambda^{-1}\|_{\mathscr B(\R^2)}\le1,\qquad
\|B(s)-\Lambda\|_{\mathscr B(\R^2)}
\le\widehat C_{\rm c}+\vartheta\widehat C_{\rm s}<1,
\end{equation*}
so that $B(s)$ is invertible.
Differentiating the normal component of the map and using invariance of the graph gives
\begin{equation*}
\Xi_{n+1}D\cK_{\tb}^m(\zeta_n(\sigma))
=B(s_n)\Xi_n.
\end{equation*}
Consequently, for $a_{\rm u},a_{\rm c}\in\R$ and $n\ge1$,
\begin{equation*}
\Xi_n\big(a_{\rm u}\partial_\eta\zeta_n(\sigma)+a_{\rm c}\dot\zeta_n(\sigma)\big)
=B(s_{n-1})\cdots B(s_0)
\Xi_0\big(a_{\rm u}\partial_\eta\zeta(\sigma)+a_{\rm c}\dot\zeta(\sigma)\big).
\end{equation*}
By~\eqref{eq:connection_transversality}, the right-hand side vanishes only for $a_{\rm u}=a_{\rm c}=0$, since the matrices $B(s_j)$ are invertible.
Hence $\Xi_n\partial_\eta\zeta_n(\sigma)$ and $\Xi_n\dot\zeta_n(\sigma)$ are linearly independent in $\R^2$, which gives~\eqref{eq:forward_transversality}.
\end{proof}

The next lemma transfers this result to $\mathcal C$.

\begin{lemma}[Transversality in the continuous-history space]\label{lem:ambient_transversality}
For all sufficiently large $n$,
\begin{equation}\label{eq:ambient_transversality}
\mathcal C=
\operatorname{span}\{\partial_\eta\zeta_n(\sigma)\}
\oplus T_{\zeta_n(\sigma)}W^{\rm s}_{\rm loc}(\Gamma).
\end{equation}
\end{lemma}

\begin{proof}
By the continuous embedding $\ell^1_\nu\hookrightarrow \mathcal C$ and the decay estimate~\eqref{eq:sm_decay}, points of the strong stable graph sufficiently close to $\tphi$ remain close to $\Gamma$ under the semiflow and converge to it.
Thus, by the characterization of the local stable manifold in terms of forward trajectories (see~\cite{HaleLin1986,HaleVerduynLunel1993}), the strong stable graph near $\tphi$ is contained in $W^{\rm s}_{\rm loc}(\Gamma)$.
Since the latter also contains local time translations of the homoclinic trajectory, for such $n$ we have
\begin{equation*}
\operatorname{span}\{\dot\zeta_n(\sigma)\}
+T_{\zeta_n(\sigma)}W^{\rm ss}_{\rm loc}(\tphi)
\subset T_{\zeta_n(\sigma)}W^{\rm s}_{\rm loc}(\Gamma).
\end{equation*}
Consequently, by~\eqref{eq:forward_transversality},
\begin{equation*}
\ell^1_\nu\subset
\operatorname{span}\{\partial_\eta\zeta_n(\sigma)\}
+T_{\zeta_n(\sigma)}W^{\rm s}_{\rm loc}(\Gamma)
\subset\mathcal C.
\end{equation*}
The middle space is closed in $\mathcal C$, being the sum of a closed subspace and a finite-dimensional subspace.
Density of $\ell^1_\nu$ in $\mathcal C$ therefore gives equality with $\mathcal C$.
Since $T_{\zeta_n(\sigma)}W^{\rm s}_{\rm loc}(\Gamma)$ has codimension one by~\eqref{eq:ambient_dimensions}, the sum is direct.
\end{proof}

It remains to relate the tangent vectors furnished by Section~\ref{sec:connection} to the unstable tangent space appearing in the hypotheses of Theorem~\ref{thm:semiflow_horseshoe}.

Write $P=\tilde P$, $\mu=\tilde\mu_{\rm co}$, and $\sigma=\tilde\sigma$ for the components of the exact zero of the connecting orbit problem, and choose the origin of time so that $p(0)=P(\sigma)$.
Recall the invariance equation
\begin{equation*}
\cK_{\tb}^m(P(\eta))=P(\mu\eta)
\end{equation*}
of the strong unstable manifold, valid whenever both sides are defined.
For sufficiently large $j$, let
\begin{equation*}
\eta_j\bydef\mu^{-j}\sigma,\qquad\text{so that}\qquad
P(\eta_j)=p(-jm\tau).
\end{equation*}
By the characterization of the local unstable manifold in terms of backward trajectories (see~\cite{HaleLin1986,HaleVerduynLunel1993}), $P(\eta)$ and its local time translations belong to $W^{\rm u}_{\rm loc}(\Gamma)$ for sufficiently small $\eta$.
Consequently, both $\partial_\eta P(\eta)$ and $\dot P(\eta)$ are tangent to this manifold.
At $\eta=0$ these vectors are nonzero eigenvectors associated with the distinct unstable and trivial multipliers, and hence remain independent for sufficiently small $\eta$.
By~\eqref{eq:ambient_dimensions}, we obtain
\begin{equation}\label{eq:ambient_unstable_tangent}
T_{P(\eta_j)}W^{\rm u}_{\rm loc}(\Gamma)=
\operatorname{span}
\{\partial_\eta P(\eta_j),\dot P(\eta_j)\}
\end{equation}
for all such $j$.

Recall that the last iterate of the connecting orbit problem is $\zeta(\sigma)=\cK_{\tb}^{m(n_{\rm co}+1)-1}(P(\sigma))$, so that
\begin{equation*}
\zeta_n(\sigma)=\cK_{\tb}^{mn}(\zeta(\sigma))
=p\big((n_{\rm co}+1+n)m\tau-\tau\big).
\end{equation*}
Let $t_{j,n}\bydef(j+n_{\rm co}+1+n)m\tau-\tau$ denote the travel time from $P(\eta_j)$ to $\zeta_n(\sigma)$.
Differentiating the invariance equation of $P$ and using autonomy of the semiflow gives
\begin{equation*}
\begin{aligned}
DS_{t_{j,n}}(P(\eta_j))\partial_\eta P(\eta_j)&=\mu^j\partial_\eta\zeta_n(\sigma),\\
DS_{t_{j,n}}(P(\eta_j))\dot P(\eta_j)&=\dot\zeta_n(\sigma).
\end{aligned}
\end{equation*}
Since $\partial_\eta\zeta_n(\sigma)$ and $\dot\zeta_n(\sigma)$ are independent by Lemma~\ref{lem:forward_transversality}, the restriction of $DS_{t_{j,n}}(P(\eta_j))$ to $T_{P(\eta_j)}W^{\rm u}_{\rm loc}(\Gamma)$ is injective.
Moreover, Lemma~\ref{lem:ambient_transversality} gives
\begin{equation}\label{eq:HL_transversality_discrete}
\mathcal C=
DS_{t_{j,n}}(P(\eta_j))T_{P(\eta_j)}W^{\rm u}_{\rm loc}(\Gamma)
+T_{\zeta_n(\sigma)}W^{\rm s}_{\rm loc}(\Gamma).
\end{equation}
The intersection of the two spaces on the right is precisely $\operatorname{span}\{\dot\zeta_n(\sigma)\}$.
Thus the transversality hypothesis of Theorem~\ref{thm:semiflow_horseshoe} is satisfied at $P(\eta_j)=p(-jm\tau)$ and $\zeta_n(\sigma)=p\big((n_{\rm co}+1+n)m\tau-\tau\big)$ for all sufficiently large integers $j,n$.
It remains to establish the corresponding result for all large real times $s,t>0$.

 Choose $j$ and $n$ so large that $P(\eta_j)$ precedes $p(-s)$ and $\zeta_n(\sigma)$ follows $p(t)$, with the corresponding intermediate travel times $t_-,t_+>\tau$.
 By the chain rule,
\begin{equation*}
DS_{t_{j,n}}(P(\eta_j))=
DS_{t_+}(p(t))DS_{s+t}(p(-s))DS_{t_-}(P(\eta_j)).
\end{equation*}
By local invariance of the unstable manifold and injectivity of the full composition on $T_{P(\eta_j)}W^{\rm u}_{\rm loc}(\Gamma)$, the rightmost factor maps $T_{P(\eta_j)}W^{\rm u}_{\rm loc}(\Gamma)$ injectively into $T_{p(-s)}W^{\rm u}_{\rm loc}(\Gamma)$.
Since both spaces have dimension two, this restriction is an isomorphism.
It follows that $DS_{s+t}(p(-s))$ is injective on $T_{p(-s)}W^{\rm u}_{\rm loc}(\Gamma)$.

Similarly, local invariance of the stable manifold gives
\begin{equation*}
DS_{t_+}(p(t))T_{p(t)}W^{\rm s}_{\rm loc}(\Gamma)
\subset T_{\zeta_n(\sigma)}W^{\rm s}_{\rm loc}(\Gamma).
\end{equation*}
If~\eqref{eq:HL_transversality} were to fail at $p(t)$, then, since the stable tangent space has codimension one, we would have
\begin{equation*}
DS_{s+t}(p(-s))T_{p(-s)}W^{\rm u}_{\rm loc}(\Gamma)
\subset T_{p(t)}W^{\rm s}_{\rm loc}(\Gamma).
\end{equation*}
Applying $DS_{t_+}(p(t))$ to this inclusion and using the chain rule would contradict~\eqref{eq:HL_transversality_discrete}.
This establishes the transversality hypotheses of Theorem~\ref{thm:semiflow_horseshoe} for all sufficiently large $s,t>0$, completing the verification.

\subsection{Symbolic dynamics from the connecting orbit}\label{sec:chaos_proof}

\begin{proposition}[Symbolic dynamics from the connecting orbit]\label{prop:connection_chaos}
Suppose that the hypotheses of Proposition~\ref{prop:connection_transversality} are satisfied.
Then there exist a modified Poincar\'e map $\mathcal R$ associated with the periodic orbit $\Gamma$, an integer $k\ge1$, and a compact invariant set $\mathscr H$ for $\mathcal R^k$, such that $\mathcal R^k|_{\mathscr H}$ is semiconjugate to the one-sided Bernoulli shift on two symbols.

The trajectories of $\mathcal R$ are obtained by following solutions of Equation~\eqref{eq:mg} between selected intersections with the Poincar\'e section.
\end{proposition}

\begin{proof}
By the preceding subsection, the hypotheses of Theorem~\ref{thm:semiflow_horseshoe} are satisfied.
The theorem gives the modified Poincar\'e map $\mathcal R$ and the asserted symbolic dynamics.

In the local and excursion branches of the modified return map, the travel times are close to $m\tau$ and to a fixed positive excursion time, respectively.
By continuous dependence of solutions, the branch domains can be restricted before applying the homoclinic tangle theorem, so that the travel times are bounded above and away from zero and the corresponding solution segments remain in the region where the extended nonlinearity agrees with the original one.
The resulting trajectories are therefore obtained by following solutions of Equation~\eqref{eq:mg}.
Moreover, concatenating the solution segments associated with a bi-infinite trajectory of $\mathcal R$ gives a complete solution of Equation~\eqref{eq:mg}, since the accumulated travel times diverge in both directions.

Finally, hyperbolicity and transversality persist under small perturbations of the parameters, so that the same conclusion holds for all $(a,b,\rho,\tau)$ in a neighborhood of $(1,\tb,9.65,1.827334865141)$.
\end{proof}

\section{Proof of Theorems~\ref{thm:chaos} and~\ref{thm:homoclinic}}\label{sec:proof}

In this section, we carry out the verifications left open in Sections~\ref{sec:periodic_orbit} to~\ref{sec:connection}, which completes the proof of Theorems~\ref{thm:chaos} and~\ref{thm:homoclinic}.
Section~\ref{sec:explicit_constants} explains how the norms in the bounds are computed.
The following subsections then apply Sections~\ref{sec:periodic_orbit} to~\ref{sec:connection} and give the numerical values.
Finally, Section~\ref{sec:po_identification} identifies the departing and receiving periodic solutions.
All the hypotheses of Proposition~\ref{prop:connection_transversality} are then verified, which proves Theorem~\ref{thm:homoclinic}, and Theorem~\ref{thm:chaos} follows by Proposition~\ref{prop:connection_chaos}.

Throughout, the parameters are $a=1$, $\rho=9.65$ and $\tau=1.827334865141$, the latter being enclosed in the computations as the quotient of the integers $1827334865141$ and $10^{12}$.

\subsection{Explicit constants}\label{sec:explicit_constants}

The bounds of Section~\ref{sec:enclosure} involve the norms of products of the computed operators $\bar{\mathcal T}_j$, and the errors $\epsilon^{\mathcal T_j}_{r,\rho}$.
Both rely on the norms of the integration operator,
\begin{equation}\label{eq:L_bounds}
\|\cL\|_{\mathscr B(\ell^1_\nu)}=1+\nu,
\qquad
\|\Pigt{N}\cL\|_{\mathscr B(\ell^1_\nu)}\le\frac{\nu+\nu^{-1}}{2(N+1)},\quad N\ge1.
\end{equation}

Let $C\in\mathscr B(X_\nu,X_2)$, where $X_2$ is a Banach space.
The norm of $C\bar{\mathcal T}_j\cdots\bar{\mathcal T}_i$ is the maximum of the norm of the column of $b$, which is a finite computation since the $\bar d_l$ are polynomials, and of the norm of the other columns.
Since $\bar{\mathcal T}_l(0,h)=(0,\bar T_lh)$, the latter is the norm of $C\bar T_j\cdots\bar T_i$, where $C$ now stands for the operator $h\mapsto C(0,h)$ in $\mathscr B(\ell^1_\nu,X_2)$.
For every $N$,
\begin{equation}\label{eq:product_norm_split}
\|C\bar T_j\cdots\bar T_i\|_{\mathscr B(\ell^1_\nu,X_2)}
=\max\big\{\|C\bar T_j\cdots\bar T_i\Pile{N}\|_{\mathscr B(\ell^1_\nu,X_2)},\ \|C\bar T_j\cdots\bar T_i\Pigt{N}\|_{\mathscr B(\ell^1_\nu,X_2)}\big\}.
\end{equation}
The first term is the norm of a finite matrix, and the second is bounded, for $N>N_{\gamma_i}$, by
\begin{equation}\label{eq:tail_recursion}
\begin{aligned}
\|C\bar T_j\cdots\bar T_i\Pigt{N}\|_{\mathscr B(\ell^1_\nu,X_2)}
&\le\beta_i(N)\,\|C\bar T_j\cdots\bar T_{i+1}\Pigt{N-N_{\gamma_i}-1}\|_{\mathscr B(\ell^1_\nu,X_2)}\\
&\quad+\kappa_i(N)\,\|C\bar T_j\cdots\bar T_{i+1}\Pile{0}\|_{\mathscr B(\ell^1_\nu,X_2)},
\end{aligned}
\end{equation}
where
\begin{equation}\label{eq:beta_kappa_explicit}
\begin{aligned}
\beta_i(N)&\bydef\frac{|\bb|\tau}{2}\|\gamma_i\|_\nu\Big(\frac{\nu}{2(N-N_{\gamma_i}+2)}+\frac{\nu^{-1}}{2(N-N_{\gamma_i})}\Big),\\
\kappa_i(N)&\bydef e^{-a\tau}\nu^{-(N+1)}+\frac{|\bb|\tau}{2}\|\gamma_i\|_\nu\,\frac{\nu^{-(N-N_{\gamma_i}+1)}}{(N-N_{\gamma_i})(N-N_{\gamma_i}+2)}.
\end{aligned}
\end{equation}
The last norm in~\eqref{eq:tail_recursion} is that of a single column, which is a finite computation.

To prove~\eqref{eq:tail_recursion}, note that for $k\ge2$,
\begin{equation*}
\cL e_k=\frac{e_{k+1}}{2(k+1)}-\frac{e_{k-1}}{2(k-1)}+\text{constant},
\qquad
\frac{\|\cL e_k\|_\nu}{2\nu^k}=
\frac{\nu}{2(k+1)}+\frac{\nu^{-1}}{2(k-1)}+\frac{\nu^{-k}}{k^2-1},
\end{equation*}
where the last term accounts for the constant, and that $\cE e_k$ is constant, with $\|\cE\Pigt{N}\|_{\mathscr B(\ell^1_\nu)}=\nu^{-(N+1)}$.
Since the multiplication by $\gamma_i$ lowers the modes by at most $N_{\gamma_i}$, we have
\begin{equation*}
\bar T_i\Pigt{N}=\Pigt{N-N_{\gamma_i}-1}\bar T_i\Pigt{N}+\Pile{0}\bar T_i\Pigt{N},
\end{equation*}
and the norms of the two terms are bounded by $\beta_i(N)$ and $\kappa_i(N)$, respectively.

By the Banach algebra property of $\ell^1_\nu$, the bound~\eqref{eq:po_factor_sup} holds with $\epsilon^{\mathcal T_j}_{r,\rho}\bydef\max\{\epsilon^{T_j}_{r,\rho},\epsilon^{d_j}_{\rho}\}$, where the two numbers bound the errors on the two columns of $\mathcal T_j$,
\begin{equation}\label{eq:po_T_error}
\begin{aligned}
\epsilon^{T_j}_{r,\rho}&\bydef\frac{\tau}{2}\|\cL\|_{\mathscr B(\ell^1_\nu)}\bigg[(|\bb|+r)\sup_{\psi\in B(\bar\phi_j,\rho)}\|g'(\varsigma\psi)-\gamma_j\|_\nu+r\|\gamma_j\|_\nu\bigg],\\
\epsilon^{d_j}_{\rho}&\bydef\sup_{\psi\in B(\bar\phi_j,\rho)}\Big\|\frac{\tau}{2}\cL\big[g(\varsigma\psi)\varsigma^{-1}\big]-\bar d_j\Big\|_\nu.
\end{aligned}
\end{equation}
The two suprema are bounded with the DFT techniques of the following remark.

\begin{remark}[Rigorous evaluation of nonlinearities]
\label{rem:validated_DFT}
Throughout this paper, we employ the techniques developed in~\cite{vandenBergBredenLessardMirelesJames2026} to evaluate the nonlinearities, their compositions, and their derivatives in the Chebyshev and Taylor-Chebyshev bases.
These techniques are based on the discrete Fourier transform (DFT), combined with rigorous estimates of the aliasing and truncation errors in the corresponding weighted sequence space norms.
In particular, the estimates provide control of the propagation of errors through analytic nonlinear maps, as well as computable criteria for verifying that the arguments of the nonlinearities remain in their domains of analyticity.
This also checks the assumption of Lemma~\ref{lem:enclosure}, since an enclosure on a ball is only obtained when the nonlinearity is analytic there.
\end{remark}

\subsection{The periodic orbit}\label{sec:po_verification}

The numbers $\sigma_j^{\cA_{{\rm po},\phi}}$ and the tail in~\eqref{eq:po_Z_final} are computed as in Section~\ref{sec:explicit_constants}, with $C=\cA_{{\rm po},\phi}$; for the latter, the recursion~\eqref{eq:tail_recursion} starts from $N=N^+_{\rm po}$ and ends with $N_{\rm po}$.

We take $m=6$, that is, we consider a periodic solution of period $6\tau$.
The phase condition is $\ell_{\rm po}(\phi)\bydef(\Pile{N_{\rm po}}\phi)(-1)$, the value at $-1$ of the truncated function, and the family is validated for the anchor values $\delta\in J\bydef[1-2^{-9},1]$.
The receiving periodic solution $(\tb,\tphi)$ is the member $\delta=1$.
The numerical approximation is computed by Newton's method in double precision at the five Chebyshev nodes of $J$, with the residual refined in extended precision, and interpolated by a polynomial of degree $4$ in $\delta$ whose coefficients are polynomials of degree $64$ in the variable $t$.
The centers $\bar\phi_j$ are obtained by enclosing $\cK_{\bb}(\bar\phi_{j-1})$ in interval arithmetic with $128$ bits of precision and rounding the midpoint to a polynomial with double precision coefficients, so that the errors $\epsilon^{\cK(\bar\phi_j)}$ of~\eqref{eq:po_centre_error} are at the level of rounding.
The factors $\gamma_j$ and $\bar d_j$ are truncated to degree $3$ in $\delta$.
The operators are polynomials in $\delta$, and their products are computed from their values at Chebyshev nodes.
We take $\omega=1$ for the weight in $\delta$, and
\begin{equation*}
\nu=1.05,
\qquad
N_{\rm po}=160,
\qquad
(N_{\gamma_1},\ldots,N_{\gamma_6})=(72,86,112,92,91,76),
\qquad
N^+_{\rm po}=695,
\qquad
r_{\rm po}^\star=10^{-8}.
\end{equation*}
At $\delta=1$, the numerical parameter is $\bb=2$.
We obtain
\begin{equation*}
\max_{1\le j\le6}\epsilon^{\cK(\bar\phi_j)}\le4.88\times10^{-16},
\qquad
Y_{\rm po}\le2.12\times10^{-12},
\qquad
Z_{\rm po}\le0.0690,
\qquad
r_{\rm po}\approx2.27\times10^{-12},
\end{equation*}
where the two terms of the maximum in~\eqref{eq:po_Z_final} are at most $0.0132$ and $9.34\times10^{-12}$, and the term accounting for the ball of radius $r_{\rm po}^\star$ is at most $0.0558$.
This gives the enclosure~\eqref{eq:po_enclosure}.
By Theorem~\ref{thm:NK}, for every $\delta\in J$, the member of the family is the unique zero of $\mathbf F_{\rm po}(\cdot\,;\delta)$ in the ball of radius $r_{\rm po}^\star$ around its numerical approximation; for $\delta=1$, this ball is $B((\bb,\bphi),r_{\rm po}^\star)$.
In particular, $|\tb-2|\le2.27\times10^{-12}$.
The solution is positive, since the iterates $\tphi_j$ are real and belong to $\mathcal U_\nu$ and the set $\Omega$ contains no real number $z\le0$.
It is not constant, since the enclosures of $\tphi_1(-1)$ and $\tphi_2(-1)$ given by Lemma~\ref{lem:enclosure} are disjoint.
By continuity and Lemma~\ref{lem:b_constant}, the same holds for every $\delta\in J$.

\subsection{The Floquet multipliers}\label{sec:morse_verification}

The norms in Propositions~\ref{prop:morse_bound} and~\ref{prop:eigenpair_bounds} are computed as in Section~\ref{sec:explicit_constants}.
The tail in~\eqref{eq:morse_bound} is bounded by~\eqref{eq:tail_recursion} with $C=V^{-1}$ and $N=N^+_V$, and that in~\eqref{eq:eigenpair_Z} with $C=\cA_{{\rm u},\phi}$ and $N=N^+_{\rm u}$.
For the products ending with $V$, we use that $V\Pigt{N_V}=\Pigt{N_V}$.

\begin{remark}[Computations with {\boldmath$V^{-1}$}]\label{rem:V_inverse}
The bounds of Sections~\ref{sec:morse} to~\ref{sec:connection} involve the exact inverse $V^{-1}$.
In practice, we compute a numerical inverse $\bar W$ of the matrix $V_{\le N_V}$, extended by the identity beyond $N_V$, and a number $\epsilon^V$ such that $\|\bar WV-I\|_{\mathscr B(\ell^1_\nu)}\le\epsilon^V<1$.
By a Neumann series, $V$ is invertible, with
\begin{equation*}
V^{-1}=(\bar WV)^{-1}\bar W,
\qquad
\|(\bar WV)^{-1}-I\|_{\mathscr B(\ell^1_\nu)}\le\frac{\epsilon^V}{1-\epsilon^V}.
\end{equation*}
Thus the norms involving $V^{-1}$ are computed with $\bar W$, up to an error of relative size $\frac{\epsilon^V}{1-\epsilon^V}$.
For instance,
\begin{equation*}
\|V^{-1}\bar TV-\bar\Lambda\|_{\mathscr B(\ell^1_\nu)}
\le\|\bar W\bar TV-\bar\Lambda\|_{\mathscr B(\ell^1_\nu)}
+\frac{\epsilon^V}{1-\epsilon^V}\,\|\bar W\bar TV\|_{\mathscr B(\ell^1_\nu)}.
\end{equation*}
\end{remark}

We take $N_V=N_{\rm po}=160$.
The vectors $\bar v_{\rm u}$ and $\bar v_{\rm trv}$ are the eigenvectors of the two eigenvalues of largest modulus of the matrix $\Pile{N_V}\bar T\Pile{N_V}$, computed in double precision and scaled so that $\|\bar v_{\rm u}\|_\nu=\|\bar v_{\rm trv}\|_\nu=5$, and the functionals $\bar v_{\rm u}^*$ and $\bar v_{\rm trv}^*$ are obtained in the same way from the transpose.
The scaling balances the norms of $V$ and $V^{-1}$.
With $\bar\mu_{\rm u}\approx-2.7747991419106306$ and the number $\epsilon^V$ of Remark~\ref{rem:V_inverse},
\begin{equation*}
\|V\|_{\mathscr B(\ell^1_\nu)}\le5.01,
\qquad
\|V^{-1}\|_{\mathscr B(\ell^1_\nu)}\le4.98,
\qquad
\epsilon^V\le1.99\times10^{-14}.
\end{equation*}
The two terms of the maximum in~\eqref{eq:morse_bound} are at most $0.0555$ and $8.82\times10^{-12}$, and the sum is at most $2.88\times10^{-6}$, so that
\begin{equation*}
\|\Psi-\bar\Lambda\|_{\mathscr B(\ell^1_\nu)}\le0.0555
<\min\Big\{\frac12,\,|\bar\mu_{\rm u}|-1,\,\frac{|\bar\mu_{\rm u}-1|}{2}\Big\}=\frac12.
\end{equation*}
Hence the condition~\eqref{eq:morse_condition} of Lemma~\ref{lem:count} holds, and the Morse index is one.

For the unstable eigenpair, we take $N_{\rm u}=N_V$ and the normalization $\ell_{\rm u}(v)\bydef\langle\bar v_{\rm u},v\rangle/\langle\bar v_{\rm u},\bar v_{\rm u}\rangle$, where $\langle\cdot,\cdot\rangle$ is the Euclidean inner product of the coefficients, so that $\ell_{\rm u}(\bar v_{\rm u})=1$ up to rounding.
With $r_{\rm u}^\star\approx1.76\times10^{-3}$,
\begin{gather*}
\epsilon^T\le7.02\times10^{-6},
\qquad
\|\cA_{\rm u}\|_{\mathscr B(X_\nu)}\le5.01,\\
Y_{\rm u}\le1.76\times10^{-4},
\qquad
Z_{\rm u}\le8.89\times10^{-3},
\qquad
r_{\rm u}\approx1.77\times10^{-4},
\end{gather*}
which gives the enclosure~\eqref{eq:eigenpair_enclosure}, and $r_{\rm u}<|\bar\mu_{\rm u}|-1$.

\subsection{The strong stable manifold}\label{sec:sm_verification}

The constants needed in Theorem~\ref{thm:sm} are given by Proposition~\ref{prop:sm_bounds}.

We take for $\tilde v_{\rm trv}$ the multiple of $\xi_1$ closest to $\bar v_{\rm trv}$, where $\xi_1$ is enclosed by~\eqref{eq:neutral_vectors_explicit}.
Then
\begin{gather*}
\frac{\|\tilde v_{\rm trv}-\bar v_{\rm trv}\|_\nu}{2\nu}\le7.89\times10^{-10},
\qquad
\epsilon^U\le1.78\times10^{-4},\\
\|\mathcal N\|_{\mathscr B(\ell^1_\nu)}\le8.82\times10^{-4},
\qquad
\|U\|_{\mathscr B(\ell^1_\nu)}\le5.01.
\end{gather*}
The radius $\varrho$ is taken small: the connecting orbit lands at a distance of order $10^{-9}$ from $\tphi$, and a small ball gives a small Lipschitz constant $\vartheta$, which is the only way the strong stable graph enters the bounds of Section~\ref{sec:co_NK}.
With $\varrho=2\times10^{-9}$, the radius~\eqref{eq:sm_enlarged_radius} is $r_{\rm sm}\le1.01\times10^{-8}$, and
\begin{equation*}
\alpha\le0.0556,
\qquad
\epsilon_{\rm c}\le1.50\times10^{-4},
\qquad
\widehat C_{\rm c}\le9.79\times10^{-4},
\qquad
\widehat C_{\rm s}\le5.50\times10^{-4}.
\end{equation*}
The inequality~\eqref{eq:sm_cond_single} holds, since its left-hand side is at least $0.942$ and its right-hand side at most $1.58\times10^{-3}$.
We take $\vartheta$ to be $1.01$ times the smallest root of the quadratic polynomial of Remark~\ref{rem:sm_single}, and $R=0.99\,\varrho/(\vartheta+1)$, that is,
\begin{equation*}
\vartheta\approx1.21\times10^{-3},
\qquad
R\approx1.98\times10^{-9},
\qquad
q\le0.0561,
\qquad
q+\vartheta\widehat C_{\rm s}+\widehat C_{\rm c}\le0.0571.
\end{equation*}
Hence the hypotheses of Theorem~\ref{thm:sm} hold, which gives the strong stable graph $\widehat\omega$ and the bounds~\eqref{eq:sm_graph_bounds}.

\subsection{The connecting orbit}\label{sec:connection_verification}

The bounds are those of Proposition~\ref{prop:co_bounds}, and the norms are computed as in Section~\ref{sec:explicit_constants}.
Two of them are new compared with the periodic orbit.

For the starting points, we have $Du_j(x)h=(h_b,h_j)$ for $1\le j\le n_{\rm co}$, and
\begin{equation*}
Du_P(x)h=\big(h_b,\ h_P\circ\mu^{-1}+\partial_\mu(P\circ\mu^{-1})\,h_\mu\big),
\qquad
Du_0(x)h=\big(h_b,\ h_P(\sigma)+\partial_\eta P(\sigma)\,h_\sigma\big),
\end{equation*}
so that $\|Du_\bullet\|_\iota$ and $\|Du_\bullet-Du_\bullet(\bar x)\|_\iota$ are bounded by explicit sums of powers of $(|\bar\mu_{\rm co}|-r_{\rm co}^\star)^{-1}$ and $|\bar\sigma|+r_{\rm co}^\star$.

For the first term of $Z_{\rm co}$, the tail $\Pigt{N}$ of~\eqref{eq:co_projection} consists of the high modes in time and of the Taylor coefficients of order larger than $N_{\rm Tay}$.
We separate the latter, so let
\begin{equation*}
\Pi^{\rm Tay}_{>N_{\rm Tay}}h\bydef\big(0,0,0,0,\Pi^{\rm Tay}_{>N_{\rm Tay}}h_P,0,\ldots,0\big),
\qquad
(\Pi^{\rm Tay}_{>N_{\rm Tay}}h_P)_k\bydef
\begin{cases}
0,&k\le N_{\rm Tay},\\
(h_P)_k,&k>N_{\rm Tay},
\end{cases}
\end{equation*}
and $N^+_{\rm co}\bydef N_{\rm co}+\max_\bullet\sum_{i=1}^{m_\bullet}(N_{\gamma_i^{(\bullet)}}+1)$.
As in the proof of Proposition~\ref{prop:po_bounds}, on each block column,
\begin{multline*}
\|I-\cA_{\rm co}\cA_{\rm co}^\dagger\|_{\mathscr B(X_{\rm co})}
=\max\big\{\|(I-\cA_{\rm co}\cA_{\rm co}^\dagger)\Pile{N^+_{\rm co}}\|_{\mathscr B(X_{\rm co})},\\
\|(I-\cA_{\rm co}\cA_{\rm co}^\dagger)(\Pigt{N^+_{\rm co}}-\Pi^{\rm Tay}_{>N_{\rm Tay}})\|_{\mathscr B(X_{\rm co})},\
\|(I-\cA_{\rm co}\cA_{\rm co}^\dagger)\Pi^{\rm Tay}_{>N_{\rm Tay}}\|_{\mathscr B(X_{\rm co})}\big\}.
\end{multline*}
The first norm is that of a finite matrix, and the second is bounded by~\eqref{eq:tail_recursion}.
For the third, $\cA_{\rm co}\Pi^{\rm Tay}_{>N_{\rm Tay}}=\Pi^{\rm Tay}_{>N_{\rm Tay}}$, and for $h=\Pi^{\rm Tay}_{>N_{\rm Tay}}h$,
\begin{align*}
\|(I-\cA_{\rm co}\cA_{\rm co}^\dagger)h\|_{X_{\rm co}}
&=\big\|\cA_{{\rm co},P}\bar T^{(P)}[h_P\circ\bar\mu_{\rm co}^{-1}]+\cA_{{\rm co},1}\bar T^{(0)}[h_P(\bar\sigma)]\big\|_{X_{\rm co}}\\
&\le\Big(\frac{\|\cA_{{\rm co},P}\bar T^{(P)}\|_{\mathscr B(\ell^1(\ell^1_\nu),X_{\rm co})}}{|\bar\mu_{\rm co}|^{N_{\rm Tay}+1}}
+\|\cA_{{\rm co},1}\bar T^{(0)}\|_{\mathscr B(\ell^1_\nu,X_{\rm co})}\,|\bar\sigma|^{N_{\rm Tay}+1}\Big)\|h_P\|_{\ell^1(\ell^1_\nu)}.
\end{align*}

\begin{figure}[tb]
    \centering
    \includegraphics[width=0.8\textwidth]
        {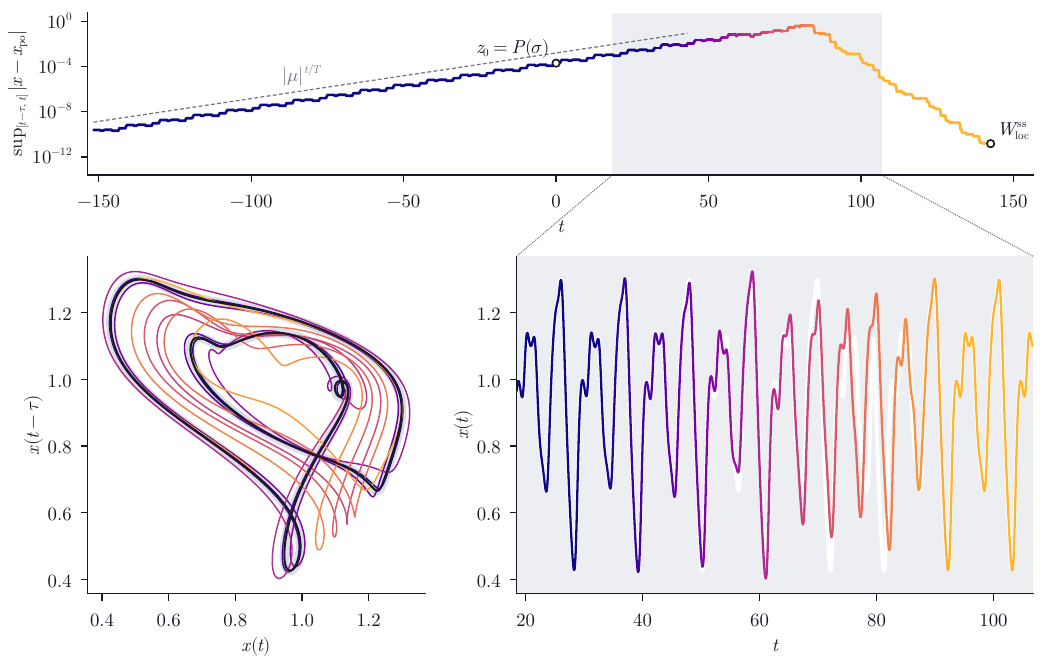}
    \caption{The numerical approximation of the connecting orbit, as a solution $x$ of~\eqref{eq:mg}, and the periodic solution $x_{\rm po}$.
    Top: the distance between them, with $t=0$ at the start of $z_0=P(\sigma)$.
    Bottom: part of the connection (shaded window), as a time series and in the coordinates $(x(t),x(t-\tau))$.}
    \label{fig:connection}
\end{figure}

We take $n_{\rm co}=12$, so that the last iterate is reached from $P(\sigma)$ after $m(n_{\rm co}+1)-1=77$ steps of the step map, and
\begin{equation*}
N_{\rm Tay}=6,
\qquad
N_{\rm co}=160,
\qquad
r_{\rm co}^\star\approx3.46\times10^{-10}.
\end{equation*}
The numerical approximation $\bar x$ is computed by Newton's method in double precision, with polynomials of degree $64$.
The normalization is $\ell_{\rm co}(p)\bydef\langle\bar p_1,p\rangle/\langle\bar p_1,\bar p_1\rangle$, with the Euclidean inner product of the coefficients, and $\bar p_1$ is scaled so that the connecting orbit departs at $\bar\sigma\approx0.1$.
Its scalar components are
\begin{gather*}
\bar b_{\rm co}=2,
\qquad
\bar\mu_{\rm co}\approx-2.77479914179706,\\
\bar\delta\approx0.9982175246228164,
\qquad
\bar\sigma\approx0.09999999997682411.
\end{gather*}
The operator $\cA_{\le N_{\rm co}}$ is the numerical inverse of the derivative of the problem truncated to $\Pile{N_{\rm co}}X_{\rm co}$, with the zero graph in the terminal condition.
The centers are computed as in Section~\ref{sec:po_verification}, and for the invariance equation the factors $\gamma_j$ and $\bar d_j$ are truncated to degree $3$ in $\eta$.
For the terminal condition,
\begin{equation*}
\|\cA_{{\rm co},{\rm c}}\|_{\mathscr B(\R^2,X_{\rm co})}\le26.8,
\qquad
\|\Pi_{\rm c}V^{-1}\|_{\mathscr B(\ell^1_\nu)}\le2.15,
\qquad
\epsilon_0^{\rm co}+\epsilon_1^{\rm co}\,r_{\rm co}^\star\le1.13\times10^{-9}.
\end{equation*}
In Proposition~\ref{prop:co_bounds}, the last terms of $Y_{\rm co}$ and $Z_{\rm co}$, due to the strong stable graph, are at most $1.35\times10^{-10}$, mostly through $r_{\rm po}$, and $0.172$, respectively.
On the ball $B(\bar x,r_{\rm co}^\star)$, the strong stable graph is evaluated inside its domain, since
\begin{equation*}
\|\Pi_{\rm s}y\|_{X_{\rm s}}\le(1+\|\mathcal N\|_{\mathscr B(\ell^1_\nu)})\,(\epsilon_0^{\rm co}+\epsilon_1^{\rm co}\,r_{\rm co}^\star)\le1.14\times10^{-9}<R\approx1.98\times10^{-9}.
\end{equation*}
We obtain
\begin{equation*}
Y_{\rm co}\le1.78\times10^{-10},
\qquad
Z_{\rm co}\le0.438,
\qquad
r_{\rm co}\approx3.15\times10^{-10},
\end{equation*}
which gives the enclosure~\eqref{eq:co_enclosure}, and by Theorem~\ref{thm:NK}, $\tilde x$ is the unique zero of $\mathbf F_{\rm co}$ in the ball $B(\bar x,r_{\rm co}^\star)$.
In particular, $\tilde\sigma\ne0$.
The numerical approximation of the connecting orbit is shown in Figure~\ref{fig:connection}.

\subsection{Identification of the periodic solutions}\label{sec:po_identification}

The first and fourth components of $\mathbf F_{\rm co}(\tilde x)=0$ give $\ell_{\rm po}(\tilde P(0))=\tilde\delta$ and $\cK_{\tilde b_{\rm co}}^m(\tilde P(0))=\tilde P(0)$, that is, $\mathbf F_{\rm po}(\tilde b_{\rm co},\tilde P(0);\tilde\delta)=0$.
By the enclosure~\eqref{eq:co_enclosure}, $\tilde\delta\in J_{\rm co}\bydef[\bar\delta-r_{\rm co},\bar\delta+r_{\rm co}]$, which is contained in the interval $J=[1-2^{-9},1]$ of anchor values of Section~\ref{sec:po_verification} since $\bar\delta\approx0.9982175246228164$, and
\begin{equation*}
\big\|(\tilde b_{\rm co},\tilde P(0))-(\bar b_{\rm po}(\tilde\delta),\bar\phi_{\rm po}(\tilde\delta))\big\|_{X_\nu}
\le r_{\rm co}+\sup_{\delta\in J_{\rm co}}\big(|\bar b_{\rm co}-\bar b_{\rm po}(\delta)|+\|\bar p_0-\bar\phi_{\rm po}(\delta)\|_\nu\big)
\le1.99\times10^{-9}\le r_{\rm po}^\star,
\end{equation*}
where $(\bar b_{\rm po}(\delta),\bar\phi_{\rm po}(\delta))$ is the numerical approximation of the family of periodic solutions, $\bar b_{\rm co}$ and $\bar p_0$ are the corresponding components of $\bar x$, and the supremum is bounded by evaluating the polynomial approximation of the family on $J_{\rm co}$ in interval arithmetic.
By the uniqueness in the ball of radius $r_{\rm po}^\star$, see Section~\ref{sec:po_verification}, $(\tilde b_{\rm co},\tilde P(0))$ is the member $\tilde\delta$ of the family.
By Lemma~\ref{lem:b_constant}, $\tilde b_{\rm co}=\tb$ and $\tilde P(0)$ represents a time translation of the periodic solution represented by $\tphi$, which is the fourth hypothesis of Proposition~\ref{prop:connection_transversality}.

\section{Conclusion and perspectives}\label{sec:conclusion}

We have shown that the Mackey--Glass equation exhibits chaotic dynamics by establishing a transverse homoclinic orbit to a hyperbolic periodic orbit and applying the homoclinic tangle theorems of Hale--Lin and Steinlein--Walther.
For $a=1$, $\rho=9.65$ and $\tau=1.827334865141$, the periodic solution has period $6\tau$ and Morse index one, and the parameter $b$ is enclosed near $2$, see Theorem~\ref{thm:homoclinic}.
Choosing a periodic orbit whose period is an integer multiple of the delay allows us to work with fixed points of the composition map, keeping the argument close to the methods developed in~\cite{delaLlaveMirelesJames2016,MirelesJames2017CompactMaps}.

The argument establishes a chaotic invariant set, not a chaotic attractor.
A natural question is whether the propagation of boxes and cones used in~\cite{Tucker1999,Tucker2002,Wilczak2010} can be adapted to DDEs, in the spirit of the infinite-dimensional results \cite{WilczakZgliczynski2020,WilczakZgliczynski2024}.
For such a problem it may be advantageous to work directly with a Poincar\'e map, eliminating the direction of time translation.

Another natural generalization is to remove the restriction that the period be an integer multiple of the delay.
One could work directly with a Poincar\'e map as in~\cite{Szczelina2015Thesis,SzczelinaZgliczynski2018, SzczelinaZgliczynski2024}, or develop computer-assisted parameterizations of normally hyperbolic invariant circles and their stable and unstable manifolds along the lines of~\cite{HaroDelaLlave2006b,HaroDelaLlave2006a,HaroDelaLlave2007}.

\bibliographystyle{abbrv}
\bibliography{references}

\end{document}